\pdfoutput=1
\documentclass[12pt]{article}

\usepackage[margin=1in]{geometry}
\usepackage[utf8]{inputenc}
\usepackage{amsmath,amsthm}
\usepackage{aliascnt}
\usepackage{amsfonts}
\usepackage{amssymb}
\usepackage{enumitem}
\usepackage{algorithm}
\usepackage{algpseudocode}
\usepackage{graphicx}
\usepackage{needspace,float}
\usepackage{makeidx}
\usepackage{tikz}
\usetikzlibrary{arrows.meta,calc,positioning}
\usepackage{tikz-cd}
\usepackage{wrapfig}
\usepackage{xcolor}
\usepackage{mathtools}
\usepackage{caption}
\DeclareCaptionFont{branchpersistencegreen}{\color{darkgreen}}
\usepackage[normalem]{ulem}
\usepackage{placeins}
\usepackage{hyperref}
\usepackage{framed}

\hypersetup{
    colorlinks,
    linkcolor={red!50!black},
    citecolor={blue!50!black},
    urlcolor={blue!80!black}
}

\usepackage{cleveref}

\definecolor{darkgreen}{rgb}{0,0.40,0}

\newcommand*{\dght}{d_{\mathrm{GH}}^\mathcal{T}}
\newcommand*{\dghtp}{d_{\mathrm{GH}}^{\mathcal{T}^*}}

\newtheorem{theorem}{Theorem}[section]
\newtheorem{theorem*}[theorem]{*Theorem}

\newaliascnt{proposition}{theorem}
\newtheorem{proposition}[proposition]{Proposition}
\aliascntresetthe{proposition}

\newaliascnt{lemma}{theorem}
\newtheorem{lemma}[lemma]{Lemma}
\aliascntresetthe{lemma}

\newaliascnt{fact}{theorem}

\aliascntresetthe{fact}

\newaliascnt{corollary}{theorem}
\newtheorem{corollary}[corollary]{Corollary}
\aliascntresetthe{corollary}

\newaliascnt{statement}{theorem}

\aliascntresetthe{statement}

\theoremstyle{definition}
\newaliascnt{definition}{theorem}
\newtheorem{definition}[definition]{Definition}
\aliascntresetthe{definition}

\newaliascnt{question}{theorem}

\aliascntresetthe{question}

\newtheorem{definition*}[theorem]{*Definition}

\newaliascnt{defs}{theorem}

\aliascntresetthe{defs}

\newtheorem{defs*}[theorem]{*Definitions}

\newaliascnt{example}{theorem}
\newtheorem{example}[example]{Example}
\aliascntresetthe{example}

\newaliascnt{exercise}{theorem}

\aliascntresetthe{exercise}

\newaliascnt{note}{theorem}

\aliascntresetthe{note}

\newaliascnt{remark}{theorem}
\newtheorem{remark}[remark]{Remark}
\aliascntresetthe{remark}

\newaliascnt{notation}{theorem}

\aliascntresetthe{notation}

\title{The Arboreal Gromov--Hausdorff Distance}
\author{Facundo M\'emoli\thanks{\raggedright Department of Mathematics, Rutgers University,
Piscataway, NJ 08854, USA. \protect\\ Email:
\href{mailto:facundo.memoli@gmail.com}{facundo.memoli@gmail.com}.}
\and
Sa\'ul Rodr\'iguez-Mart\'in\thanks{\raggedright Department of Mathematics, The Ohio State
University, Columbus, OH 43210, USA. \protect\\ Email:
\href{mailto:rodriguezmartin.1@osu.edu}{rodriguezmartin.1@osu.edu}.}
\and
Zhengchao Wan\thanks{\raggedright Department of Mathematics, University of Missouri,
Columbia, MO 65211, USA. \protect\\Email:
\href{mailto:zwan@missouri.edu}{zwan@missouri.edu}.}}
\date{\today}

\makeatletter
\newsavebox{\dght@imagebox}
\newdimen\dght@imagewidth
\newdimen\dght@imageheight
\newcommand{\dghtInlineImage}[4]{\begingroup
  \dght@imagewidth=#1\relax
  \dght@imageheight=\dimexpr\dght@imagewidth*#3/#2\relax
  \setbox\dght@imagebox=\hbox to \dght@imagewidth{\rule{0pt}{\dght@imageheight}\pdfliteral{q
      \strip@pt\dimexpr\dght@imagewidth*7200/7227\relax\space 0 0
      \strip@pt\dimexpr\dght@imageheight*7200/7227\relax\space 0 0 cm
      /DghtImage Do Q}\hss}\immediate\pdfxform resources{/XObject << /DghtImage #4 0 R >>}\dght@imagebox
  \leavevmode\pdfrefxform\pdflastxform
  \endgroup
}
\makeatother

\begin{document}

\maketitle

\begin{abstract}
We introduce an arboreal variant of the Gromov--Hausdorff distance by
requiring the common ambient space to be a metric tree. For compact metric
trees, the resulting unpointed and pointed distances are genuine metrics
and admit optimal ambient realizations. We characterize them intrinsically
through optimal common subtrees and, in the pointed case, through a class
of subtree-projection correspondences and an associated distortion. For
finite metric trees, the common-subtree formula yields an exact
polynomial-time algorithm. We also compare
the arboreal distance with the ordinary Gromov--Hausdorff distance and
study the resulting spaces of trees: they are complete geodesic metric
spaces, but they are not locally compact and need not have unique geodesics.
\end{abstract}

\tableofcontents

\section{Introduction}

Metric trees provide a tractable setting in which metric geometry,
combinatorial structure, and optimization interact. They arise both as
spaces in their own right and as representations of more general metric
data. The ordinary Gromov--Hausdorff distance compares compact metric
spaces by embedding them into an arbitrary common ambient space. Even when
the two spaces are trees, such an ambient space need not retain any tree
structure, and the comparison need not reveal which parts of the two trees
are geometrically shared.

Finite edge-weighted trees are basic objects in phylogenetics and in the
geometry of tree-valued data; the construction of geometric spaces in
which such trees can be compared already plays a central role in the BHV
theory of phylogenetic tree space \cite{BHV01}. More general compact real
trees also arise naturally in probability and as limits of finite trees
\cite{EPW06}. These settings motivate distances that compare trees as
geometric objects while retaining their branching structure.

The ordinary Gromov--Hausdorff distance is computationally intractable even
for finite inputs. Schmiedl established strong inapproximability results for
finite metric spaces \cite{Schmiedl17}, and this obstruction persists under
the severe restriction to trees: Agarwal--Fox--Nath--Sidiropoulos--Wang
proved that approximating the Gromov--Hausdorff distance within any factor
strictly smaller than three is NP-hard for geodesic metric trees
\cite{AFNSW18}. Farahbakhsh Touli and Wang~\cite{FTW19} gave a fixed-parameter
tractable factor-$14$ approximation for the ordinary Gromov--Hausdorff
distance between finite metric trees.
In contrast, the ambient-tree restriction introduced below
produces a genuine metric on compact metric trees whose restriction to
finite metric trees is exactly computable in polynomial time. Thus
tractability is obtained neither by discretizing nor by approximating the
ordinary distance, but by adapting the admissible ambient geometry to the
class of objects being compared.

Restricting the admissible ambient geometry in a Gromov--Hausdorff-type
comparison is part of a broader program of category-sensitive variants. In
the Euclidean setting, \cite{Memoli08Euclidean} introduced a
Euclidean-restricted formulation, identified it with Hausdorff distance
modulo Euclidean isometries, and related its computation to Euclidean
distance-matrix completion. The present construction follows the same
viewpoint with metric trees, rather than Euclidean spaces, as the admissible
ambient category.

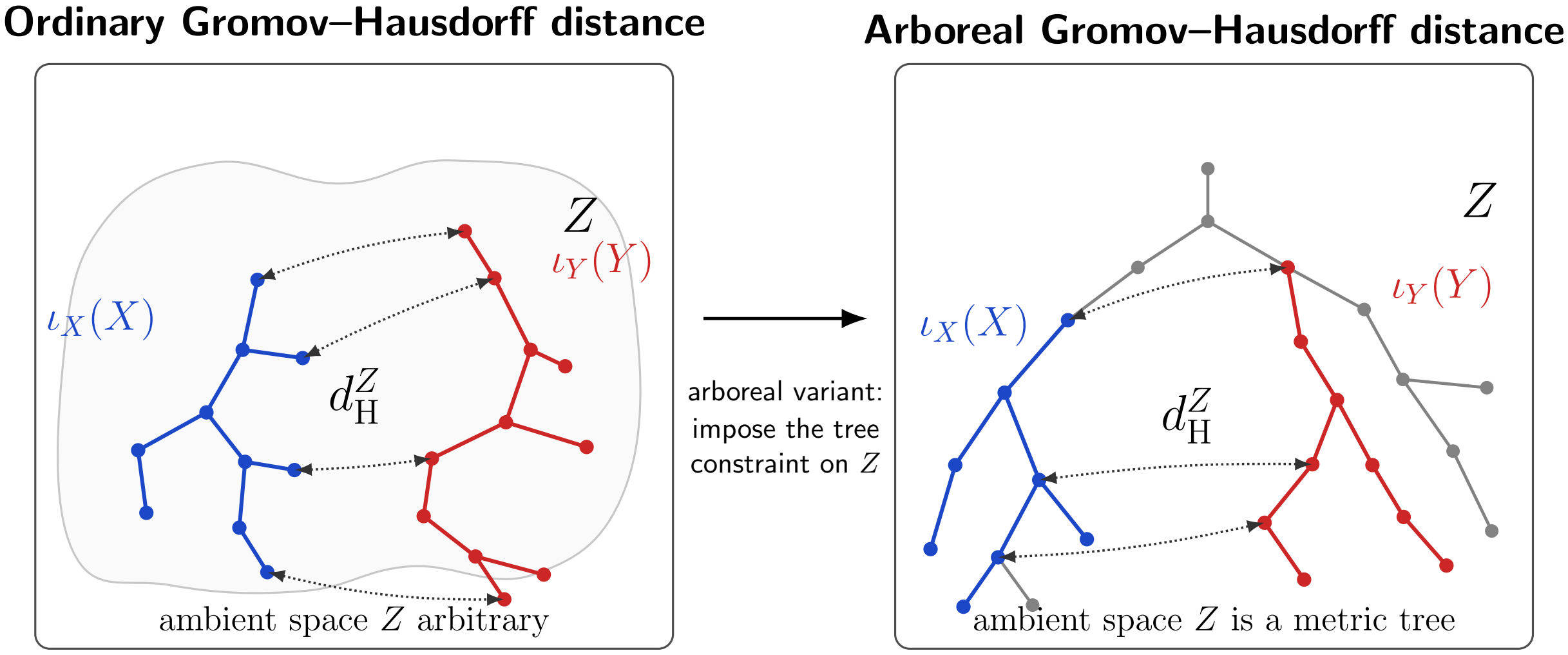
\begin{figure}[H]
    \centering
    \resizebox{\textwidth}{!}{\begingroup
\definecolor{Xblue}{RGB}{28,72,200}
\definecolor{Yred}{RGB}{205,38,38}
\definecolor{ambientgray}{RGB}{130,130,130}

\begin{tikzpicture}[
  x=1cm,
  y=1cm,
  panel/.style={draw=black!70, rounded corners=5pt, line width=.7pt},
  ambient edge/.style={draw=ambientgray, line width=1.05pt},
  X edge/.style={draw=Xblue, line width=1.35pt},
  Y edge/.style={draw=Yred, line width=1.35pt},
  ambient vertex/.style={circle, fill=ambientgray, inner sep=1.65pt},
  X vertex/.style={circle, fill=Xblue, inner sep=1.75pt},
  Y vertex/.style={circle, fill=Yred, inner sep=1.75pt},
  GH distance/.style={draw=black!80, densely dotted, line width=.8pt,
                    {Latex[length=2.1mm]}-{Latex[length=2.1mm]}},
  every node/.style={font=\sffamily}
]

\draw[panel] (0,3.55) rectangle (7.75,10.65);
\node[font=\sffamily\bfseries\large, anchor=south,
      inner sep=0pt, outer sep=0pt, yshift=2.5mm] at (3.875,10.65)
  {Ordinary Gromov--Hausdorff distance};

\path[draw=black!22, fill=black!2, line width=.7pt]
  plot[smooth cycle, tension=.72] coordinates {
    (0.45,4.75) (0.35,7.15) (0.85,8.75) (2.15,9.45)
    (3.70,9.20) (5.05,9.48) (6.75,9.10) (7.30,7.55)
    (7.15,5.45) (6.05,4.45) (4.55,4.55) (3.25,4.25)
    (1.65,4.32)
  };
\node[font=\rmfamily\itshape\Large] at (6.62,8.82) {$Z$};

\coordinate (x0) at (2.08,6.42);
\coordinate (x1) at (1.25,5.96);
\coordinate (x2) at (1.35,5.20);
\coordinate (x3) at (2.55,5.82);
\coordinate (x4) at (3.15,5.72);
\coordinate (x5) at (2.48,5.02);
\coordinate (x6) at (2.82,4.48);
\coordinate (x7) at (2.52,7.18);
\coordinate (x8) at (2.70,8.03);
\coordinate (x9) at (3.25,7.08);

\foreach \a/\b in {x0/x1,x1/x2,x0/x3,x3/x4,x3/x5,x5/x6,x0/x7,x7/x8,x7/x9}
  \draw[X edge] (\a)--(\b);
\foreach \p in {x0,x1,x2,x3,x4,x5,x6,x7,x8,x9}
  \node[X vertex] at (\p) {};
\node[font=\rmfamily\large, text=Xblue, anchor=east] at (1.62,7.55)
  {$\iota_X(X)$};

\coordinate (y0) at (5.72,6.30);
\coordinate (y1) at (4.82,5.86);
\coordinate (y2) at (4.72,5.16);
\coordinate (y3) at (5.35,4.67);
\coordinate (y4) at (5.70,4.15);
\coordinate (y5) at (6.18,4.45);
\coordinate (y6) at (6.02,7.18);
\coordinate (y7) at (5.58,8.05);
\coordinate (y8) at (5.22,8.62);
\coordinate (y9) at (6.44,6.98);
\coordinate (y10) at (6.70,6.00);

\foreach \a/\b in {y0/y1,y1/y2,y2/y3,y3/y4,y3/y5,y0/y6,y6/y7,y7/y8,y6/y9,y0/y10}
  \draw[Y edge] (\a)--(\b);
\foreach \p in {y0,y1,y2,y3,y4,y5,y6,y7,y8,y9,y10}
  \node[Y vertex] at (\p) {};
\node[font=\rmfamily\large, text=Yred, anchor=west] at (6.12,8.25)
  {$\iota_Y(Y)$};

\draw[GH distance] (x8) to[bend left=7] (y8);
\draw[GH distance] (x9) to[bend left=4] (y7);
\draw[GH distance] (x4) to[bend right=3] (y1);
\draw[GH distance] (x6) to[bend right=7] (y4);
\node[font=\rmfamily\Large, fill=black!2, inner sep=1pt] at (3.88,6.62)
  {$d_{\mathrm H}^Z$};

\node[font=\rmfamily\normalsize] at (3.875,3.88)
  {ambient space $Z$ arbitrary};

\draw[-{Latex[length=3.2mm]}, line width=1.05pt] (8.12,7.56)--(10.12,7.56);
\node[align=center, font=\sffamily\footnotesize] at (9.12,6.25)
  {arboreal variant:\\[1pt] impose the tree\\ constraint on $Z$};

\draw[panel] (10.45,3.55) rectangle (18.20,10.65);
\node[font=\sffamily\bfseries\large, anchor=south,
      inner sep=0pt, outer sep=0pt, yshift=2.5mm] at (14.325,10.65)
  {Arboreal Gromov--Hausdorff distance};

\coordinate (a0)  at (14.25,9.38);
\coordinate (a1)  at (14.25,8.74);
\coordinate (a2)  at (13.40,8.18);
\coordinate (a3)  at (12.55,7.54);
\coordinate (a4)  at (11.78,6.66);
\coordinate (a5)  at (11.18,5.78);
\coordinate (a6)  at (10.88,4.76);
\coordinate (a7)  at (12.20,5.60);
\coordinate (a8)  at (12.78,4.88);
\coordinate (a9)  at (11.70,4.66);
\coordinate (a10) at (11.28,4.06);
\coordinate (a11) at (12.12,4.08);

\coordinate (c1)  at (15.22,8.18);
\coordinate (c2)  at (16.15,7.67);
\coordinate (c3)  at (16.62,6.82);
\coordinate (c4)  at (17.23,5.95);
\coordinate (c5)  at (17.70,4.98);
\coordinate (c6)  at (17.64,6.72);

\coordinate (d1)  at (15.38,7.28);
\coordinate (d2)  at (15.82,6.57);
\coordinate (d3)  at (15.52,5.79);
\coordinate (d4)  at (14.94,5.08);
\coordinate (d5)  at (15.42,4.39);
\coordinate (e1)  at (16.25,5.78);
\coordinate (e2)  at (16.63,5.15);
\coordinate (e3)  at (17.15,4.56);

\foreach \a/\b in {
  a0/a1,a1/a2,a2/a3,a3/a4,a4/a5,a5/a6,a4/a7,a7/a8,
  a7/a9,a9/a10,a9/a11,
  a1/c1,c1/c2,c2/c3,c3/c4,c4/c5,c3/c6,
  c1/d1,d1/d2,d2/d3,d3/d4,d4/d5,d2/e1,e1/e2,e2/e3}
  \draw[ambient edge] (\a)--(\b);

\foreach \p in {a0,a1,a2,a3,a4,a5,a6,a7,a8,a9,a10,a11,
                  c1,c2,c3,c4,c5,c6,d1,d2,d3,d4,d5,e1,e2,e3}
  \node[ambient vertex] at (\p) {};

\foreach \a/\b in {a3/a4,a4/a5,a5/a6,a4/a7,a7/a8,a7/a9,a9/a10}
  \draw[X edge] (\a)--(\b);
\foreach \p in {a3,a4,a5,a6,a7,a8,a9,a10}
  \node[X vertex] at (\p) {};

\foreach \a/\b in {c1/d1,d1/d2,d2/d3,d3/d4,d4/d5,d2/e1,e1/e2,e2/e3}
  \draw[Y edge] (\a)--(\b);
\foreach \p in {c1,d1,d2,d3,d4,d5,e1,e2,e3}
  \node[Y vertex] at (\p) {};

\node[font=\rmfamily\large, text=Xblue, anchor=east] at (12.23,7.48)
  {$\iota_X(X)$};
\node[font=\rmfamily\large, text=Yred, anchor=west] at (16.33,7.94)
  {$\iota_Y(Y)$};
\node[font=\rmfamily\itshape\Large] at (17.55,9.00) {$Z$};

\draw[GH distance] (a3) to[bend left=8] (c1);
\draw[GH distance] (a7) to[bend left=4] (d3);
\draw[GH distance] (a9) to[bend right=5] (d4);
\node[font=\rmfamily\Large, fill=white, inner sep=1pt] at (14.00,6.38)
  {$d_{\mathrm H}^Z$};

\node[font=\rmfamily\normalsize] at (14.325,3.88)
  {ambient space $Z$ is a metric tree};

\node[
  draw=black!85,
  rounded corners=4pt,
  line width=.8pt,
  inner xsep=11pt,
  inner ysep=8pt,
  font=\rmfamily\Large
] at (9.10,2.27) {$\displaystyle
  d_{\mathrm{GH}}^{\mathcal{T}}(X,Y)
  :=
  \inf_{Z,\,\iota_X,\,\iota_Y}
  d_{\mathrm H}^Z\!\bigl(\iota_X(X),\iota_Y(Y)\bigr)$
};

\node[align=center, text width=17.5cm, font=\rmfamily\normalsize] at (9.10,0.87) {where the infimum is over complete metric trees $Z$ and isometric embeddings
  $\iota_X\colon X\to Z$ and $\iota_Y\colon Y\to Z$.
};

\end{tikzpicture}
\endgroup
    }
    \caption{The arboreal Gromov--Hausdorff distance restricts the ambient
    space in the ordinary Gromov--Hausdorff construction to be a complete
    metric tree.}
    \label{fig:arboreal-gh-overview}
\end{figure}

In this paper we impose an intrinsic ambient restriction: the common
ambient space must itself be a metric tree (\Cref{fig:arboreal-gh-overview}).

The resulting \emph{arboreal Gromov--Hausdorff distance}\footnote{The term
\emph{arboreal} comes from the Latin \emph{arbor}, meaning tree: the name
emphasizes that the comparison itself takes place in tree geometry, not
merely that the two input spaces happen to be trees.} is therefore no smaller than the ordinary
Gromov--Hausdorff distance.  Its additional structure leads to an internal
description. An intersecting ambient realization is equivalent to a pair
of isometric subtrees, one in each input tree, and the Hausdorff cost is the
larger of the two distances from the input trees to these common cores.
Thus computing the distance becomes an optimal common-subtree problem.
For the trees in \Cref{fig:ta-family}, with two
unit arms at each end of a central edge, changing the length of that edge
from \(a\) to \(b\) gives ordinary Gromov--Hausdorff distance
\(\lvert a-b\rvert/2\) and arboreal distance \(1\) whenever
\(a,b\in[0,1/2]\) are distinct (\Cref{ex:saul-precompactness}).

We give a systematic study of the arboreal Gromov--Hausdorff distance from
both the geometric and the computational perspectives. The common-subtree
characterization yields an exact algorithm for finite trees. We also study
the geometry that the distance induces on the space of compact metric trees, including its
geodesics and the characterization of its precompact families.

First, the unpointed and pointed arboreal
distances are metrics on isometry classes of compact metric trees, and
their defining infima are attained. Second, both distances admit exact
common-subtree formulas. Third, for finite trees these formulas lead to a
polynomial-time algorithm: a rooted dynamic program is combined with a
finite reduction for the choice of roots and an explicit treatment of
common segments.\footnote{The companion
repository at \url{https://github.com/ndag/dGH-T} provides a Python
implementation for trees with rational edge lengths, reproducible
experiments, and a link to the interactive demo.}
Fourth, the pointed distance (\Cref{def:arboreal-gh})
is the minimum arboreal distortion (\Cref{def:arboreal-distortion-correspondence})
over all correspondences (see \Cref{subsec:hausdorff-gh-distances}), and this
distortion is finite precisely for subtree-projection correspondences
(\Cref{def:subtree-projection-correspondence}). Finally, both moduli spaces are
complete, geodesic, and nowhere locally compact. In each, every pair of
distinct points is joined by uncountably many geodesics.

The paper is organized as follows. After reviewing metric trees and their
basic constructions in \Cref{sec:metric-tree-preliminaries}, we establish the
metric properties of the arboreal distances in \Cref{sec:arboreal-distance}.
We prove the common-subtree characterization in \Cref{sec:common-subtree-characterization}
and the pointed distortion formula in \Cref{sec:pointed-distortion}.
In \Cref{sec:metric-geometry}, we study the metric geometry of the resulting
tree spaces and compare the arboreal and ordinary Gromov--Hausdorff distances.
Finally,
\Cref{sec:finite-tree-algorithm} develops the finite-tree algorithm and its
complexity bounds.

\subsection*{Acknowledgments}

\noindent\textbf{Funding.}
FM was supported by NSF grants CCF-2523653 and DMS-2524362.

\medskip
\noindent\textbf{AI assistance.}
OpenAI's ChatGPT and Codex were used to assist with manuscript editing and
formatting, LaTeX source organization, literature searches, checking
proofs and examples, and figure and table layout. The authors take full
responsibility for the manuscript and have checked its mathematical
results, proofs, and references.

\section{Preliminaries on Metric Trees}
\label{sec:metric-tree-preliminaries}

This section fixes the metric-tree terminology and notation used
throughout the paper. We first recall rooted trees, subtrees, and metric
projection, then review Hausdorff and Gromov--Hausdorff distances. We next
collect the tree constructions needed for ambient realizations and close
with formulas for Hausdorff distance that are specific to trees.

\subsection{Metric Trees, Rooted Trees, and Subtrees}

The standard real-tree framework used below, including the unique-geodesic
and four-point characterizations and the terminology for rooted trees and
subtrees, is reviewed in \cite[Sections~2.1, 2.3, and 2.5]{EPW06}.

A \emph{metric tree} is a geodesic metric space $(X,d_X)$ satisfying the
four-point condition: for every $x_1,x_2,x_3,x_4\in X$,
\begin{equation*}
d_X(x_1,x_2)+d_X(x_3,x_4)
\leq
\max\left\{
d_X(x_1,x_3)+d_X(x_2,x_4),
d_X(x_1,x_4)+d_X(x_2,x_3)
\right\}.
\end{equation*}
Equivalently, any two distinct points $x,x'\in X$ are joined by a unique arc, and
this arc is isometric to the interval $[0,d_X(x,x')]$. We denote this arc by
$[x,x']$. All metric trees in this paper are assumed to be nonempty. We usually omit the distance and call the metric tree $X$ instead of $(X,d_X)$.

Let $\mathfrak T$ denote the set of isometry classes of compact metric
trees and let $\mathfrak T^*$ denote the set of pointed-isometry classes of
compact rooted metric trees. 

A \emph{subtree} of $X$ is a nonempty closed subset $A\subseteq X$ such
that $[a,a']\subseteq A$ for every $a,a'\in A$. It is itself a metric tree
with the restricted metric.

A \emph{pointed metric space} $(X,d_X,x_0)$, or just $(X,x_0)$, consists of a metric space $X$ and 
a distinguished point $x_0\in X$. Usually we omit the metric $d_X$ and call metric trees $X$ and pointed metric trees $(X,x_0)$.
When $X$ is a metric tree, we call
$(X,x_0)$ a \emph{rooted tree} and call $x_0$ its root. A map between
pointed metric spaces is understood to preserve the distinguished points.
The degree $\deg_X(x)$ of $x\in X$ is the number of connected components of
$X\setminus\{x\}$. Points of degree one are \emph{leaves}, and points of degree at
least three are \emph{branch points}.

We collect some well-known elementary tree facts which are used repeatedly later in the paper.

\begin{proposition}[Elementary facts]
\label{prop:elementary-tree-facts}
\label{lem:elementary-tree-geometry}
Let $X$ be a metric tree.
\begin{enumerate}[label=\textup{(\roman*)}]
\item\label{item:segment-intersections}
The nonempty intersection of two segments in $X$ is a segment.

\item\label{item:tree-triples}
For all $x,y,z\in X$,
\begin{equation*}
[x,y]\subseteq[x,z]\cup[y,z].
\end{equation*}
Moreover, there is a unique point $m(x,y,z)\in X$, called the \emph{median} of
$x,y,z$, such that
\begin{equation*}
[x,y]\cap[y,z]\cap[z,x]=\{m(x,y,z)\}.
\end{equation*}

\item\label{item:tree-components}
Fix $x_0\in X$. For each $y\in X\setminus\{x_0\}$, the connected
component of $X\setminus\{x_0\}$ containing $y$ is
\begin{equation*}
\bigl\{z\in X\setminus\{x_0\}:
[x_0,y]\cap[x_0,z]\neq\{x_0\}\bigr\}.
\end{equation*}
Therefore, if $x,y,z\in X$ are pairwise distinct, then 
 $y$ and $z$ lie in different connected components of
$X\setminus\{x\}$ if and only if $x\in[y,z]$. In particular, if $d_X(y,z)<d_X(x,y)$, then $y,z$ lie in the same connected component of $X\setminus\{x\}$.

\item\label{item:tree-convexity}
A nonempty subset $C\subseteq X$ is connected if and only if it is
geodesically convex. In this case, $\overline C$ is a subtree of $X$.
\end{enumerate}
\end{proposition}

\begin{proof}
For \ref{item:segment-intersections}, let $I$ and $J$ be segments with
nonempty intersection.
If $p,q\in I\cap J$, then the subarcs of $I$ and $J$ joining $p$ to $q$
coincide by uniqueness of arcs, and hence lie in $I\cap J$. Thus
$I\cap J$ is connected, and therefore a subsegment of both $I$ and $J$.

For \ref{item:tree-triples}, \ref{item:segment-intersections} gives
$[z,x]\cap[z,y]=[z,m]$ for some $m\in X$. The union
$[x,m]\cup[m,y]$ is an arc from $x$ to $y$, so uniqueness of arcs gives
$[x,y]=[x,m]\cup[m,y]\subseteq[x,z]\cup[y,z]$. Moreover, the three
segments $[m,x]$, $[m,y]$, and $[m,z]$ meet pairwise only at $m$.
Consequently,
\begin{equation*}
[x,y]\cap[y,z]\cap[z,x]=\{m\},
\end{equation*}
which also proves the uniqueness of the median.

For \ref{item:tree-components}, define a relation $\sim$ on
$X\setminus\{x_0\}$ by
declaring that $y\sim z$ if
$[x_0,y]\cap[x_0,z]\neq\{x_0\}$. This relation is well defined, since both
segments contain $x_0$, and the condition simply says that their intersection
contains another point. Reflexivity and symmetry are immediate. If $y\sim z$
and $z\sim u$, then $[x_0,y]$ and $[x_0,u]$ both contain a nontrivial
subsegment $[x_0,w]$ of $[x_0,z]$, so $y\sim u$.

If $y\sim z$ and $w\neq x_0$ belongs to
$[x_0,y]\cap[x_0,z]$, then the concatenation
$[y,w]\cup[w,z]$ lies in the equivalence class of $y$. Thus every
equivalence class is connected. It is also open: if $z\not\sim y$, then
$[y,x_0]\cup[x_0,z]$ is the arc $[y,z]$, and hence
\begin{equation*}
d_X(y,z)=d_X(y,x_0)+d_X(x_0,z)\geq d_X(y,x_0).
\end{equation*}
Therefore the open ball of radius $d_X(y,x_0)$ about $y$ is contained in
the class of $y$. Thus the equivalence classes are open and connected, and
hence they are the connected components of $X\setminus\{x_0\}$.

Taking $x_0=x$, we see that $y$ and $z$ lie in different components of
$X\setminus\{x\}$ exactly when
$[x,y]\cap[x,z]=\{x\}$. By \ref{item:tree-triples}, the latter condition
holds exactly when $x\in[y,z]$.

For \ref{item:tree-convexity}, a geodesically convex set is path connected.
Conversely,
if a connected set $C$ contains $x$ and $z$ but omits some
$y\in[x,z]$, then \ref{item:tree-components} places $x$ and $z$ in different
components of $X\setminus\{y\}$, contradicting the connectedness of $C$.
Finally, if $C$ is connected, then so is $\overline C$; by the equivalence
just proved, $\overline C$ is geodesically convex and hence is a subtree.
\end{proof}

\begin{proposition}[Subtree facts]
\label{prop:subtree-facts}
\label{lem:SegmentBetweenSubtrees}
Let $X$ be a metric tree.
\begin{enumerate}[label=\textup{(\roman*)}]
\item\label{item:subtree-intersections}
Every nonempty intersection of subtrees of $X$ is a subtree. If
$A,B\subseteq X$ are subtrees with $A\cap B\neq\varnothing$, then
$A\cup B$ is a subtree.

\item\label{item:subtree-helly}
Every finite family of pairwise-intersecting subtrees of $X$ has nonempty
intersection.

\item\label{item:subtree-bridges}
\emph{(Bridges between subtrees)} If $A,B\subseteq X$ are subtrees such
that $A\cap B$ contains at most one point, then there exist unique points
$a_0\in A$ and $b_0\in B$ such that
\begin{equation*}
d_X(a_0,b_0)=\min\{d_X(a,b):a\in A,\ b\in B\}.
\end{equation*}
Moreover, for all $a\in A$ and $b\in B$, the segment $[a,b]$ contains
$[a_0,b_0]$, and therefore
\begin{equation*}
d_X(a,b)=d_X(a,a_0)+d_X(a_0,b_0)+d_X(b_0,b).
\end{equation*}
\end{enumerate}
\end{proposition}

\par\medskip
\noindent\begin{minipage}{\linewidth}
    \color{black}
    \centering
\begin{tikzpicture}[
    x=1cm,y=1cm,line cap=round,line join=round,
    tree edge/.style={draw=black!70,line width=0.85pt},
    bridge/.style={draw=black,line width=2pt},
    A edge/.style={draw=blue!65!black,line width=0.95pt},
    B edge/.style={draw=green!40!black,line width=0.95pt},
    selected path/.style={line width=2pt},
    vertex/.style={circle,fill=black,inner sep=1.6pt}
]
    \node[text=blue!65!black] at (-5.8,1.78) {$A$};
    \node[text=green!40!black] at (5.6,1.78) {$B$};

    \coordinate (a0) at (-1.9,0);
    \coordinate (a1) at (-3.35,0.75);
    \coordinate (a) at (-4.75,1.35);
    \coordinate (a2) at (-3.7,-0.75);
    \coordinate (b0) at (1.9,0);
    \coordinate (b1) at (3.35,-0.65);
    \coordinate (b) at (4.9,-1.05);
    \coordinate (b2) at (3.7,0.95);

    \draw[A edge] (a0)--(a1)--(a)--(-5.55,1.05);
    \draw[A edge] (a)--(-5.25,1.85);
    \draw[A edge] (a1)--(-3.75,1.7);
    \draw[A edge] (a0)--(a2)--(-5.35,-1.3);
    \draw[A edge] (a2)--(-4.7,-0.35);
    \draw[A edge] (a2)--(-3.8,-1.4);
    \draw[B edge] (b0)--(b1)--(b)--(5.6,-1.4);
    \draw[B edge] (b)--(5.45,-0.5);
    \draw[B edge] (b1)--(3.45,-1.4);
    \draw[B edge] (b0)--(b2)--(4.45,1.8);
    \draw[B edge] (b2)--(5.25,1.1);
    \draw[B edge] (b2)--(3.2,1.75);

    \draw[tree edge] (-0.55,0)--(-0.8,1.05)--(-1.25,1.6);
    \draw[tree edge] (-0.8,1.05)--(-0.25,1.65);
    \draw[tree edge] (0.7,0)--(0.95,-0.8)--(0.35,-1.35);
    \draw[tree edge] (0.95,-0.8)--(1.35,-1.25);
    \node[text=black!70] at (0.65,1.75) {$X$};

    \draw[A edge,selected path] (a)--(a1)--(a0);
    \draw[bridge] (a0)--(b0);
    \draw[B edge,selected path] (b0)--(b1)--(b);
    \node[inner sep=2pt]
        at (0,0.36) {$[a_0,b_0]$};

    \node[vertex,fill=blue!65!black,label=above:{$a$}] at (a) {};
    \node[vertex,fill=blue!65!black,label={[label distance=1pt]below:{$a_0$}}] at (a0) {};
    \node[vertex,fill=green!40!black,label={[label distance=1pt]below:{$b_0$}}] at (b0) {};
    \node[vertex,fill=green!40!black,label=below left:{$b$}] at (b) {};

    \node at (0,-2.35)
        {$[a,b]=[a,a_0]\cup[a_0,b_0]\cup[b_0,b]$};
    \node at (0,-2.95)
        {$d_X(a,b)=
        {\color{blue!65!black}d_X(a,a_0)}+
        d_X(a_0,b_0)+
        {\color{green!40!black}d_X(b_0,b)}$};
\end{tikzpicture}\kern\fontdimen2
    \captionsetup{hypcap=false}
    \captionof{figure}{The bridge $[a_0,b_0]$ of
    \Cref{prop:subtree-facts}\ref{item:subtree-bridges},
    contained in every segment $[a,b]$.}
    \label{fig:subtree-bridges}
\end{minipage}
\par\medskip

\begin{proof}
For \ref{item:subtree-intersections}, a nonempty intersection of subtrees
is closed and geodesically convex, so it is a subtree. If $A,B$ are subtrees and $A\cap B\neq\varnothing$, then the union $A\cup B$ is closed and connected, so it is a subtree.

For \ref{item:subtree-helly}, suppose that a finite pairwise-intersecting
family with empty intersection has minimal cardinality, and write it as
$A_1,\ldots,A_n$. Necessarily $n\geq3$. For each $i$, choose
\begin{equation*}
x_i\in\bigcap_{j\neq i}A_j.
\end{equation*}
The median $m(x_1,x_2,x_3)$ from
\Cref{prop:elementary-tree-facts}\ref{item:tree-triples} belongs to every
$A_i$, a contradiction.

For \ref{item:subtree-bridges}, fix $a\in A$ and $b\in B$. Since
$A\cap[a,b]$ and $B\cap[a,b]$ are nonempty closed subsets of the compact
segment $[a,b]$, let $a_0$ be the last point of $A\cap[a,b]$ toward $b$,
and let $b_0$ be the first point of $B\cap[a,b]$ from $a$. For any
$a'\in A$ and $b'\in B$, the set
$[a',a_0]\cup[a_0,b_0]\cup[b_0,b']$ is an arc from $a'$ to $b'$, since
the outer segments lie in $A$ and $B$, respectively, the interior of the
middle segment is disjoint from both subtrees, and $A\cap B$ contains at
most one point. It therefore equals $[a',b']$. The claimed containment and
minimum formula follow, and equality is possible only for $a'=a_0$ and
$b'=b_0$.
\end{proof}

It follows from \Cref{prop:subtree-facts}\ref{item:subtree-bridges} that,
if $A\subseteq X$ is a
subtree, then every $x\in X$ has a unique nearest point in $A$: this is
$x$ itself when $x\in A$, and otherwise it is the endpoint in $A$ supplied
by the same result applied to $A$ and $\{x\}$. We denote the
resulting nearest-point projection by
\begin{equation*}
\pi_A:X\longrightarrow A.
\end{equation*}

\begin{proposition}[Subtree projections and gates]
\label{prop:subtree-projection-gates}
\label{prop:subtree-projection-gates-blue}
\label{lem:subtree-projection-gates}
Let $A$ be a subtree of a metric tree $X$.
\begin{enumerate}[label=\textup{(\roman*)}]
\item\label{item:subtree-gate-property}
For every $x\in X$, the point $p:=\pi_A(x)$ is characterized by the
\emph{gate property}
\begin{equation}
\label{eq:subtree-gate-property}
p\in[x,a]
\quad\text{and}\quad
d_X(x,a)=d_X(x,p)+d_X(p,a)
\textup{ for all }a\in A.
\end{equation}

\item\label{item:subtree-projection-components}
If $U$ is a
connected component of $X\setminus A$, then $\pi_A$ is constant on $U$ and
\begin{equation}
\label{eq:component-unique-gate}
\overline U\cap A=\{\pi_A(x)\}
\qquad\text{for all }x\in U.
\end{equation}

\item\label{item:subtree-projection-lipschitz}
The projection $\pi_A:X\to A$ is $1$-Lipschitz.
\end{enumerate}
\end{proposition}

\begin{proof}
For \ref{item:subtree-gate-property}, the claim is immediate when $x\in A$.
Otherwise, \Cref{prop:subtree-facts}\ref{item:subtree-bridges}, applied to
$A$ and $\{x\}$, says that every segment $[x,a]$, $a\in A$, contains
$[x,p]$. This gives \eqref{eq:subtree-gate-property}; it also gives
$d_X(x,q)>d_X(x,p)$ for every $q\in A\setminus\{p\}$, proving uniqueness.

For \ref{item:subtree-projection-components},
\Cref{prop:elementary-tree-facts}\ref{item:tree-convexity} shows that
$\overline U$ is a subtree. The
intersection $A\cap\overline U$ is nonempty: for $x\in U$ and $a\in A$,
the segment $[x,a]$ meets $A$ for the first time at a point of
$\overline U$, namely $\pi_A(x)$. Moreover, $A\cap\overline U$ contains at most one point. Indeed, if distinct
$r,s\in A\cap\overline U$ existed, then
\Cref{prop:elementary-tree-facts}\ref{item:tree-components} shows that any
point in the interior of $[r,s]$ would separate points of $U$ sufficiently
close to $r$ and $s$, contradicting the connectedness of $U$.

For \ref{item:subtree-projection-lipschitz}, let $p:=\pi_A(x)$ and
$q:=\pi_A(y)$. If $p\neq q$, applying the gate property to $q\in A$ and
$p\in A$, respectively, gives $p\in[x,q]$ and $q\in[y,p]$. Hence the
unique arc $[x,y]$ passes through $p$ and $q$, so
$[p,q]\subseteq[x,y]$ and $d_X(p,q)\leq d_X(x,y)$. The same inequality is
immediate when $p=q$.
\end{proof}

For a compact metric tree $X$ and $x\in X$, define its height from $x$ by
\begin{equation*}
h_x(X):=\max_{y\in X}d_X(x,y),
\end{equation*}
and set
\begin{equation*}
\operatorname{diam}(X):=\max_{x,y\in X}d_X(x,y),
\qquad
\operatorname{rad}(X):=\min_{x\in X}h_x(X).
\end{equation*}
A point $c\in X$ satisfying $h_c(X)=\operatorname{rad}(X)$ is called a
\emph{center} of $X$. A segment $[a,b]\subseteq X$ is a
\emph{diameter segment} if
$d_X(a,b)=\operatorname{diam}(X)$.

\begin{lemma}[Center of a compact metric tree]
\label{lem:compact-tree-center}
Every compact metric tree $X$ has a unique center $c_X$. Moreover,
\begin{equation}
\label{eq:tree-radius-diameter}
\operatorname{rad}(X)=\frac12\operatorname{diam}(X),
\end{equation}
and $c_X$ is the midpoint of every diameter segment of $X$.
\end{lemma}

\begin{proof}
Compactness ensures that a diameter segment $[a,b]$ exists. Put
$L:=d_X(a,b)$ and let $c$ be its midpoint. For $x\in X$, let
$z:=m(a,b,x)$ and write
\begin{equation*}
t:=d_X(a,z),
\qquad
h:=d_X(z,x).
\end{equation*}
Since neither $[a,x]$ nor $[b,x]$ is longer than a diameter segment,
\begin{equation*}
t+h\leq L,
\qquad
L-t+h\leq L.
\end{equation*}
Thus $h\leq\min\{t,L-t\}$, and
\begin{equation*}
d_X(c,x)=\left|t-\frac L2\right|+h\leq\frac L2.
\end{equation*}
It follows that $h_c(X)\leq L/2$. Conversely, for every $q\in X$, the
triangle inequality gives
\begin{equation*}
L=d_X(a,b)\leq d_X(a,q)+d_X(q,b),
\end{equation*}
so $\max\{d_X(a,q),d_X(b,q)\}\geq L/2$. Hence
$\operatorname{rad}(X)=L/2$ and $c$ is a center.

If $q$ is any center, then
$d_X(a,q),d_X(q,b)\leq L/2$. As $d_X(a,b)=L$, both inequalities must be equalities, and
equality in the triangle inequality forces $q\in[a,b]$. Therefore $q=c$.
The center is unique, so the midpoint of every diameter segment is $c_X$.
\end{proof}

\subsection{Hausdorff and Gromov--Hausdorff Distances}
\label{subsec:hausdorff-gh-distances}

For a nonempty subset $A$ of a metric space $Z$ and $z\in Z$, write
\begin{equation*}
d_Z(z,A):=\inf_{a\in A}d_Z(z,a).
\end{equation*}
The Hausdorff distance between nonempty subsets $A,B\subseteq Z$ is
\begin{equation}
\label{eq:hausdorff-distance}
d_{\mathrm H}^Z(A,B)
:=
\max\left\{
\sup_{a\in A}d_Z(a,B),
\sup_{b\in B}d_Z(b,A)
\right\}.
\end{equation}
When one set is contained in the other, this reduces to
\begin{equation*}
A\subseteq B
\quad\Longrightarrow\quad
d_{\mathrm H}^Z(A,B)=\sup_{b\in B}d_Z(b,A).
\end{equation*}

A map $\iota:X\to Z$ is an \emph{isometric embedding} if
$d_Z(\iota(x),\iota(x'))=d_X(x,x')$ for all $x,x'\in X$. Recall that the
\emph{Gromov--Hausdorff distance} between compact metric spaces $X$ and $Y$ is
\begin{equation}
\label{eq:gh-distance}
d_{\mathrm{GH}}(X,Y)
:=
\inf_{Z,\iota_X,\iota_Y}
d_{\mathrm H}^Z\bigl(\iota_X(X),\iota_Y(Y)\bigr),
\end{equation}
where the infimum ranges over metric spaces $Z$ and isometric embeddings
$\iota_X:X\to Z$ and $\iota_Y:Y\to Z$.

A \emph{correspondence} between $X$ and $Y$ is a relation
$R\subseteq X\times Y$ whose two coordinate projections are surjective.
Its \emph{distortion} is
\begin{equation*}
\operatorname{dis}(R)
:=
\sup_{(x,y),(x',y')\in R}
\left|d_X(x,x')-d_Y(y,y')\right|.
\end{equation*}
The standard correspondence characterization of the Gromov--Hausdorff
distance is
\begin{equation}
\label{eq:gh-correspondence-formula}
d_{\mathrm{GH}}(X,Y)
=\frac12\inf_{R}\operatorname{dis}(R),
\end{equation}
where the infimum ranges over all correspondences between $X$ and $Y$;
see \cite[Theorem~7.3.25]{BBI}.

\subsection{Tree Constructions}

We record a number of constructions that will be used throughout the paper.

\begin{proposition}[Gluing a family along a common subtree]
\label{prop:tree-gluing}
Let $I$ be nonempty, let $(X_i)_{i\in I}$ be a family of metric trees, and
let $T$ be a nonempty complete metric tree equipped with isometric embeddings
\begin{equation*}
\iota_{X_i}^T:T\longrightarrow X_i,
\qquad\text{for all }i\in I.
\end{equation*}
Then there are a metric tree $Z$ and isometric embeddings
\begin{equation*}
\iota_Z^{X_i}:X_i\longrightarrow Z,
\qquad
\iota_Z^T:T\longrightarrow Z,
\end{equation*}
such that
\begin{equation*}
\iota_Z^{X_i}\circ\iota_{X_i}^T=\iota_Z^T
\qquad\text{for all }i\in I.
\end{equation*}
Moreover,
\begin{equation*}
Z=\bigcup_{i\in I}\iota_Z^{X_i}(X_i),
\end{equation*}
and, for distinct $i,j\in I$,
\begin{equation*}
\iota_Z^{X_i}(X_i)\cap\iota_Z^{X_j}(X_j)=\iota_Z^T(T),
\end{equation*}
and the metric of each factor is preserved:
\begin{equation*}
d_Z\bigl(\iota_Z^{X_i}(x),\iota_Z^{X_i}(x')\bigr)
=d_{X_i}(x,x')
\qquad\text{for all }x,x'\in X_i.
\end{equation*}
For $x\in X_i$, let $p_i(x)$ be its nearest-point projection onto
$\iota_{X_i}^T(T)$ and set
\begin{equation*}
\tau_x:=\bigl(\iota_{X_i}^T\bigr)^{-1}\bigl(p_i(x)\bigr)\in T.
\end{equation*}
If $i\neq j$, $x\in X_i$, and $y\in X_j$, then the cross-distance is
\begin{equation*}
\begin{aligned}
d_Z\bigl(\iota_Z^{X_i}(x),\iota_Z^{X_j}(y)\bigr)
={}&d_{X_i}\bigl(x,p_i(x)\bigr)+d_T(\tau_x,\tau_y)\\
&+d_{X_j}\bigl(p_j(y),y\bigr).
\end{aligned}
\end{equation*}
If every $X_i$ is complete, then $Z$ is complete.
\end{proposition}

\par\medskip
\noindent\begin{minipage}{\linewidth}
    \color{black}
    \centering
\begingroup
\color{black}
\begin{tikzpicture}[
    x=1cm,y=1cm,line cap=round,line join=round,
    first tree/.style={draw=blue!65!black,line width=1.1pt},
    second tree/.style={draw=green!40!black,line width=1.1pt},
    common tree/.style={draw=black,line width=2pt},
    embedding/.style={draw=black!50,line width=.8pt,
                       -{Latex[length=2.2mm]}},
    common point/.style={circle,fill=black,inner sep=1.6pt}
]
    \def\commontripod{\draw[common tree] (-1.1,0)--(1.1,0);
        \draw[common tree] (0,0)--(0,1.2);
        \foreach \p in {(-1.1,0),(0,0),(1.1,0),(0,1.2)}
            \node[common point] at \p {};
    }
    \def\firstbranches{\draw[first tree] (-1.1,0)--(-2.15,-.7)--(-2.45,-1.35);
        \draw[first tree] (-2.15,-.7)--(-2.85,-.55);
        \draw[first tree] (0,1.2)--(-.55,2)--(-1.1,2.25);
        \draw[first tree] (-.55,2)--(-.3,2.5);
        \draw[first tree] (1.1,0)--(2,-.65)--(2.7,-.55);
        \draw[first tree] (2,-.65)--(2.2,-1.25);
    }
    \def\secondbranches{\draw[second tree] (-1.1,0)--(-2,.65)--(-2.75,.85);
        \draw[second tree] (-2,.65)--(-2.2,1.25);
        \draw[second tree] (0,1.2)--(.7,2)--(.55,2.6);
        \draw[second tree] (.7,2)--(1.35,2.35);
        \draw[second tree] (1.1,0)--(2.2,.85)--(2.85,1.25);
    }

    \begin{scope}[shift={(-3.6,5.7)},scale=.8]
        \firstbranches
        \commontripod
        \node[text=blue!65!black] at (-2.4,2.45) {$X_1$};
        \node[below=7pt] at (0,0) {$\iota_{X_1}^T(T)$};
    \end{scope}
    \begin{scope}[shift={(3.6,5.7)},scale=.8]
        \secondbranches
        \commontripod
        \node[text=green!40!black] at (2.4,2.45) {$X_2$};
        \node[below=7pt] at (0,0) {$\iota_{X_2}^T(T)$};
    \end{scope}

    \draw[embedding] (-3.2,4.15)--(-1.45,2.8)
        node[midway,above right=2pt,text=black] {$\iota_Z^{X_1}$};
    \draw[embedding] (3.2,4.15)--(1.45,2.8)
        node[midway,above left=2pt,text=black] {$\iota_Z^{X_2}$};

    \begin{scope}
        \firstbranches
        \secondbranches
        \commontripod
        \node at (3.15,2.15) {$Z$};
        \node[below=7pt] at (0,0) {$\iota_Z^T(T)$};
    \end{scope}

    \node at (0,-2)
        {$\iota_Z^{X_1}(X_1)\cap\iota_Z^{X_2}(X_2)=\iota_Z^T(T)$};
\end{tikzpicture}
\endgroup
    \captionsetup{hypcap=false}
    
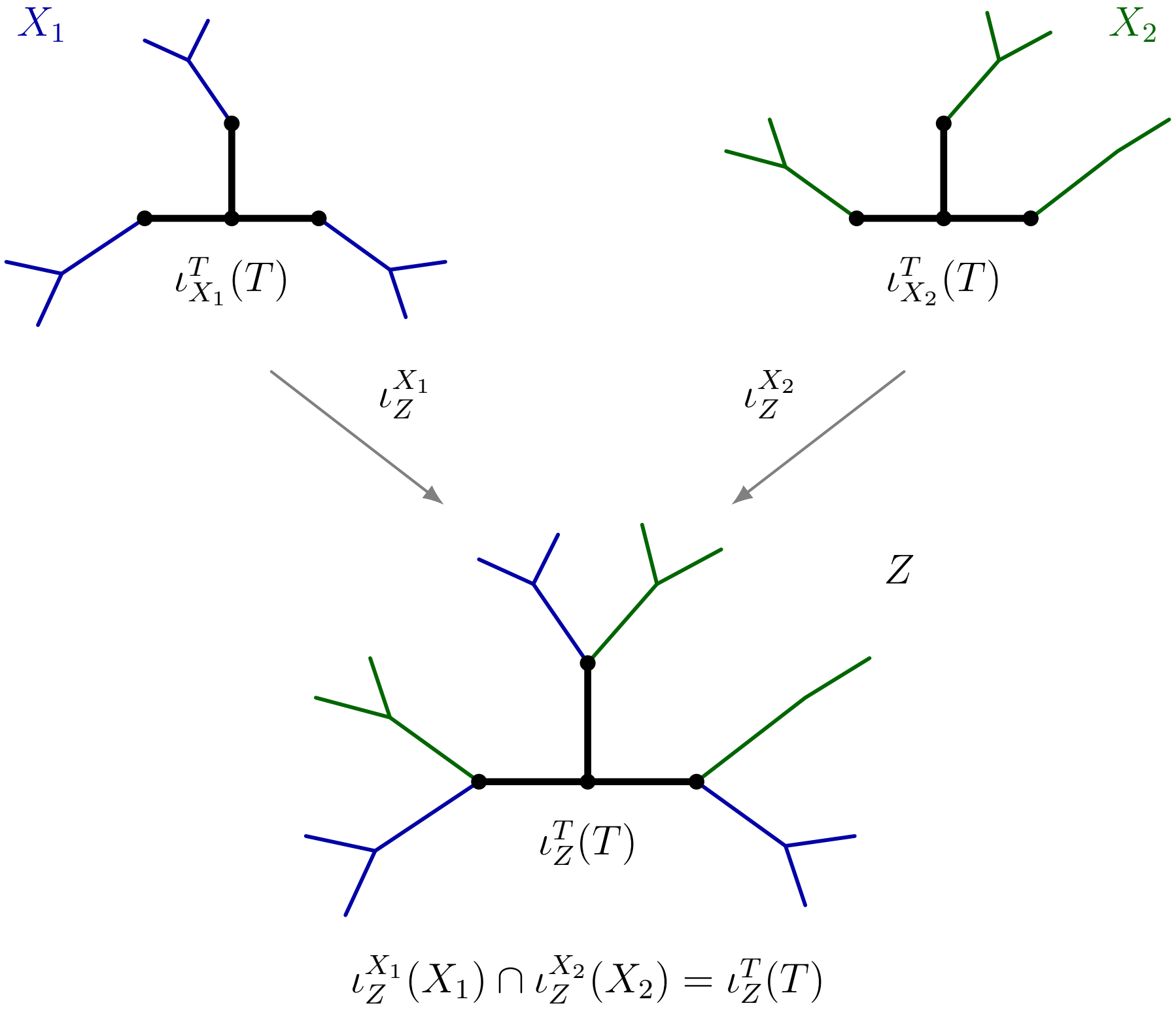
\captionof{figure}{The gluing construction of \Cref{prop:tree-gluing}
    for two trees $X_1,X_2$.}
    \label{fig:subtree-gluing}
\end{minipage}
\par\medskip

\begin{proof}
For each $i\in I$, put
\begin{equation*}
A_i:=\iota_{X_i}^T(T).
\end{equation*}
The set $A_i$ is geodesically convex because an isometric embedding between
metric trees maps segments to segments.  It is also closed: it is complete,
being isometric to $T$, and a complete subspace of a metric space is closed.
Thus $A_i$ is a subtree of $X_i$, and the projection
$p_i:X_i\to A_i$ is defined.  Set
\begin{equation*}
h_i(x):=d_{X_i}(x,A_i),
\qquad
\tau_x:=\bigl(\iota_{X_i}^T\bigr)^{-1}\bigl(p_i(x)\bigr).
\end{equation*}
The gate property from \Cref{lem:subtree-projection-gates} gives
\begin{equation}
\label{eq:family-gluing-gate}
d_{X_i}\bigl(x,\iota_{X_i}^T(\tau)\bigr)
=h_i(x)+d_T(\tau_x,\tau)
\qquad\text{for all }\tau\in T.
\end{equation}

Form the quotient set
\begin{equation*}
Z:=\left(\bigsqcup_{i\in I}X_i\right)\big/{\sim},
\end{equation*}
where
\begin{equation*}
\iota_{X_i}^T(\tau)\sim\iota_{X_j}^T(\tau)
\qquad\text{for all }\tau\in T\text{ and }i,j\in I,
\end{equation*}
and there are no other identifications.  Write
$q_i:X_i\to Z$ for the quotient maps.  For $x\in X_i$ and $y\in X_j$,
define
\begin{equation}
\label{eq:family-gluing-metric}
d_Z\bigl(q_i(x),q_j(y)\bigr)
:=
\begin{cases}
d_{X_i}(x,y),&i=j,\\[2mm]
\displaystyle
\inf_{\tau\in T}
\left\{
d_{X_i}\bigl(x,\iota_{X_i}^T(\tau)\bigr)
+d_{X_j}\bigl(\iota_{X_j}^T(\tau),y\bigr)
\right\},&i\neq j.
\end{cases}
\end{equation}
If a point of $Z$ has representatives in two different factors, those
representatives are copies of the same point of $T$.
\Cref{eq:family-gluing-gate} and the triangle inequality in $T$
therefore show that the two clauses in
\Cref{eq:family-gluing-metric} agree whenever a representative is
changed.  Hence $d_Z$ is well defined.  The same calculation gives, when
$i\neq j$,
\begin{equation}
\label{eq:family-gluing-cross-distance}
d_Z\bigl(q_i(x),q_j(y)\bigr)
=h_i(x)+d_T(\tau_x,\tau_y)+h_j(y).
\end{equation}
Indeed, after applying
\Cref{eq:family-gluing-gate}, the infimum that remains is
\begin{equation*}
\inf_{\tau\in T}
\bigl\{d_T(\tau_x,\tau)+d_T(\tau,\tau_y)\bigr\}=d_T(\tau_x,\tau_y).
\end{equation*}
This proves the cross-distance formula in the statement.

We verify that $d_Z$ is a metric.  Symmetry and nonnegativity are immediate.
Within one factor, nondegeneracy follows from that of $d_{X_i}$.  For points
in different factors, \Cref{eq:family-gluing-cross-distance} can
vanish only if both points lie in their copies of $T$ and $\tau_x=\tau_y$; those
points are precisely identified in the quotient.

It remains to check the triangle inequality.  Suppose first that the two
endpoints lie in different factors, say $x\in X_i$ and $y\in X_j$.  If an
intermediate point $z$ lies in $X_i$, then, for every $\tau\in T$,
\begin{equation*}
d_{X_i}\bigl(x,\iota_{X_i}^T(\tau)\bigr)
\leq d_{X_i}(x,z)
+d_{X_i}\bigl(z,\iota_{X_i}^T(\tau)\bigr).
\end{equation*}
Adding the $X_j$ term and taking the infimum over $\tau$ proves
\begin{equation*}
d_Z\bigl(q_i(x),q_j(y)\bigr)
\leq d_Z\bigl(q_i(x),q_i(z)\bigr)
+d_Z\bigl(q_i(z),q_j(y)\bigr).
\end{equation*}
The case $z\in X_j$ is symmetric.  If $z$ lies in a third factor $X_k$,
then \Cref{eq:family-gluing-cross-distance} and the triangle
inequality in $T$ give the result directly; the right-hand side contains
\begin{equation*}
h_i(x)+d_T(\tau_x,\tau_z)+2h_k(z)+d_T(\tau_z,\tau_y)+h_j(y),
\end{equation*}
which is at least
$h_i(x)+d_T(\tau_x,\tau_y)+h_j(y)$.

Now suppose that the two endpoints $x,y$ lie in the same factor $X_i$.
There is nothing to prove if the intermediate point also lies in $X_i$.
Otherwise, let it be represented by $z\in X_k\setminus A_k$, where
$k\neq i$, and put $a:=\iota_{X_i}^T(\tau_z)$.  The cross-distance formula
gives
\begin{align*}
&d_Z\bigl(q_i(x),q_k(z)\bigr)
+d_Z\bigl(q_k(z),q_i(y)\bigr)\\
&\qquad
=d_{X_i}(x,a)+2h_k(z)+d_{X_i}(a,y)
\geq d_{X_i}(x,y).
\end{align*}
This proves the triangle inequality.  Thus $d_Z$ is a genuine metric.  Its
restriction to each factor is its original metric by the first clause of
\Cref{eq:family-gluing-metric}, so every $q_i$ is an isometric
embedding.  This is the standard closed-subspace gluing metric; compare
\cite[I.5.23--I.5.24]{BH}.\footnote{The more general quotient construction
in \cite[Definition~3.1.12 and Exercise~3.1.13]{BBI} defines a quotient
semimetric and asks for the semimetric axioms to be checked. That passage
does not give the specialized closed-subspace gluing formula, state that the
original metrics on the factors are preserved, or record completeness of
the gluing. For those points Bridson--Haefliger is the more precise
reference.}

Since $I$ is nonempty, we may define
\begin{equation*}
q_T:=q_i\circ\iota_{X_i}^T:T\longrightarrow Z;
\end{equation*}
the quotient relation makes this map independent of $i$.  The map $q_T$ is
an isometric embedding.  By construction,
\begin{equation*}
Z=\bigcup_{i\in I}q_i(X_i),
\end{equation*}
and the definition of the equivalence relation gives
\begin{equation*}
q_i(X_i)\cap q_j(X_j)=q_T(T)
\qquad\text{for all distinct }i,j\in I.
\end{equation*}
Taking $\iota_Z^{X_i}:=q_i$ and $\iota_Z^T:=q_T$ proves all the claimed
embedding and intersection identities.

We next prove that $Z$ is a metric tree; it will be enough to show that $Z$ is geodesic and that there is a unique arc joining any two different points of $Z$.  If two points $x,y\in Z$ belong to the same
factor, the image under $q_i$ of their segment in $X_i$ is a geodesic in
$Z$.  If $i\neq j$, $x\in X_i$, and $y\in X_j$, then
\begin{equation}
\label{eq:family-gluing-segment}
q_i\bigl([x,p_i(x)]\bigr)
\cup q_T\bigl([\tau_x,\tau_y]\bigr)
\cup q_j\bigl([p_j(y),y]\bigr)
\end{equation}
is a geodesic from $q_i(x)$ to $q_j(y)$: consecutive pieces meet at their
endpoints, and their total length is exactly
\Cref{eq:family-gluing-cross-distance}.

For distinct $x,y\in Z$, let $[x,y]$ denote the geodesic between $x,y$ constructed above. We show that for all $z\in[x,y]\setminus\{x,y\}$, $x$ and $y$ lie in different connected components of $Z\setminus\{z\}$.
This would prove that $[x,y]$ is the only arc joining $x,y$ in $Z$, as any other arc joining $x,y$ would necessarily contain it.

Identify $T$ and the factors with their images in $Z$, and fix
$z\in[x,y]\setminus\{x,y\}$. Suppose first that $z\notin T$, say
$z\in X_k$. If $x,y\in X_k$, then $z$ separates them in $X_k$ and at
most one of their components meets $T$. Otherwise, suppose after
relabeling that $y\notin X_k$. The geodesic in \Cref{eq:family-gluing-segment}
is contained in the union of the two endpoint factors. Since it passes through
$z\in X_k\setminus T$, its other endpoint $x$ lies in $X_k$. From $x$
the geodesic first reaches $T$ at $p_k(x)$, the nearest point of $T$ to
$x$, and then stays in the factor containing $y$. Thus
$z\in[x,p_k(x)]$. In either case, interchanging $x,y$ if necessary,
the component $U$ of $X_k\setminus\{z\}$ containing $x$ is disjoint
from $T$ and excludes $y$.

Now suppose that $z\in T$. If $\tau_x=z$, then letting $i$ be such that $x\in X_i$, the component $U$ of $X_i\setminus\{z\}$ containing $x$ is clopen in $Z\setminus\{z\}$ and does not contain $y$, so $z$ separates $x$ and $y$.
If $\tau_x,\tau_y\neq z$, then let $T_x,T_y$ be the components of $T\setminus\{z\}$ containing $\tau_x,\tau_y$ respectively. Then $Z_x:=\{z\in Z;\tau(z)\in T_x\}$ and $Z_y:=\{z\in Z;\tau(z)\in T_y\}$ are the connected components of $x,y$ in $Z\setminus\{z\}$, so again $z$ separates $x,y$. This proves that $Z$ is a metric tree.

Finally, suppose that every $X_i$ is complete.  Define
\begin{equation*}
\pi:Z\longrightarrow T,
\qquad
\pi\bigl(q_i(x)\bigr):=\tau_x.
\end{equation*}
This is well defined.  It is $1$-Lipschitz: on each factor this follows from
\Cref{lem:subtree-projection-gates}, and for different factors it follows
immediately from \Cref{eq:family-gluing-cross-distance}.

Let $(z_n)_n$ be a Cauchy sequence in $Z$.  Then $(\pi(z_n))_n$ is Cauchy
in the complete tree $T$, so it converges to some $\tau\in T$.  If one factor
$q_i(X_i)$ contains infinitely many terms, those terms form a Cauchy
subsequence in the complete space $X_i$ and hence converge in $q_i(X_i)$.
The full Cauchy sequence then converges to the same limit.

It remains to consider the case in which no factor contains infinitely many
terms.  Write
\begin{equation*}
h(z):=d_Z\bigl(z,q_T(T)\bigr).
\end{equation*}
For every sufficiently large $n$, one can choose $m>n$ such that $z_m$ and
$z_n$ lie outside the common subtree and in different factors.  The
cross-distance formula gives
\begin{equation*}
h(z_n)\leq d_Z(z_n,z_m).
\end{equation*}
The Cauchy property therefore implies $h(z_n)\to0$.  Consequently,
\begin{equation*}
d_Z\bigl(z_n,q_T(\tau)\bigr)
=h(z_n)+d_T\bigl(\pi(z_n),\tau\bigr)\longrightarrow0.
\end{equation*}
Thus $(z_n)_n$ converges in $Z$, proving that $Z$ is complete.
For two factors, this completeness conclusion is also recorded in
\cite[Exercise~I.5.25\textup{(1)}]{BH}.
\end{proof}

Taking $I=\{1,2\}$ recovers gluing two trees along a common subtree, while
taking $T$ to be a one-point tree gives the wedge construction.
\medskip

\begin{corollary}[Wedge sum]
\label{prop:wedge-sum}
Let $(X_i,x_i)$, $i=1,\ldots,n$, be complete rooted metric trees. There is a
complete rooted metric tree $(X,x_0)$ with pointed isometric embeddings
\begin{equation*}
j_i:(X_i,x_i)\longrightarrow(X,x_0),
\qquad i=1,\ldots,n,
\end{equation*}
such that
\begin{equation*}
X=\bigcup_{i=1}^n j_i(X_i),
\qquad
j_i(X_i)\cap j_k(X_k)=\{x_0\}
\quad\text{for all distinct }i,k\in\{1,\ldots,n\}.
\end{equation*}
We call $(X,x_0)$ the wedge of the trees $(X_i,x_i)$.
\end{corollary}

\begin{proof}
Apply \Cref{prop:tree-gluing} with $I=\{1,\ldots,n\}$, with $T$ a
one-point tree, and with \(\iota_{X_i}^T\) mapping that point to $x_i$.
The common image is the root $x_0$, while the covering and pairwise
intersection conclusions give the two displayed identities.  The resulting
tree is complete because every $X_i$ is complete.
\end{proof}

The following internal version of the wedge construction will be convenient.

\begin{proposition}
\label{prop:internal-wedge}
Let $(X,x_0)$ be a metric tree and let $X_1,\ldots,X_n\subseteq X$ be
subtrees satisfying
\begin{equation*}
X_i\cap X_j=\{x_0\}
\qquad\text{for all distinct }i,j\in\{1,\ldots,n\}.
\end{equation*}
Then $(\bigcup_iX_i,x_0)$ is isometric to the wedge of the rooted trees
$(X_i,x_0)$.
\end{proposition}

\begin{proof}
For $x\in X_i$ and $y\in X_j$ with $i\neq j$, the unique geodesic from
$x$ to $y$ passes through $x_0$. Consequently,
\begin{equation*}
d_X(x,y)=d_X(x,x_0)+d_X(x_0,y),
\end{equation*}
which is exactly the wedge metric.
\end{proof}

We will also need the fact that branches from two rooted trees embedded in a
common tree can overlap only according to a partial matching.

\begin{proposition}[Matching branches]
\label{prop:branch-matching}
For $i=1,\ldots,n$, let $(X_i,x_i)$ and $(Y_i,y_i)$ be rooted metric trees.
Assume that each tree is either a point or that its root has a neighborhood
isometric to an interval $[0,a]$, $a>0$, with the root corresponding to an
endpoint. Let $(X,x_0)$ and $(Y,y_0)$ be their respective wedges. If
\begin{equation*}
f:(X,x_0)\longrightarrow(Z,z_0),
\qquad
g:(Y,y_0)\longrightarrow(Z,z_0)
\end{equation*}
are pointed isometric embeddings into a rooted metric tree, then there is a
permutation $\alpha\in \mathfrak S_n$ such that
\begin{equation*}
f(X_i)\cap g(Y_j)=\{z_0\}
\qquad\text{whenever }j\neq\alpha(i).
\end{equation*}
Here $\mathfrak S_n$ denotes the permutations of $\{1,\ldots,n\}$.
\end{proposition}

\begin{proof}
Write $i\sim j$ when $f(X_i)\cap g(Y_j)$ contains a point other than
$z_0$. For a fixed $i$, there is at most one $j$ with $i\sim j$. Indeed, if
non-root points of both $g(Y_j)$ and $g(Y_{j'})$ belonged to $f(X_i)$, the
two segments from those points to $z_0$ would share a nontrivial initial
segment inside $f(X_i)$. That segment would lie in
$g(Y_j)\cap g(Y_{j'})$, contradicting the wedge property. By symmetry, for
each $j$ there is at most one $i$ with $i\sim j$.

Thus $\sim$ is the graph of a bijection between two subsets of
$\{1,\ldots,n\}$. Extend this partial bijection to a permutation
$\alpha\in \mathfrak S_n$. By construction, a nontrivial intersection
$f(X_i)\cap g(Y_j)$ is possible only when $j=\alpha(i)$.
\end{proof}

\begin{proposition}[Collapsing a subtree]
\label{prop:collapse-subtree}
Let $X$ be a metric tree and let $A\subseteq X$ be a closed subtree. The
quotient $X/A$, obtained by collapsing $A$ to a point $[A]$, is a metric
tree. Its metric is determined, for $x,x'\in X\setminus A$, by
\begin{align*}
d_{X/A}(x,x')
&:=d_X(x,x') &&\text{if }[x,x']\cap A=\varnothing,\\
d_{X/A}(x,x')
&:=d_X(x,A)+d_X(x',A) &&\text{if }[x,x']\cap A\neq\varnothing,\\
d_{X/A}(x,[A])
&:=d_X(x,A).&
\end{align*}
If $X$ is complete, then $X/A$ is complete.
\end{proposition}

\par\medskip
\noindent\begin{minipage}{\linewidth}
    \color{black}
    \centering
\begingroup
\color{black}
\begin{tikzpicture}[
    x=1cm,y=1cm,line cap=round,line join=round,
    tree edge/.style={draw=black!65,line width=.95pt},
    subtree/.style={draw=blue!65!black,line width=2.1pt},
    selected path/.style={draw=green!40!black,line width=2pt},
    vertex/.style={circle,fill=black,inner sep=1.6pt}
]
    \def\leftattachments{\draw[tree edge] (0,0)--(-1.15,.7)--(-1.75,.8);
        \draw[tree edge] (-1.15,.7)--(-1.3,1.25);
        \draw[tree edge] (0,0)--(-1.05,-.85)--(-1.65,-1.1);
        \draw[tree edge] (-1.05,-.85)--(-1.2,-1.5);
        \draw[selected path] (0,0)--(-1.05,-.85);
        \node[vertex,fill=green!40!black,label=above left:{$x$}]
            at (-1.05,-.85) {};
    }
    \def\rightattachments{\draw[tree edge] (0,0)--(1.25,.65)--(1.85,.9);
        \draw[tree edge] (1.25,.65)--(1.4,1.25);
        \draw[tree edge] (0,0)--(1.05,-.85)--(1.65,-1.05);
        \draw[tree edge] (1.05,-.85)--(1.2,-1.5);
        \draw[selected path] (0,0)--(1.05,-.85);
        \node[vertex,fill=green!40!black,label=above right:{$x'$}]
            at (1.05,-.85) {};
    }
    \def\topattachments{\draw[tree edge] (0,0)--(-.4,1)--(-.9,1.3);
        \draw[tree edge] (-.4,1)--(-.25,1.55);
        \draw[tree edge] (0,0)--(.5,1.25);
    }

    \begin{scope}[xshift=-4.2cm]
        \begin{scope}[shift={(-1.1,0)}]\leftattachments\end{scope}
        \begin{scope}[shift={(1.1,0)}]\rightattachments\end{scope}
        \begin{scope}[shift={(0,1.1)}]\topattachments\end{scope}
        \draw[subtree] (-1.1,0)--(1.1,0);
        \draw[subtree] (0,0)--(0,1.1);
        \foreach \p in {(-1.1,0),(1.1,0),(0,0),(0,1.1)}
            \node[vertex,fill=blue!65!black] at \p {};
        \node[text=blue!65!black,below=5pt] at (0,0) {$A$};
        \node at (0,3.25) {$X$};
    \end{scope}

    \draw[black!50,line width=.9pt,-{Latex[length=2.4mm]}]
        (-.95,.4)--(.95,.4) node[midway,above=4pt,text=black] {$q$};

    \begin{scope}[xshift=3.65cm]
        \leftattachments
        \rightattachments
        \topattachments
        \node[vertex,fill=blue!65!black,inner sep=2.2pt] at (0,0) {};
        \node[text=blue!65!black,below=5pt] at (0,0) {$[A]$};
        \node at (0,3.25) {$X/A$};
    \end{scope}

    \node at (-.6,-2.35)
        {$d_{X/A}(x,x')=
          d_X(x,A)+d_X(x',A)$};
\end{tikzpicture}
\endgroup
    \captionsetup{hypcap=false}
    
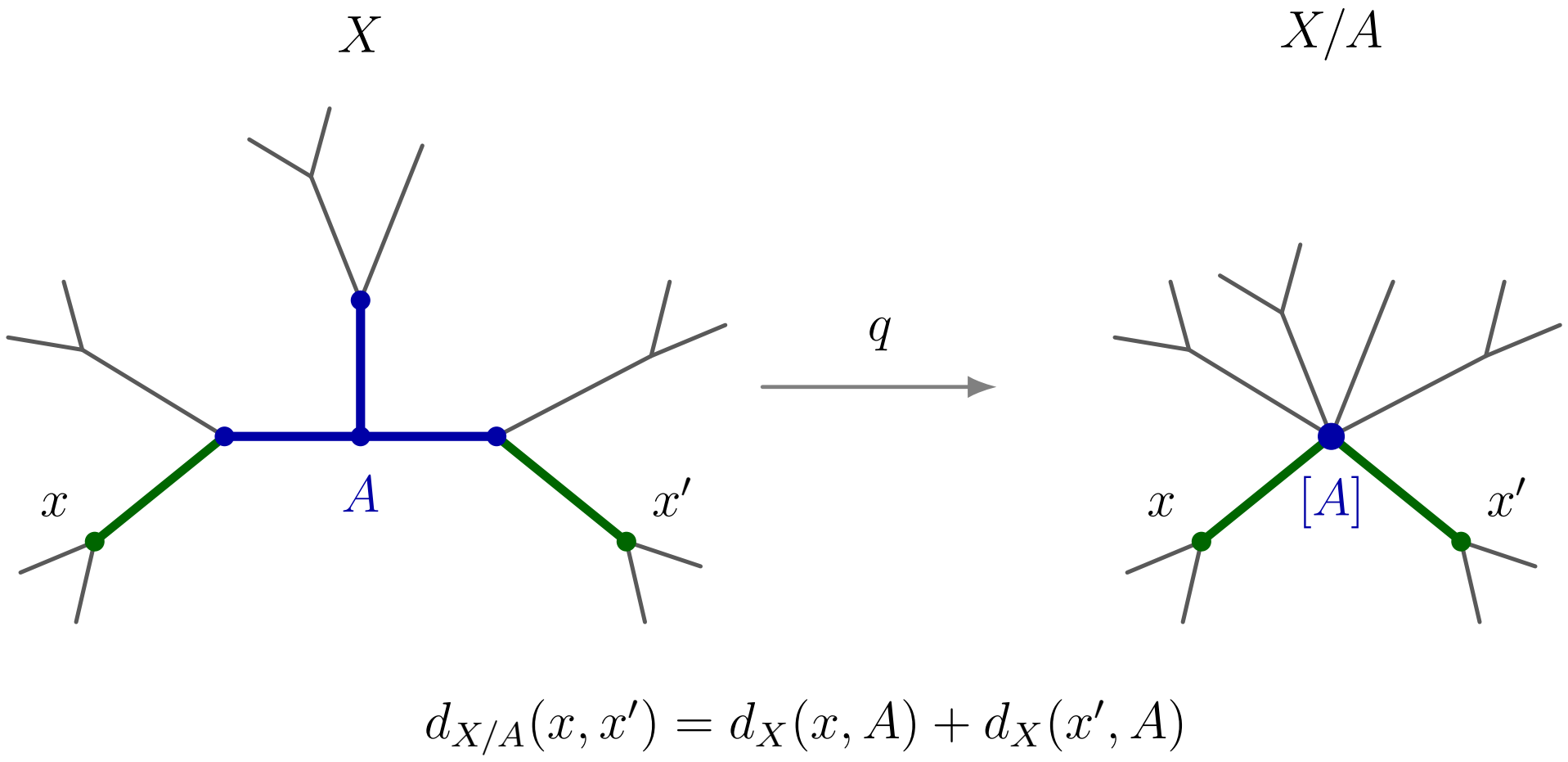
\captionof{figure}{Collapsing the subtree $A$ to $[A]$, as in
    \Cref{prop:collapse-subtree}.}
    \label{fig:subtree-collapse}
\end{minipage}
\par\medskip

The displayed metric is precisely the quotient pseudometric of
\cite[I.5.19]{BH} for the equivalence relation that identifies all points
of $A$ and no others. The proof below shows that in this setting it is a
genuine metric and that the quotient is a metric tree.

\begin{proof}

Put $r(x):=d_X(x,A)$ for $x\in X$. For $x,x'\in X\setminus A$, the
displayed formula can equivalently be written as
\begin{equation}
\label{eq:collapse-minimum-metric}
d_{X/A}(x,x')
=\min\left\{d_X(x,x'),r(x)+r(x')\right\}.
\end{equation}
Indeed, if $[x,x']$ meets $A$, then
$d_X(x,x')\geq r(x)+r(x')$. If $[x,x']$ is disjoint from $A$, the
restriction of $r$ to $[x,x']$ decreases toward a unique minimum and then
increases, with slope one on each nonconstant piece. To see this, let
$p\in[x,x']$ minimize $r$, which exists because the segment is compact.
Uniqueness of arcs and convexity of $A$ force all arcs from
$[x,x']$ toward $A$ to leave the segment through $p$; two distinct exit
points would force the segment between them to lie in $A$. Hence
\begin{equation*}
r(x)=d_X(x,p)+r(p),
\qquad
r(x')=d_X(x',p)+r(p),
\end{equation*}
and consequently $d_X(x,x')\leq r(x)+r(x')$. Thus
\Cref{eq:collapse-minimum-metric} agrees with the three cases in the
statement.

We verify that this formula defines a metric on
$(X\setminus A)\sqcup\{[A]\}$. Symmetry and nonnegativity are immediate.
If $x\notin A$, then $r(x)>0$ because $A$ is closed. Hence the distance
between $x$ and $[A]$ is positive, and the minimum in
\Cref{eq:collapse-minimum-metric} can vanish only when $x=x'$. This proves
nondegeneracy.

For the triangle inequality, recall that $r$ is $1$-Lipschitz. Let
$x,y,z\in X\setminus A$. If both terms on the right-hand side of
\begin{equation*}
d_{X/A}(x,y)
\leq d_{X/A}(x,z)+d_{X/A}(z,y)
\end{equation*}
use the first entry in the minimum
\Cref{eq:collapse-minimum-metric}, the claim is the triangle inequality in
$X$. If the first term uses $d_X(x,z)$ and the second uses
$r(z)+r(y)$, then
\begin{equation*}
d_{X/A}(x,y)\leq r(x)+r(y)
\leq d_X(x,z)+r(z)+r(y)=
d_{X/A}(x,z)+d_{X/A}(z,y),
\end{equation*}
where in the second inequality we used that $r$ is $1$-Lipschitz.
The case in
which the first term uses $r(x)+r(z)$ and the second uses $d_X(z,y)$ is
symmetric. If both terms use the second entry, their sum is
\begin{equation*}
r(x)+2r(z)+r(y)
\geq r(x)+r(y)
\geq d_{X/A}(x,y).
\end{equation*}
Triangles involving $[A]$ follow from the same $1$-Lipschitz estimate and
the bound $d_{X/A}(x,y)\leq r(x)+r(y)$. Thus the displayed formula defines
a metric.

Let $q:X\to X/A$ be the quotient map. For $x,x'\in X$, the image
$q([x,x'])$ is obtained from the segment $[x,x']$ by collapsing its
intersection with $A$. With the metric displayed above, this image is a
geodesic from $q(x)$ to $q(x')$.

It remains to note that this geodesic is the unique arc joining its
endpoints. Every interior point different from $[A]$ comes from a point of
$X\setminus A$ that separates the corresponding endpoints in $X$. The point
$[A]$, when it is interior to the geodesic, separates components of
$X\setminus A$ containing the endpoints. Hence every arc between the two
endpoints contains the entire geodesic $q([x,x'])$. Therefore $X/A$ is a
metric tree.

Suppose now that $X$ is complete and let $(z_n)_n$ be a Cauchy sequence in
$X/A$. The reverse triangle inequality gives
\begin{equation*}
\left|d_{X/A}(z_m,[A])-d_{X/A}(z_n,[A])\right|
\leq d_{X/A}(z_m,z_n).
\end{equation*}
Thus distance to $[A]$ sends $(z_n)_n$ to a Cauchy sequence in
$\mathbb R$. Write
\begin{equation*}
r(z_n)=d_{X/A}(z_n,[A])\longrightarrow\ell\geq0.
\end{equation*}
If $\ell=0$, then $z_n\to[A]$. Suppose instead that $\ell>0$. Then for big enough $m,n$, we have
\begin{equation*}
d_{X/A}(z_n,z_m)<l<r(z_n)+r(z_m).
\end{equation*}
So by \Cref{eq:collapse-minimum-metric} we must have $d_{X/A}(z_n,z_m)=d_{X}(z_n,z_m)$. So $(z_n)$ is a Cauchy sequence in $d_X$. As $d_X$ is complete, $z_n\to x$ in $(X,d_X)$ for some $x\in X$, therefore $z_n\to x$ in $X/A$.
\end{proof}

\subsection{Hausdorff Distance in Trees}

The first identity explains why the intersection of two trees in a common
ambient tree controls their Hausdorff distance.

\begin{proposition}
\label{prop:hausdorff-intersection}
Let $Z$ be a complete metric tree, let $X,Y\subseteq Z$ be closed subtrees,
and suppose that $T:=X\cap Y$ is nonempty. Then, for every $x\in X$,
\begin{equation}
\label{eq:distance-to-intersection}
d_Z(x,T)=d_Z(x,Y).
\end{equation}
Consequently,
\begin{equation}
\label{eq:hausdorff-through-intersection}
d_{\mathrm H}^Z(X,Y)
=
\max\left\{
d_{\mathrm H}^Z(X,T),
d_{\mathrm H}^Z(T,Y)
\right\}.
\end{equation}
\end{proposition}

\par\medskip
\noindent\begin{minipage}{\linewidth}
    \color{black}
    \centering
\begingroup
\color{black}
\begin{tikzpicture}[
    x=1cm,y=1cm,line cap=round,line join=round,
    X edge/.style={draw=blue!65!black,line width=1.1pt},
    Y edge/.style={draw=green!40!black,line width=1.1pt},
    shared/.style={draw=black,line width=2pt},
    vertex/.style={circle,fill=black,inner sep=1.7pt}
]
    \draw[X edge] (-1.2,0)--(-2.5,.45)--(-3.8,.9)--(-4.6,1.5);
    \draw[X edge] (-3.8,.9)--(-4.65,.55);
    \draw[X edge] (-2.5,.45)--(-2.75,1.25)--(-3.25,1.7);
    \draw[X edge] (-2.75,1.25)--(-2.35,1.85);
    \draw[X edge] (0,1.3)--(-.65,2.1)--(-1.2,2.45);
    \draw[X edge] (-.65,2.1)--(-.5,2.7);
    \draw[X edge] (1.2,0)--(2.1,-.9)--(2.95,-1.1);
    \draw[X edge] (2.1,-.9)--(2.05,-1.65);
    \draw[Y edge] (-1.2,0)--(-2,-.95)--(-2.95,-1.4);
    \draw[Y edge] (-2,-.95)--(-1.85,-1.7);
    \draw[Y edge] (1.2,0)--(2.5,.85)--(3.5,1.3)--(4.3,1.4);
    \draw[Y edge] (3.5,1.3)--(3.65,2);
    \draw[Y edge] (2.5,.85)--(2.3,1.7);
    \draw[Y edge] (1.2,0)--(3.3,-.15)--(4,-.65);
    \draw[Y edge] (3.3,-.15)--(4.2,.15);
    \draw[black!50,line width=.9pt] (0,1.3)--(.65,2.1)--(1.2,2.45);
    \draw[black!50,line width=.9pt] (.65,2.1)--(.5,2.7);
    \node[text=black!60] at (1.6,2.65) {$Z$};
    \draw[shared] (-1.2,0)--(1.2,0);
    \draw[shared] (0,0)--(0,1.3);
    \draw[X edge,line width=2.3pt] (-3.8,.9)--(-2.5,.45)--(-1.2,0);
    \node[vertex,fill=blue!65!black,label=above right:{$x$}] at (-3.8,.9) {};
    \node[vertex,label={[label distance=1pt]below right:{$\tau$}}] at (-1.2,0) {};
    \node at (.4,-.6) {$T:=X\cap Y$};
    \node[text=blue!65!black] at (-4.25,2.1) {$X$};
    \node[text=green!40!black] at (4.2,2.1) {$Y$};
    \node at (0,-2.35) {$d_Z(x,T)=d_Z(x,Y)=d_Z(x,\tau)$};
\end{tikzpicture}
\endgroup
    \captionsetup{hypcap=false}
    
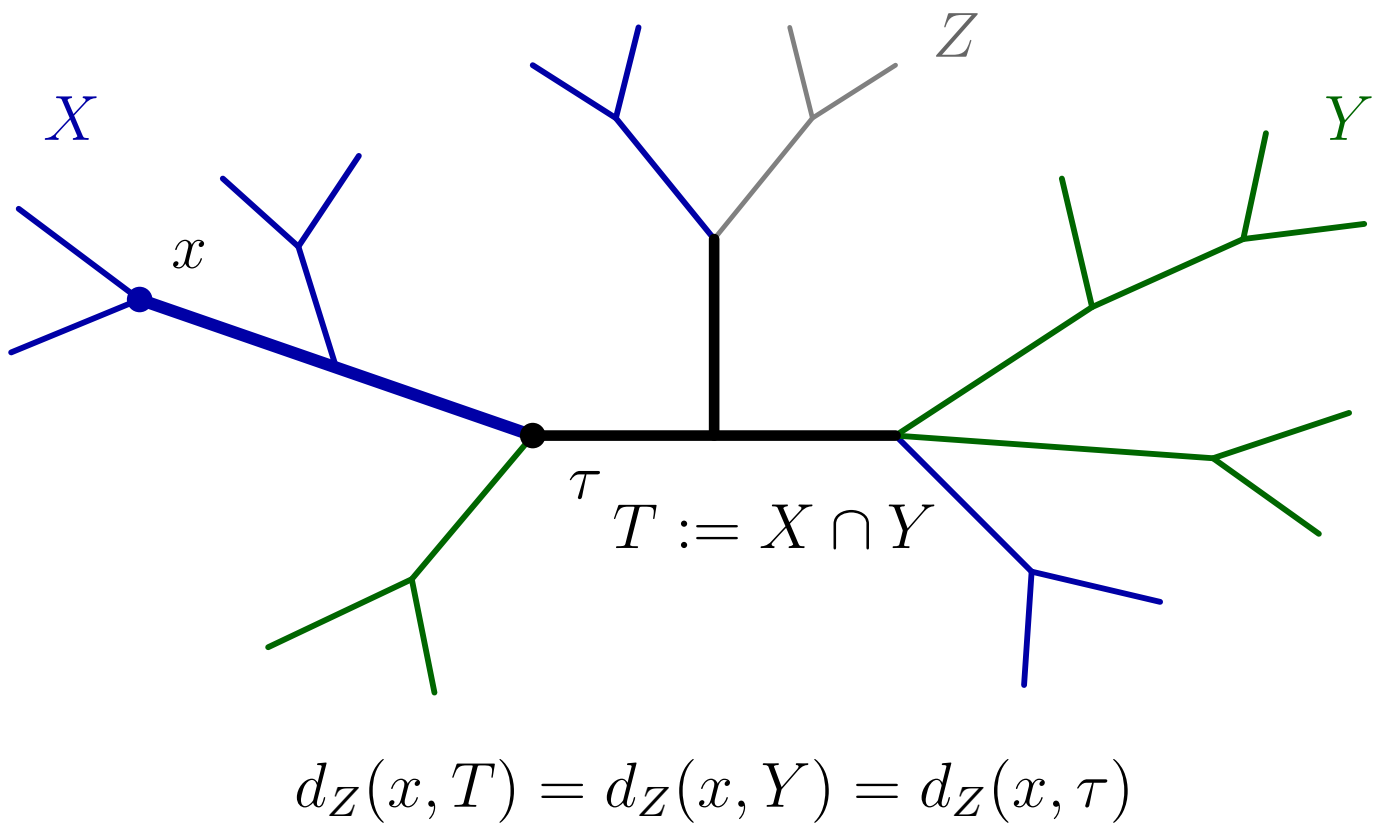
\captionof{figure}{The distance identity of \Cref{prop:hausdorff-intersection}.
    The black subtree $T$ belongs to both $X$ (blue) and $Y$ (green);
    the nearest point to $x$ in either $T$ or $Y$ is $\tau$.}
    \label{fig:distance-to-intersection}
\end{minipage}
\par\medskip

\begin{proof}
Let $\tau:=\pi_T(x)$. For any $y\in Y$, let $b:=m(x,\tau,y)$ be the median of
$x,\tau,y$, namely the unique point satisfying
\begin{equation*}
\{b\}=[x,\tau]\cap[\tau,y]\cap[y,x].
\end{equation*}
This definition remains valid when the three points are collinear, in which
case $b$ is the middle one of the three, with the evident interpretation
when two points coincide. Since $b\in[x,\tau]\subseteq X$ and
$b\in[\tau,y]\subseteq Y$, we have $b\in T$. Moreover, $b\in[x,y]$. The
choice of $\tau$ therefore implies
\begin{equation*}
d_Z(x,\tau)\leq d_Z(x,b)\leq d_Z(x,y).
\end{equation*}
Taking the infimum over $y\in Y$ gives $d_Z(x,T)\leq d_Z(x,Y)$. The reverse
inequality follows from $T\subseteq Y$, proving
\Cref{eq:distance-to-intersection}. Applying this identity to points of
$X$, and its symmetric version to points of $Y$, in the definition of
Hausdorff distance proves \Cref{eq:hausdorff-through-intersection}.
\end{proof}

The analogous identity for wedges will be the local-to-global step in the
finite-tree algorithm.

\begin{proposition}
\label{prop:hausdorff-wedge}
Let $(Z,z_0)$ be the wedge of rooted metric trees $(Z_i,z_0)$,
$i=1,\ldots,n$. For each $i$, let $X_i,Y_i\subseteq Z_i$ be subtrees
containing $z_0$, and set
\begin{equation*}
X:=\bigcup_{i=1}^nX_i,
\qquad
Y:=\bigcup_{i=1}^nY_i.
\end{equation*}
Then
\begin{equation}
\label{eq:hausdorff-wedge}
d_{\mathrm H}^Z(X,Y)
=
\max_{1\leq i\leq n}d_{\mathrm H}^{Z_i}(X_i,Y_i).
\end{equation}
\end{proposition}

\begin{proof}
If $x\in X_i$, every path from $x$ to $Y_j$ with $j\neq i$ passes through
$z_0\in Y_i$. Hence $d_Z(x,Y)=d_{Z_i}(x,Y_i)$. Symmetrically,
$d_Z(y,X)=d_{Z_i}(y,X_i)$ for $y\in Y_i$. Substituting these identities in
\Cref{eq:hausdorff-distance} gives \Cref{eq:hausdorff-wedge}.
\end{proof}

\section{The Arboreal Gromov--Hausdorff Distance}
\label{sec:arboreal-distance}

This section introduces the pointed and unpointed arboreal
Gromov--Hausdorff distances. After establishing their basic bounds, we
prove the metric properties and existence of optimal ambient
realizations, and then relate the pointed and unpointed versions by
varying the roots.

\subsection{Definition and Basic Bounds}

The Gromov--Hausdorff distance allows arbitrary ambient metric spaces in
\Cref{eq:gh-distance}. We obtain the arboreal variant by requiring the
ambient space itself to be a metric tree.

\begin{definition}
\label{def:arboreal-gh}
Let $X$ and $Y$ be compact metric trees. Their \emph{arboreal
Gromov--Hausdorff distance} is
\begin{equation}
\label{eq:arboreal-gh}
\dght(X,Y)
:=
\inf_{Z,\iota_X,\iota_Y}
d_{\mathrm H}^Z\bigl(\iota_X(X),\iota_Y(Y)\bigr),
\end{equation}
where the infimum ranges over complete metric trees $Z$ and isometric
embeddings $\iota_X:X\to Z$ and $\iota_Y:Y\to Z$.

For compact rooted metric trees $(X,x_0)$ and $(Y,y_0)$, their
\emph{pointed arboreal Gromov--Hausdorff distance} is
\begin{equation}
\label{eq:pointed-arboreal-gh}
\dghtp\bigl((X,x_0),(Y,y_0)\bigr)
:=
\inf_{(Z,z_0),\iota_X,\iota_Y}
d_{\mathrm H}^Z\bigl(\iota_X(X),\iota_Y(Y)\bigr),
\end{equation}
where $(Z,z_0)$ ranges over rooted metric trees and
\begin{equation*}
\iota_X:(X,x_0)\longrightarrow(Z,z_0),
\qquad
\iota_Y:(Y,y_0)\longrightarrow(Z,z_0)
\end{equation*}
are pointed isometric embeddings.
The unpointed construction is depicted in
\Cref{fig:arboreal-gh-overview}.
\end{definition}

Requiring the ambient trees to be complete does not change either
infimum. Indeed, the completion of a metric tree is again a metric tree,
and passing to the completion preserves the embedded copies and their Hausdorff distance.

\begin{remark}
The function $\dght$ is a metric on compact metric trees modulo isometry
by \Cref{thm:arboreal-gh-is-metric}. More generally,
\Cref{eq:arboreal-gh} defines it for arbitrary metric trees and, indeed,
for nonempty metric spaces satisfying the four-point condition,
equivalently spaces admitting an isometric embedding into a metric tree
\cite[Theorem~3.38]{Evans08}. In this setting it is an extended
pseudometric, finite on bounded spaces. The triangle inequality follows
as in \Cref{thm:arboreal-gh-is-metric}, using almost-optimal realizations
and gluing along the canonically isometric closed convex hulls of the
two copies of the middle space.

Separation can fail even for complete bounded trees. Let $T_1$ be the
wedge of the pointed intervals $([0,x],0)$ with
$x\in\mathbb Q\cap(0,1)$, and $T_2$ the corresponding wedge with
$x\in(\pi+\mathbb Q)\cap(0,1)$. These trees are not isometric, since
isometries preserve the root and arm lengths, but those lengths can be
matched bijectively with arbitrarily small uniform error. Aligning
matched arms therefore gives
$\dght(T_1,T_2)=d_{\mathrm{GH}}(T_1,T_2)=0$, where ordinary GH is
understood via its usual infimum formula for bounded metric spaces.
\end{remark}

\begin{proposition}
\label{prop:arboreal-basic-bounds}
For compact metric trees $X$ and $Y$,
\begin{equation}
\label{eq:arboreal-basic-bounds}
\frac{1}{2}\left|\operatorname{diam}(X)-\operatorname{diam}(Y)\right|
\leq d_{\mathrm{GH}}(X,Y)
\leq \dght(X,Y)
\leq \max\left\{\operatorname{rad}(X),\operatorname{rad}(Y)\right\}.
\end{equation}
Moreover, for any roots $x_0\in X$ and $y_0\in Y$,
\begin{equation}
\label{eq:pointed-arboreal-upper-bound}
\dghtp\bigl((X,x_0),(Y,y_0)\bigr)
\leq
\max\left\{h_{x_0}(X),h_{y_0}(Y)\right\}.
\end{equation}
\end{proposition}

\begin{proof}
The middle inequality in \Cref{eq:arboreal-basic-bounds} follows because
the admissible ambient spaces in \Cref{eq:arboreal-gh} form a subclass of
those in \Cref{eq:gh-distance}. If compact metric spaces embedded in a
common space have Hausdorff distance at most $r$, their diameters differ by
at most $2r$. Taking infima proves the first inequality.

For the upper bound, form the wedge of $(X,x_0)$ and $(Y,y_0)$ using
\Cref{prop:wedge-sum}. In this ambient tree, the distance from $x\in X$ to
$Y$ is $d_X(x,x_0)$, and symmetrically for points of $Y$. Its Hausdorff
distance is therefore
\begin{equation*}
\max\left\{h_{x_0}(X),h_{y_0}(Y)\right\}.
\end{equation*}
This proves \Cref{eq:pointed-arboreal-upper-bound}. Choosing centers of $X$
and $Y$ proves the final inequality in
\Cref{eq:arboreal-basic-bounds}.
\end{proof}

\subsection{Metric Properties and Optimal Realizations}

For compact trees, the infima in
\Cref{eq:arboreal-gh,eq:pointed-arboreal-gh} are attained.

\begin{proposition}[Optimal realization]
\label{prop:optimal-arboreal-realization}
Let $X$ and $Y$ be compact metric trees. There are a complete metric tree
$Z$ and isometric embeddings $\iota_X:X\to Z$ and $\iota_Y:Y\to Z$ such
that
\begin{equation}
\label{eq:optimal-arboreal-realization}
\dght(X,Y)
=d_{\mathrm H}^Z\bigl(\iota_X(X),\iota_Y(Y)\bigr).
\end{equation}
The analogous statement holds for compact rooted metric trees and
$\dghtp$.
\end{proposition}

\begin{proof} Set $r:=\dght(X,Y)$. For each $n\geq1$, choose a complete metric tree $Z_n$
and isometric embeddings
\begin{equation*}
\iota_X^n:X\longrightarrow Z_n,
\qquad
\iota_Y^n:Y\longrightarrow Z_n
\end{equation*}
such that
\begin{equation}
\label{eq:approximating-ambient-trees}
d_{\mathrm H}^{Z_n}\bigl(\iota_X^n(X),\iota_Y^n(Y)\bigr)
<r+\frac1n.
\end{equation}
Fix $x_*\in X$, base $Z_n$ at $\iota_X^n(x_*)$, and take a nonprincipal
ultralimit $(Z_\omega,z_\omega)$ of these pointed spaces. By
\cite[Proposition~10.63]{DK}, the pointed ultralimit $Z_\omega$ is complete,
and by \cite[Lemma~10.51]{DK}, it is geodesic. The four-point condition
passes to $Z_\omega$ by applying the condition in each $Z_n$ to
representative sequences and taking their $\omega$-limits. Hence
$Z_\omega$ is a complete metric tree.

For every fixed $x\in X$, the sequence $(\iota_X^n(x))_n$ remains at
bounded distance from the basepoints, since
\begin{equation*}
d_{Z_n}\bigl(\iota_X^n(x),\iota_X^n(x_*)\bigr)
=d_X(x,x_*)
\leq\operatorname{diam}(X).
\end{equation*}
For every fixed $y\in Y$ and every $n$, choose $x_n\in X$ using
\Cref{eq:approximating-ambient-trees} so that
\begin{equation*}
d_{Z_n}\bigl(\iota_Y^n(y),\iota_X^n(x_n)\bigr)
<r+\frac1n.
\end{equation*}
Then
\begin{align}
\label{eq:y-ultralimit-basepoint-bound}
d_{Z_n}\bigl(\iota_Y^n(y),\iota_X^n(x_*)\bigr)
&\leq
d_{Z_n}\bigl(\iota_Y^n(y),\iota_X^n(x_n)\bigr)
+d_X(x_n,x_*)\notag\\
&<r+\frac1n+\operatorname{diam}(X).
\end{align}
Thus $(\iota_Y^n(y))_n$ also represents a point of the pointed ultralimit;
compactness of $Y$ is not needed for this boundedness step.

The constant ultralimits of the compact spaces $X$ and $Y$ are naturally
isometric to $X$ and $Y$, respectively, by
\cite[Exercise~10.44]{DK}. Under these identifications, functoriality of
ultralimits for isometric embeddings
\cite[Lemma~10.48]{DK}, together with the bounds above, allows us to define
the induced maps $\iota_X:X\to Z_\omega,\iota_Y:Y\to Z_\omega$ below. For the $Y$ family, fix any $y_*\in Y$ as its
domain basepoint; \Cref{eq:y-ultralimit-basepoint-bound} with $y=y_*$ is
exactly the bounded-basepoint hypothesis in that lemma.
\begin{equation*}
\iota_X(x):=[(\iota_X^n(x))_n],
\qquad
\iota_Y(y):=[(\iota_Y^n(y))_n]
\end{equation*}
as points of $Z_\omega$. Both maps are isometric embeddings. For example,
\begin{equation*}
d_{Z_\omega}\bigl(\iota_X(x),\iota_X(x')\bigr)
=\lim_\omega
d_{Z_n}\bigl(\iota_X^n(x),\iota_X^n(x')\bigr)
=d_X(x,x'),
\end{equation*}
and the same calculation applies to $\iota_Y$.

For a fixed $x\in X$, choose $y_n\in Y$ satisfying
\begin{equation*}
d_{Z_n}\bigl(\iota_X^n(x),\iota_Y^n(y_n)\bigr)<r+\frac1n.
\end{equation*}
Compactness of $Y$ gives an $\omega$-limit $y\in Y$ of $(y_n)_n$. Since
each $\iota_Y^n$ is an isometric embedding, the sequences
$(\iota_Y^n(y_n))_n$ and $(\iota_Y^n(y))_n$ represent the same point of
$Z_\omega$. Hence
\begin{equation*}
d_{Z_\omega}\bigl(\iota_X(x),\iota_Y(y)\bigr)\leq r.
\end{equation*}
The symmetric argument applies to every $y\in Y$, and consequently
\begin{equation*}
d_{\mathrm H}^{Z_\omega}\bigl(\iota_X(X),\iota_Y(Y)\bigr)\leq r.
\end{equation*}
The reverse inequality follows from the definition of $r$, proving
\Cref{eq:optimal-arboreal-realization}. In the pointed case, use the common
image of the two roots as the basepoint in each $Z_n$; the same argument
then produces pointed isometric embeddings.
\end{proof}

\begin{theorem}
\label{thm:arboreal-gh-is-metric}
The function $\dght$ is a metric on the set of isometry classes of compact
metric trees. Likewise, $\dghtp$ is a metric on the set of pointed-isometry
classes of compact rooted metric trees.
\end{theorem}

\begin{proof}
Nonnegativity and symmetry follow immediately from the definitions. If
$\dght(X,Y)=0$, an optimal realization from
\Cref{prop:optimal-arboreal-realization} has coincident embedded copies of
$X$ and $Y$, and hence $X$ and $Y$ are isometric. The converse is
immediate. The same argument proves separation for $\dghtp$, with the
resulting isometry preserving the roots.

It remains to prove the triangle inequality. Let $X,Y,W$ be compact metric
trees. By \Cref{prop:optimal-arboreal-realization}, choose complete ambient
metric trees $Z_1$ and $Z_2$ realizing the two distances
\begin{align*}
d_{\mathrm H}^{Z_1}(X_1,Y_1)&=\dght(X,Y),\\
d_{\mathrm H}^{Z_2}(Y_2,W_2)&=\dght(Y,W),
\end{align*}
where $X_1,Y_1,Y_2,W_2$ are the corresponding isometric copies. Glue
$Z_1$ and $Z_2$ along $Y_1$ and $Y_2$ using the isometry induced by their
identifications with $Y$. By \Cref{prop:tree-gluing}, the result is a
complete metric tree $Z$ containing isometric copies of $X$, $Y$, and $W$.
The Hausdorff triangle inequality in $Z$ gives
\begin{align*}
\dght(X,W)
&\leq d_{\mathrm H}^Z(X_1,W_2)\\
&\leq d_{\mathrm H}^{Z_1}(X_1,Y_1)
    +d_{\mathrm H}^{Z_2}(Y_2,W_2)\\
&=\dght(X,Y)+\dght(Y,W).
\end{align*}
For rooted trees, use optimal pointed ambient realizations $(Z_1,z_1)$
and $(Z_2,z_2)$ and glue the two copies of the middle rooted
tree by their root-preserving isometry. The same calculation proves the
triangle inequality for $\dghtp$.
\end{proof}

\subsection{Pointed vs Unpointed Distances}

We first record the normalization of optimal unpointed realizations that
will allow the two roots to be chosen at a common ambient point.

\begin{proposition}[Intersecting optimal realization]
\label{prop:intersecting-optimal-realization}
Let $X$ and $Y$ be compact metric trees. For any optimal realization 
$X',Y'\subseteq Z$ of $\dght(X,Y)$, the intersection $X'\cap Y'$ is nonempty.
\end{proposition}

\begin{proof}
Start with an optimal realization $X',Y'\subseteq Z$ supplied by
\Cref{prop:optimal-arboreal-realization}. Suppose for the sake of contradiction that $X'\cap Y'=\varnothing$.
Since $X'$ and $Y'$ are compact subtrees, there is a unique arc with positive length
\begin{equation*}
\gamma:=[a,b],
\qquad
a\in X',\quad b\in Y',
\end{equation*}
joining them, and
\begin{equation*}
\gamma\cap X'=\{a\},
\qquad
\gamma\cap Y'=\{b\}.
\end{equation*}
Let $q:Z\to Z/\gamma$ collapse this bridge to a point. By
\Cref{prop:collapse-subtree}, the quotient is a complete metric tree.
The restrictions of $q$ to $X'$ and $Y'$ are isometric embeddings, as each
intersects $[a,b]$ at only one point.
For any $x\in X'$ and $y\in Y'$, the arc $[x,y]$ contains $\gamma$, so
the quotient metric satisfies
\begin{equation*}
d_{Z/\gamma}(q(x),q(y))=d_Z(x,y)-d_Z(a,b).
\end{equation*}
Taking the infima and suprema defining the Hausdorff distance gives
\begin{equation*}
d_{\mathrm H}^{Z/\gamma}\bigl(q(X'),q(Y')\bigr)
=d_{\mathrm H}^{Z}(X',Y')-d_Z(a,b)
=\dght(X,Y)-d_Z(a,b)
<\dght(X,Y),
\end{equation*}
which contradicts the definition of $\dght(X,Y)$.
\end{proof}

We now prove that the pointed distance recovers the unpointed distance after optimizing the
choice of roots.

\begin{proposition}
\label{prop:pointed-unpointed-relation}
For compact metric trees $X$ and $Y$,
\begin{equation}
\label{eq:pointed-unpointed-relation}
\dght(X,Y)
=
\min_{x_0\in X,\,y_0\in Y}
\dghtp\bigl((X,x_0),(Y,y_0)\bigr).
\end{equation}
\end{proposition}

\begin{proof}
Every pointed ambient realization is also an unpointed one, so for all
$x_0\in X$ and $y_0\in Y$,
\begin{equation}
\label{eq:unpointed-below-pointed}
\dght(X,Y)
\leq
\dghtp\bigl((X,x_0),(Y,y_0)\bigr).
\end{equation}

Choose an optimal realization $X',Y'\subseteq Z$ with $X'\cap Y'\neq\varnothing$, as in
\Cref{prop:intersecting-optimal-realization}.
Choose $z_0\in X'\cap Y'$ and let $x_0$ and $y_0$ be its preimages in $X$
and $Y$. The same ambient realization is then pointed, and
\begin{equation*}
\dghtp\bigl((X,x_0),(Y,y_0)\bigr)
\leq d_{\mathrm H}^Z(X',Y')
=\dght(X,Y).\qedhere
\end{equation*}
\end{proof}

\section{Common-Subtree Characterization}
\label{sec:common-subtree-characterization}

This section replaces the ambient-space optimization by an internal
optimization over common subtrees. We first extract common subtrees from
intersecting ambient realizations, then derive the rooted and unrooted
internal formulas for arboreal Gromov-Hausdorff distance, and finally prove that optimal common subtrees exist.

\subsection{From Ambient Intersections to Common Subtrees}

By \Cref{prop:intersecting-optimal-realization}, an optimal unpointed
realization may be chosen with intersecting ambient copies. We now identify
such an ambient intersection with isometric subtrees of the original trees. 

We first define the intrinsic data and its approximation cost.

\begin{definition}
\label{def:common-subtree-matching}
A \emph{common-subtree matching} between compact metric trees $X$ and $Y$
is a triple $(T_X,T_Y,\varphi)$, where $T_X\subseteq X$ and
$T_Y\subseteq Y$ are subtrees and $\varphi:T_X\to T_Y$ is an isometry. Its
cost is
\begin{equation}
\label{eq:common-subtree-cost}
\mathcal E_{X,Y}(T_X,T_Y)
:=
\max\left\{
d_{\mathrm H}^X(X,T_X),
d_{\mathrm H}^Y(Y,T_Y)
\right\}.
\end{equation}
For rooted trees $(X,x_0)$ and $(Y,y_0)$, the matching is \emph{rooted} if
$x_0\in T_X$, $y_0\in T_Y$, and $\varphi(x_0)=y_0$.
\end{definition}

\par\medskip
\noindent\begin{minipage}{\linewidth}
    \color{black}
    \centering
    \resizebox{0.95\linewidth}{!}{\begingroup
\color{black}
\begin{tikzpicture}[
    x=1cm,y=1cm,line cap=round,line join=round,
    tree edge/.style={draw=black!55,line width=.95pt},
    core/.style={line width=2pt},
    distance path/.style={draw=black,line width=1.8pt},
    endpoint/.style={circle,fill=black,inner sep=1.7pt}
]
    \def\matchedcore{\draw[core] (-1,0)--(1,0);
        \draw[core] (-1.6,1)--(-1,0)--(-1.7,-1);
        \draw[core] (1.8,1.2)--(1,0)--(1.6,-1);
        \foreach \p in {(-1,0),(1,0),(-1.6,1),(-1.7,-1),(1.8,1.2),(1.6,-1)}
            \fill \p circle[radius=1.7pt];
    }

    \begin{scope}[xshift=-4.05cm]
        \draw[tree edge] (-1.6,1)--(-2.65,1.15);
        \draw[tree edge] (-1.7,-1)--(-2.3,-1.55)--(-2.85,-1.65);
        \draw[tree edge] (-2.3,-1.55)--(-2.15,-2.15);
        \draw[tree edge] (1.8,1.2)--(2.3,1.85)--(2.9,2.05);
        \draw[tree edge] (2.3,1.85)--(2.2,2.4);
        \draw[tree edge] (1.6,-1)--(2.6,-1.6);
        \draw[distance path] (-1.6,1)--(-2.6,2.8)
            node[midway,left=5pt] {$r_X$};
        \node[endpoint] at (-2.6,2.8) {};
        \begin{scope}[draw=blue!65!black,fill=blue!65!black]
            \matchedcore
        \end{scope}
        \node[text=blue!65!black] at (0,-.55) {$T_X$};
        \node at (0,3.4) {$X$};
        \node at (0,-3.6) {$r_X:=d_{\mathrm H}^X(X,T_X)$};
    \end{scope}

    \draw[black!55,line width=.85pt,-{Latex[length=2.4mm]}]
        (-1.15,.25)--(1.25,.25)
        node[midway,above=4pt,text=black] {$\varphi:T_X\to T_Y$}
        node[midway,below=4pt,text=black,font=\small] {isometry};

    \begin{scope}[xshift=4.05cm]
        \draw[tree edge] (-1.6,1)--(-2.15,1.8)--(-2.65,2.05);
        \draw[tree edge] (-2.15,1.8)--(-1.95,2.35);
        \draw[tree edge] (-1.7,-1)--(-2.65,-1.3);
        \draw[tree edge] (1.8,1.2)--(2.5,1.5)--(2.9,2.15);
        \draw[tree edge] (2.5,1.5)--(3,1.4);
        \draw[tree edge] (0,0)--(.15,-1.15);
        \draw[distance path] (1.6,-1)--(3,-2.9)
            node[midway,right=5pt] {$r_Y$};
        \node[endpoint] at (3,-2.9) {};
        \begin{scope}[draw=green!40!black,fill=green!40!black]
            \matchedcore
        \end{scope}
        \node[text=green!40!black] at (0,.5) {$T_Y$};
        \node at (0,3.4) {$Y$};
        \node at (0,-3.6) {$r_Y:=d_{\mathrm H}^Y(Y,T_Y)$};
    \end{scope}

    \node at (0,-4.5)
        {$\mathcal E_{X,Y}(T_X,T_Y)=\max\{r_X,r_Y\}$};
\end{tikzpicture}
\endgroup
}
    \captionsetup{hypcap=false}
    
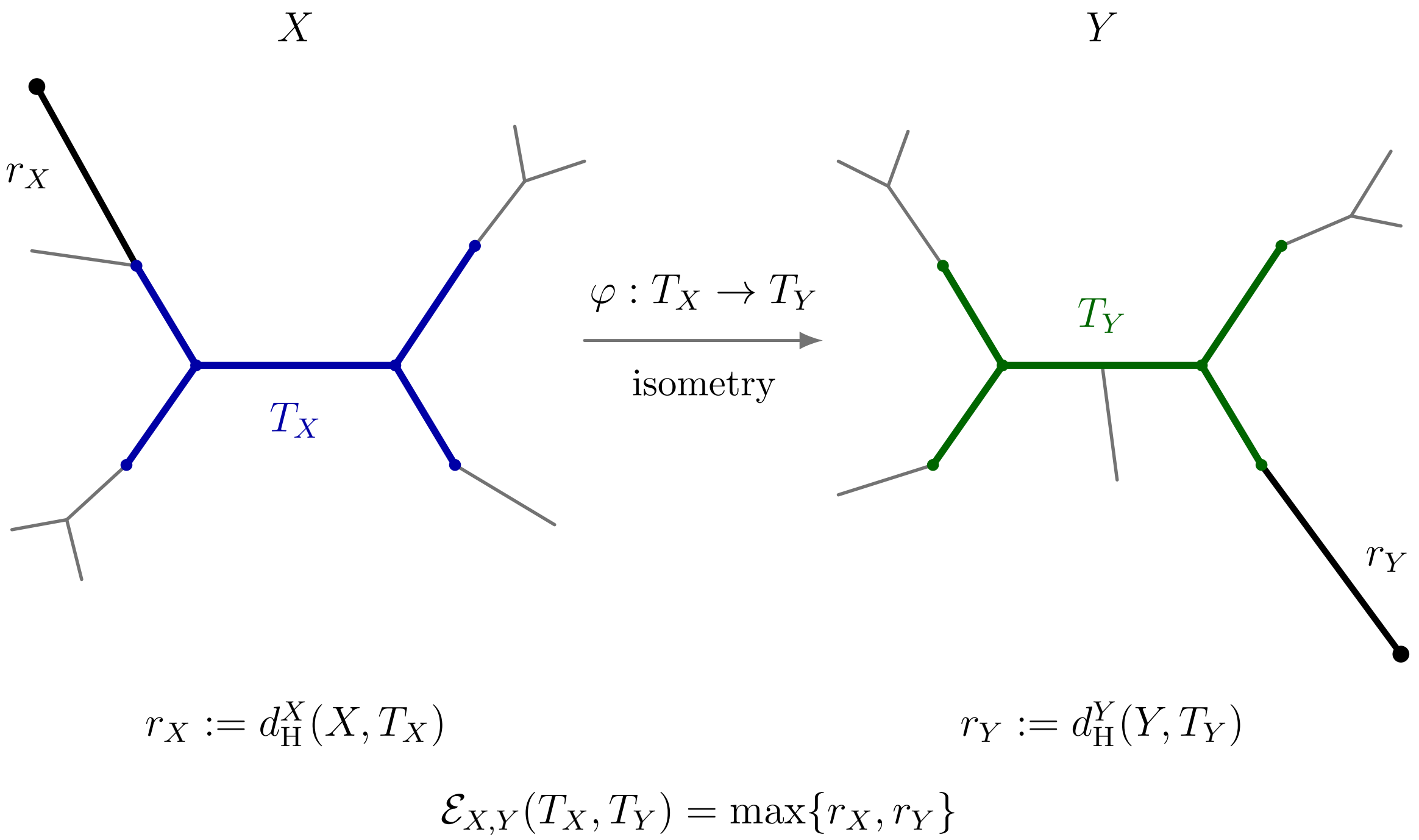
\captionof{figure}{A common-subtree matching and its cost,
    as in \Cref{def:common-subtree-matching}.}
    \label{fig:common-subtree-matching}
\end{minipage}
\par\medskip

The following proposition identifies common-subtree matchings with
intersecting ambient realizations and shows that their costs agree.

\begin{proposition}[Ambient/common-subtree dictionary]
\label{prop:ambient-common-subtree-dictionary}
Let $X$ and $Y$ be compact metric trees.
\begin{enumerate}[label=\textup{(\roman*)}]
\item
Let $(T_X,T_Y,\varphi)$ be a common-subtree matching. There are a
complete metric tree $Z$
and isometric embeddings $j_X:X\to Z$ and $j_Y:Y\to Z$ such that
\begin{equation*}
j_X(T_X)=j_Y(T_Y)=j_X(X)\cap j_Y(Y),
\end{equation*}
where the first equality identifies points according to $\varphi$. Moreover,
\begin{equation}
\label{eq:common-subtree-to-ambient}
d_{\mathrm H}^Z\bigl(j_X(X),j_Y(Y)\bigr)
=
\mathcal E_{X,Y}(T_X,T_Y).
\end{equation}

\item
Conversely, suppose $\iota_X:X\to Z$ and $\iota_Y:Y\to Z$ are isometric
embeddings into a complete metric tree and
$T':=\iota_X(X)\cap\iota_Y(Y)$ is nonempty. Then
\begin{equation*}
T_X:=\iota_X^{-1}(T'),
\qquad
T_Y:=\iota_Y^{-1}(T')
\end{equation*}
are subtrees, and
\begin{equation*}
\varphi
:=
\bigl(\iota_Y|_{T_Y}\bigr)^{-1}\circ\iota_X|_{T_X}
:T_X\longrightarrow T_Y
\end{equation*}
is an isometry. Thus $(T_X,T_Y,\varphi)$ is a common-subtree matching,
and
\begin{equation}
\label{eq:ambient-to-common-subtree}
d_{\mathrm H}^Z\bigl(\iota_X(X),\iota_Y(Y)\bigr)
=
\mathcal E_{X,Y}(T_X,T_Y).
\end{equation}
\end{enumerate}

For compact rooted metric trees $(X,x_0)$ and $(Y,y_0)$, the pointed
counterparts are as follows.
\begin{enumerate}[label=\textup{(P\arabic*)}]
\item
Let $(T_X,T_Y,\varphi)$ be a rooted common-subtree matching. Then there
are a complete rooted metric tree $(Z,z_0)$
and pointed isometric embeddings
\begin{equation*}
j_X:(X,x_0)\longrightarrow(Z,z_0),
\qquad
j_Y:(Y,y_0)\longrightarrow(Z,z_0),
\end{equation*}
which satisfy
\begin{equation*}
j_X(\tau)=j_Y\bigl(\varphi(\tau)\bigr)
\quad\text{for all }\tau\in T_X,
\qquad
j_X(X)\cap j_Y(Y)=j_X(T_X)=j_Y(T_Y),
\end{equation*}
and
\begin{equation*}
d_{\mathrm H}^Z\bigl(j_X(X),j_Y(Y)\bigr)
=
\mathcal E_{X,Y}(T_X,T_Y).
\end{equation*}

\item
Conversely, let $(Z,z_0)$ be a complete rooted metric tree and suppose
\begin{equation*}
\iota_X:(X,x_0)\longrightarrow(Z,z_0),
\qquad
\iota_Y:(Y,y_0)\longrightarrow(Z,z_0)
\end{equation*}
are pointed isometric embeddings.
Set
\begin{equation*}
T':=\iota_X(X)\cap\iota_Y(Y),
\qquad
T_X:=\iota_X^{-1}(T'),
\qquad
T_Y:=\iota_Y^{-1}(T').
\end{equation*}
Then $z_0\in T'$, the sets $T_X$ and $T_Y$ are subtrees containing $x_0$
and $y_0$, respectively, and
\begin{equation*}
\varphi
:=
\bigl(\iota_Y|_{T_Y}\bigr)^{-1}\circ\iota_X|_{T_X}
:(T_X,x_0)\longrightarrow (T_Y,y_0)
\end{equation*}
is an isometry. Thus $(T_X,T_Y,\varphi)$ is a rooted common-subtree
matching, and
\begin{equation*}
d_{\mathrm H}^Z\bigl(\iota_X(X),\iota_Y(Y)\bigr)
=
\mathcal E_{X,Y}(T_X,T_Y).
\end{equation*}
\end{enumerate}
\end{proposition}

\begin{proof}
For \textup{(i)}, glue $X$ and $Y$ along $T_X$ using the inclusion
$T_X\hookrightarrow X$ and the isometric embedding
$\varphi:T_X\to Y$. By \Cref{prop:tree-gluing}, the resulting space $Z$ is
a complete metric tree and the two copies intersect exactly in the
identified subtrees. Formula \Cref{eq:common-subtree-to-ambient} follows
from \Cref{prop:hausdorff-intersection}, since the two ambient embeddings
preserve all relevant distances.

For \textup{(ii)}, the intersection $T'$ is a compact subtree of $Z$.
Pulling it back gives the stated subtrees and isometry. Applying
\Cref{prop:hausdorff-intersection} to the two embedded copies and their
intersection gives \Cref{eq:ambient-to-common-subtree}.
The same arguments preserve the distinguished points in the pointed
setting.  \end{proof}

\subsection{Internal Formulas}

The preceding dictionary identifies the cost of a common-subtree
matching with the Hausdorff distance in its ambient realization.
Minimizing this cost eliminates the ambient tree from the definition
of the arboreal distances and gives the internal formulas below.

\begin{theorem}[Common-subtree formulas]
\label{thm:common-subtree-formulas}
For compact metric trees $X$ and $Y$,
\begin{equation}
\label{eq:common-subtree-formula}
\dght(X,Y)
=
\min_{\substack{
(T_X,T_Y,\varphi)\text{ a}\\
\text{common-subtree matching}
}}
\mathcal E_{X,Y}(T_X,T_Y)
.
\end{equation}
For compact rooted metric trees $(X,x_0)$ and $(Y,y_0)$,
\begin{equation}
\label{eq:pointed-common-subtree-formula}
\dghtp\bigl((X,x_0),(Y,y_0)\bigr)
=
\min_{\substack{
(T_X,T_Y,\varphi)\text{ a rooted}\\
\text{common-subtree matching}
}}
\mathcal E_{X,Y}(T_X,T_Y)
.
\end{equation}
\end{theorem}

\begin{proof}
Every common-subtree matching produces an ambient realization with exactly
the same cost by
\Cref{prop:ambient-common-subtree-dictionary}, so $\dght(X,Y)$ is at most
the right-hand side of \Cref{eq:common-subtree-formula}. Conversely, take
an intersecting optimal realization from
\Cref{prop:intersecting-optimal-realization}. Its intersection induces a
common-subtree matching whose cost is exactly $\dght(X,Y)$, again by
\Cref{prop:ambient-common-subtree-dictionary}. This also proves that the
minimum is attained. 

The same argument proves
\Cref{eq:pointed-common-subtree-formula}, using
\textup{(P1)} of \Cref{prop:ambient-common-subtree-dictionary} for the
matching-to-ambient direction and \textup{(P2)} for the
ambient-to-matching direction.
\end{proof}

\subsection{Optimal Common Subtrees}

The internal formulas identify the arboreal distances with minima over
common-subtree matchings. We now single out the matchings that attain these
minima and record how they correspond to optimal ambient realizations.
 In \Cref{prop:branch-vertex-reduction}, we use
these optimal roots to compute the unrooted distance between finite trees by
comparing pairs of branch vertices and treating common segments separately.

\begin{definition}
\label{def:optimal-common-subtree}
A common-subtree matching is \emph{optimal} if its cost equals
$\dght(X,Y)$. A rooted common-subtree matching is optimal if its cost equals
$\dghtp((X,x_0),(Y,y_0))$.
\end{definition}

\begin{corollary}[Optimal matchings and optimal embeddings]
\label{cor:optimal-common-subtrees-exist}

Every pair of compact metric trees admits an optimal common-subtree
matching, and every pair of compact rooted metric trees admits an optimal
rooted common-subtree matching. More precisely:
\begin{enumerate}[label=\textup{(\roman*)}]
\item
Suppose $\iota_X:X\to Z$ and $\iota_Y:Y\to Z$ are isometric embeddings into
a complete metric tree such that
\begin{equation*}
T':=\iota_X(X)\cap\iota_Y(Y)\neq\varnothing
\end{equation*}
and
\begin{equation*}
d_{\mathrm H}^Z\bigl(\iota_X(X),\iota_Y(Y)\bigr)=\dght(X,Y).
\end{equation*}
Then the subtrees and isometry
\begin{equation*}
T_X:=\iota_X^{-1}(T'),
\qquad
T_Y:=\iota_Y^{-1}(T'),
\qquad
\varphi:=
\bigl(\iota_Y|_{T_Y}\bigr)^{-1}\circ\iota_X|_{T_X}
\end{equation*}
from \textup{(ii)} of
\Cref{prop:ambient-common-subtree-dictionary} form an optimal
common-subtree matching.

\item
Conversely, if $(T_X,T_Y,\varphi)$ is an optimal common-subtree matching,
then the complete metric tree $Z$ and isometric embeddings $j_X:X\to Z$ and
$j_Y:Y\to Z$ furnished by \textup{(i)} of
\Cref{prop:ambient-common-subtree-dictionary} satisfy
\begin{equation*}
d_{\mathrm H}^Z\bigl(j_X(X),j_Y(Y)\bigr)=\dght(X,Y).
\end{equation*}
\end{enumerate}

For compact rooted metric trees, statement \textup{(i)} holds for pointed
isometric embeddings that realize $\dghtp$, and the construction in
\textup{(P2)} of \Cref{prop:ambient-common-subtree-dictionary} yields an
optimal rooted matching. Conversely, statement \textup{(ii)} holds for an
optimal rooted matching, with the pointed embeddings furnished by
\textup{(P1)} realizing $\dghtp$.
\end{corollary}

\begin{proof}
Existence follows from the two minimum formulas in
\Cref{thm:common-subtree-formulas}. In \textup{(i)}, the cost identity in
\textup{(ii)} of \Cref{prop:ambient-common-subtree-dictionary} gives
\begin{equation*}
\mathcal E_{X,Y}(T_X,T_Y)
=d_{\mathrm H}^Z\bigl(\iota_X(X),\iota_Y(Y)\bigr)
=\dght(X,Y),
\end{equation*}
so the induced matching is optimal. In \textup{(ii)}, the cost identity in
\textup{(i)} of the same proposition gives
\begin{equation*}
d_{\mathrm H}^Z\bigl(j_X(X),j_Y(Y)\bigr)
=\mathcal E_{X,Y}(T_X,T_Y)
=\dght(X,Y),
\end{equation*}
so the furnished embeddings realize the distance. The pointed assertions
follow identically from \textup{(P2)} and \textup{(P1)}, respectively, with
$\dghtp$ in place of $\dght$.
\end{proof}

The next consequence will allow us to recover the unpointed finite-tree
distance from rooted computations.

\begin{corollary}[Optimal roots from an optimal common subtree]
\label{cor:optimal-roots-from-common-subtree}
Let $(T_X,T_Y,\varphi)$ be an optimal common-subtree matching between
compact metric trees $X$ and $Y$. Then every $x\in T_X$ determines a pair
of optimal roots:
\begin{equation}
\label{eq:optimal-roots-from-common-subtree}
\dghtp\bigl((X,x),(Y,\varphi(x))\bigr)=\dght(X,Y).
\end{equation}
\end{corollary}

\begin{proof}
Root the matching at $x$ and $\varphi(x)$. The pointed formula
\Cref{eq:pointed-common-subtree-formula} gives
\begin{equation*}
\dghtp\bigl((X,x),(Y,\varphi(x))\bigr)
\leq
\mathcal E_{X,Y}(T_X,T_Y)
=\dght(X,Y).
\end{equation*}
The reverse inequality is \Cref{eq:unpointed-below-pointed}.
\end{proof}

\begin{remark}
The phrase ``largest common subtree'' refers here to minimizing the
Hausdorff cost \Cref{eq:common-subtree-cost}. It does not mean maximality by
inclusion or maximization of total edge length.
\end{remark}

\section{A Distortion Formula for Pointed Trees}
\label{sec:pointed-distortion}

This section gives a correspondence-based formula for the pointed
arboreal distance. We first encode rooted common-subtree matchings by
subtree-projection correspondences. We then define their arboreal
distortion and state the main formula immediately, before turning to the
structural characterization of finite-distortion correspondences that
proves it.

Throughout this section, $(X,x_0)$ and $(Y,y_0)$ are compact rooted metric
trees. 

\subsection{Subtree-Projection Correspondences}
\label{Sec:SPCs}
For $x\in X,y\in Y$, write
\begin{equation*}
r_X(x):=d_X(x_0,x),
\qquad
r_Y(y):=d_Y(y_0,y).
\end{equation*}
A \emph{correspondence} between $X$ and $Y$ is a relation
$R\subseteq X\times Y$ whose two coordinate projections are surjective.

Let $(T_X,T_Y,\varphi)$ be a rooted common-subtree matching. For
$z\in T_X$, define its attachment fibers by
\begin{equation*}
A_X(z):=\{x\in X\setminus T_X:\pi_{T_X}(x)=z\},
\end{equation*}
and
\begin{equation*}
A_Y(\varphi(z))
:=
\{y\in Y\setminus T_Y:\pi_{T_Y}(y)=\varphi(z)\}.
\end{equation*}

\begin{definition}[Subtree-projection correspondences]
\label{def:subtree-projection-correspondence}
The \emph{strong subtree-projection correspondence} associated to
$\varphi$ is
\begin{equation}
\label{eq:strong-subtree-projection-correspondence}
\resizebox{0.86\linewidth}{!}{$\displaystyle
R_{\varphi}^{\mathrm s}
:=
\left\{\bigl(x,\varphi(\pi_{T_X}(x))\bigr):x\in X\right\}
\cup
\left\{\bigl(\varphi^{-1}(\pi_{T_Y}(y)),y\bigr):y\in Y\right\}.
$}
\end{equation}
Its \emph{weak subtree-projection correspondence} is
\begin{equation}
\label{eq:weak-subtree-projection-correspondence}
R_{\varphi}^{\mathrm w}
:=R_{\varphi}^{\mathrm s}
\setminus
\left\{(z,\varphi(z)):z\in T_X,
A_X(z)\neq\varnothing,
A_Y(\varphi(z))\neq\varnothing\right\}.
\end{equation}
A relation $R\subseteq X\times Y$ is a \emph{subtree-projection
correspondence}, abbreviated SPC, if it is associated to some rooted
common-subtree matching and
\begin{equation}
\label{eq:spc-sandwich}
R_{\varphi}^{\mathrm w}
\subseteq R
\subseteq R_{\varphi}^{\mathrm s}.
\end{equation}
\end{definition}

We call $(z,\varphi(z))$, for $z\in T_X$, a \emph{core pair}. The weak
relation $R_{\varphi}^{\mathrm w}$ is obtained from $R_{\varphi}^{\mathrm s}$ by removing every pair that
can be removed while retaining a correspondence. More precisely, $R_{\varphi}^{\mathrm w}$ is the
unique inclusion-minimal subrelation of $R_{\varphi}^{\mathrm s}$ that is a
correspondence, as the next lemma shows.

\begin{lemma}
\label{lem:spcs-are-correspondences}
The relations $R_{\varphi}^{\mathrm s}$ and
$R_{\varphi}^{\mathrm w}$ are correspondences.
Moreover, $R_{\varphi}^{\mathrm w}$ is the unique inclusion-minimal
subrelation of $R_{\varphi}^{\mathrm s}$ that is a correspondence.
Every relation satisfying
\Cref{eq:spc-sandwich} is therefore a correspondence as well.
\end{lemma}

\begin{proof}

The first graph in
\Cref{eq:strong-subtree-projection-correspondence} covers $X$, and the
second covers $Y$, so $R_{\varphi}^{\mathrm s}$ is a correspondence. We
now determine which of its pairs can be removed without losing this
property.

If $x\in X\setminus T_X$, then
$(x,\varphi(\pi_{T_X}(x)))$ is the only pair in
$R_{\varphi}^{\mathrm s}$ with first coordinate $x$. Similarly, if
$y\in Y\setminus T_Y$, then
$(\varphi^{-1}(\pi_{T_Y}(y)),y)$ is the only pair in
$R_{\varphi}^{\mathrm s}$ with second coordinate $y$. Thus, every such pair is necessary for $R_{\varphi}^{\mathrm s}$ to remain a correspondence.

It remains to consider a core pair $(z,\varphi(z))$. If both
$A_X(z)$ and $A_Y(\varphi(z))$ are nonempty, choose
$x\in A_X(z)$ and $y\in A_Y(\varphi(z))$. Then
$(x,\varphi(z))$ and $(z,y)$ belong to
$R_{\varphi}^{\mathrm s}$, so they continue to cover the second coordinate
$\varphi(z)$ and the first coordinate $z$, respectively, after the core
pair is removed. Conversely, if $A_X(z)=\varnothing$, then
$(z,\varphi(z))$ is the only pair in $R_{\varphi}^{\mathrm s}$ with second
coordinate $\varphi(z)$; if $A_Y(\varphi(z))=\varnothing$, it is the only
pair with first coordinate $z$. Hence a core pair is removable precisely
when both attachment fibers are nonempty.

These are exactly the core pairs deleted in
\Cref{eq:weak-subtree-projection-correspondence}. It follows both that
$R_{\varphi}^{\mathrm w}$ is a correspondence and that every
correspondence contained in $R_{\varphi}^{\mathrm s}$ contains
$R_{\varphi}^{\mathrm w}$, so we are done.
\end{proof}

\subsection{Arboreal Distortion and the Main Formula}

For $p:=(x,y)\in X\times Y$, set
\begin{equation*}
\rho(p):=\min\{r_X(x),r_Y(y)\}.
\end{equation*}
Let $\tau_X(p)\in X$ and $\tau_Y(p)\in Y$ be the unique points satisfying
\begin{equation}
\label{eq:radial-truncations}
\tau_X(p)\in[x_0,x],
\qquad
\tau_Y(p)\in[y_0,y],
\qquad
r_X(\tau_X(p))=r_Y(\tau_Y(p))=\rho(p).
\end{equation}
We call $\tau_X(p)$ and $\tau_Y(p)$ the \emph{radial truncations} of $p$.
They lie at the largest common root distance of the two coordinates.

The role of these truncations is especially transparent for SPCs.

\begin{proposition}[Truncations of subtree-projection correspondences]
\label{prop:spc-truncations-are-projections}
If $R$ is an SPC associated to a rooted common-subtree matching
$(T_X,T_Y,\varphi)$, then every $(x,y)\in R$ satisfies
\begin{equation}
\label{eq:spc-truncations-are-projections}
\tau_X(x,y)=\pi_{T_X}(x),
\qquad
\tau_Y(x,y)=\pi_{T_Y}(y),
\qquad
\varphi(\tau_X(x,y))=\tau_Y(x,y).
\end{equation}
\end{proposition}

\begin{proof}
We may assume $R=R_{\varphi}^{\mathrm s}$. Consider a pair $p:=(x,\varphi(\pi_{T_X}(x)))$ belonging to the first
graph in \Cref{eq:strong-subtree-projection-correspondence}. Since $\varphi$
is an isometry and $\varphi(x_0)=y_0$, we have
$$
r_Y(\varphi(\pi_{T_X}(x)))=r_X(\pi_{T_X}(x))\leq r_X(x),
$$
where the final inequality holds because $x_0\in T_X$ and hence
$\pi_{T_X}(x)\in[x_0,x]$. Therefore,
$\rho(p)=r_X(\pi_{T_X}(x))$, and
\Cref{eq:spc-truncations-are-projections} follows. Pairs belonging to the
second graph in \Cref{eq:strong-subtree-projection-correspondence} are
handled similarly.
\end{proof}

The compatibility conditions below are designed to
recognize whether a correspondence $R\subseteq X\times Y$ is a SPC, whithout knowing the triple $(T_X,T_Y,\varphi)$ associated to $R$.

\begin{definition}[Pairwise arboreal distortion]
\label{def:pairwise-arboreal-distortion}
Two pairs $p:=(x,y)$ and $p':=(x',y')$ are \emph{SPC-compatible} if
the following conditions hold.
\begin{enumerate}[label=\textup{(A\arabic*)},leftmargin=*]
\item \label{(A1)}
The truncated pairs have the same internal distance:
\begin{equation}
\label{eq:arboreal-compatibility-isometry}
d_X\bigl(\tau_X(p),\tau_X(p')\bigr)
=
d_Y\bigl(\tau_Y(p),\tau_Y(p')\bigr).
\end{equation}

\item\label{(A2)}
Points on a component outside the truncated core keep the opposite
coordinate fixed. Explicitly,
\begin{align*}
x'\in[x,\tau_X(p))&\Longrightarrow y'=y,
&
x\in[x',\tau_X(p'))&\Longrightarrow y=y',\\
y'\in[y,\tau_Y(p))&\Longrightarrow x'=x,
&
y\in[y',\tau_Y(p'))&\Longrightarrow x=x'.
\end{align*}

\item\label{(A3)}
Points between a truncation and the root truncate to themselves:
\begin{align*}
x'\in[\tau_X(p),x_0]&\Longrightarrow\tau_X(p')=x',
&
x\in[\tau_X(p'),x_0]&\Longrightarrow\tau_X(p)=x,\\
y'\in[\tau_Y(p),y_0]&\Longrightarrow\tau_Y(p')=y',
&
y\in[\tau_Y(p'),y_0]&\Longrightarrow\tau_Y(p)=y.
\end{align*}
\end{enumerate}

Define
\begin{equation}
\label{eq:pairwise-arboreal-distortion}
\Delta_{\mathcal T^*}(p,p')
:=
\begin{cases}
\displaystyle
\max\left\{
|r_X(x)-r_Y(y)|,
|r_X(x')-r_Y(y')|
\right\},
&\text{if $p$ and $p'$ are SPC-compatible},\\[2mm]
+\infty,
&\text{otherwise}.
\end{cases}
\end{equation}
\end{definition}

\begin{definition}[Arboreal distortion of a correspondence]
\label{def:arboreal-distortion-correspondence}
For a correspondence $R\subseteq X\times Y$, define
\begin{equation}
\label{eq:arboreal-distortion-correspondence}
\operatorname{dis}_{\mathcal T^*}(R)
:=
\sup_{p,p'\in R}\Delta_{\mathcal T^*}(p,p').
\end{equation}
\end{definition}

We can now state the main result in this section:

\begin{theorem}[Pointed arboreal distortion formula]
\label{thm:pointed-arboreal-distortion-formula}
For compact rooted metric trees $(X,x_0)$ and $(Y,y_0)$,
\begin{equation}
\label{eq:pointed-arboreal-distortion-formula}
\dghtp\bigl((X,x_0),(Y,y_0)\bigr)
=
\inf_{R}
\operatorname{dis}_{\mathcal T^*}(R),
\end{equation}
where the infimum ranges over correspondences $R\subseteq X\times Y$.
The infimum is attained by an SPC associated to any optimal rooted
common-subtree matching.
\end{theorem}

\Cref{thm:pointed-arboreal-distortion-formula} is an immediate consequence of
\Cref{thm:common-subtree-formulas}, \Cref{cor:optimal-common-subtrees-exist} and the following result:

\begin{proposition}[Finite-distortion correspondences]
\label{prop:finite-distortion-correspondences}
Let $R\subseteq X\times Y$ be a correspondence.
\begin{enumerate}[label=\textup{(\roman*)}]
\item
$\operatorname{dis}_{\mathcal T^*}(R)<\infty$ if and only if $R$ is an SPC.

\item
If $R$ is an SPC associated to the rooted common-subtree matching
$(T_X,T_Y,\varphi)$, then
\begin{equation}
\label{eq:spc-distortion-cost}
\operatorname{dis}_{\mathcal T^*}(R)
=
\mathcal E_{X,Y}(T_X,T_Y).
\end{equation}
\end{enumerate}
\end{proposition}

\subsection{Finite-Distortion Correspondences}

We begin with the more involved direction of
\Cref{prop:finite-distortion-correspondences}. Throughout the next five
lemmas, let $R\subseteq X\times Y$ be a correspondence with
$\operatorname{dis}_{\mathcal T^*}(R)<\infty$. To prove that $R$ is a SPC, we first reconstruct its matched
cores and their rooted isometry intrinsically using radial truncations.

\begin{lemma}[Truncation independence]
\label{lem:finite-distortion-truncation-independence}
Let $R\subseteq X\times Y$ be a correspondence. If
$\operatorname{dis}_{\mathcal T^*}(R)<\infty$, there are well-defined maps
\begin{equation*}
P_X:X\longrightarrow X,
\qquad
P_Y:Y\longrightarrow Y
\end{equation*}
defined by
\begin{equation}
\label{eq:finite-distortion-core-maps}
P_X(x):=\tau_X(x,y),
\qquad
P_Y(y):=\tau_Y(x,y)
\textup{ for all }(x,y)\in R.
\end{equation}
\end{lemma}

\begin{proof}
Surjectivity of the first coordinate projection of $R$ supplies at least
one $y$ for every $x\in X$. Suppose $(x,y),(x,y')\in R$ gave distinct
$X$-truncations $u$ and $u'$. They are ordered on $[x_0,x]$; after
interchanging the two pairs, assume $u$ lies strictly closer to $x_0$ than
$u'$. Then $u\neq x$ and
\begin{equation*}
x\in[x,u).
\end{equation*}
The first implication in \Cref{(A2)}, applied to
$p:=(x,y)$ and $p':=(x,y')$, gives $y'=y$. But the truncation of the
pair $(x,y)$ is unique, contradicting $u\neq u'$. Thus $P_X$ is
well defined. Surjectivity of the second coordinate projection and the
third implication in \Cref{(A2)} give the symmetric conclusion for
$P_Y$.
\end{proof}

Set
\begin{equation}
\label{eq:finite-distortion-cores}
T_X:=P_X(X),
\qquad
T_Y:=P_Y(Y).
\end{equation}

\begin{lemma}[Initial-segment closure]
\label{lem:finite-distortion-rooted-convexity}
The sets $T_X$ and $T_Y$ are geodesically convex subsets of $X,Y$ containing the roots $x_0,y_0$ respectively.
Moreover,
\begin{equation*}
P_X|_{T_X}=\operatorname{id}_{T_X},
\qquad
P_Y|_{T_Y}=\operatorname{id}_{T_Y}.
\end{equation*}
\end{lemma}

\begin{proof}
Surjectivity provides a pair $(x_0,y)\in R$, and
\Cref{eq:radial-truncations} gives $P_X(x_0)=x_0$.
Hence $x_0\in T_X$.
To prove that $T_X$ is geodesically convex, it will be enough to prove that for all $z\in T_X$, the segment $[x_0,z]$ is contained in $T_X$. Indeed, then for any $z,z'\in T_X$ we have $$[z,z']\subseteq[z,x_0]\cup[z',x_0]\subseteq T_X.$$
Let $z\in T_X$, choose $x\in X$ with $P_X(x)=z$,
and then choose $y\in Y$ such that $(x,y)\in R$. Take
$w\in[x_0,z]$. Again by surjectivity, choose $(w,y_w)\in R$. Since
\begin{equation*}
w\in[\tau_X(x,y),x_0]=[z,x_0],
\end{equation*}
the first implication in \Cref{(A3)} gives
$\tau_X(w,y_w)=w$, and hence $P_X(w)=w$. Thus
$[x_0,z]\subseteq T_X$, and taking $w=z$ shows that $P_X(z)=z$.
The proof for $T_Y$ is similar.
\end{proof}

\begin{lemma}[Nearest points]
\label{lem:finite-distortion-nearest-points}
For every $x\in X$ and $y\in Y$, the points $P_X(x)$ and $P_Y(y)$ are the
unique nearest points in $T_X$ and $T_Y$, respectively.
\end{lemma}

\begin{proof}
Fix $x\in X$ and set $u:=P_X(x)$. If $x=u$ the result is immediate, so we may assume $x\neq u$. By surjectivity we have $(x,y)\in R$ for some $y\in Y$, so that $r_Y(y)=r_X(u)$.
It will be enough to show that 
\begin{equation}
\label{eq:no-core-point-beyond-truncation}
T_X\cap[x,u)=\varnothing,
\end{equation}
because then, as $u\in T_X$, $[x,u]$ must be the shortest segment from $x$ to $T_X$. 
If $v$ belonged to $T_X\cap[x,u)$, then
$P_X(v)=v$ by \Cref{lem:finite-distortion-rooted-convexity}. Choose
$(v,y')\in R$ by surjectivity. The first implication in \Cref{(A2)}
applied to $(x,y)$ and $(v,y')$ gives $y'=y$. Thus,
\begin{equation*}
r_Y(y)=r_X(u)<r_X(v).
\end{equation*}
Consequently the $X$-truncation of $(v,y)$ is $u$, contradicting
$P_X(v)=v$. This proves \Cref{eq:no-core-point-beyond-truncation}. The argument for
$P_Y(y)$ is symmetric, using the third implication in \Cref{(A2)}.
\end{proof}

\begin{lemma}[Closed recovered cores]
\label{lem:finite-distortion-closed-cores}
The sets $T_X$ and $T_Y$ are compact rooted subtrees, and
\begin{equation}
\label{eq:finite-distortion-maps-are-projections}
P_X=\pi_{T_X},
\qquad
P_Y=\pi_{T_Y}.
\end{equation}
\end{lemma}

\begin{proof}
By \Cref{lem:finite-distortion-nearest-points},
\begin{equation*}
d_X(x,P_X(x))=d_X(x,T_X)
\qquad\text{for all }x\in X.
\end{equation*}
If $z\in\overline{T_X}$, then $d_X(z,T_X)=0$, so
$d_X(z,P_X(z))=0$ and $z=P_X(z)\in T_X$. Thus $T_X$ is closed, and hence a subtree by \Cref{lem:finite-distortion-rooted-convexity}; it is compact
because $X$ is compact.
\Cref{eq:finite-distortion-maps-are-projections} is another way to express \Cref{lem:finite-distortion-nearest-points}.
The proof for
$T_Y$ is identical.
\end{proof}

\begin{lemma}[Induced core isometry]
\label{lem:finite-distortion-induced-isometry}
There is a unique root-preserving isometry
\begin{equation*}
\varphi:T_X\longrightarrow T_Y
\end{equation*}
defined by
\begin{equation}
\label{eq:distortion-induced-core-isometry}
\varphi(P_X(x)):=P_Y(y)
\qquad\text{for all }(x,y)\in R.
\end{equation}
\end{lemma}

\begin{proof}
Every point of $T_X$ has the form $P_X(x)$, and surjectivity of $R$ onto
$X$ supplies a pair $(x,y)$ with which to define $\varphi(P_X(x))$ using \Cref{eq:distortion-induced-core-isometry}. If
$(x,y),(x',y')\in R$ and $P_X(x)=P_X(x')$, condition \Cref{(A1)} gives
\begin{equation*}
d_Y(P_Y(y),P_Y(y'))=d_X(P_X(x),P_X(x'))=0,
\end{equation*}
so $\varphi$ is well defined. The same identity shows
that $\varphi$ preserves every distance. Surjectivity of $R$ onto $Y$
shows that every $P_Y(y)\in T_Y$ is in its image. Finally, choose
$(x_0,y)\in R$. Then
\Cref{eq:radial-truncations,eq:finite-distortion-core-maps} give
$P_X(x_0)=x_0$ and $P_Y(y)=y_0$, so $\varphi(x_0)=y_0$.
\end{proof}

\begin{proof}[Proof of \Cref{prop:finite-distortion-correspondences}]
Suppose first that $R$ is an SPC associated to
$(T_X,T_Y,\varphi)$. \Cref{(A1)} follows immediately from \Cref{eq:spc-truncations-are-projections} and the fact that $\varphi$ is an isometry.

Let $p:=(x,y)$ and $p':=(x',y')$ belong to $R$. For the first implication in
\Cref{(A2)}, suppose
\begin{equation*}
x'\in[x,\tau_X(p))=[x,\pi_{T_X}(x)).
\end{equation*}
Then $x,x'\notin T_X$, and the gate property
\Cref{eq:subtree-gate-property} gives
$\pi_{T_X}(x')=\pi_{T_X}(x)$. Consequently both $p$ and $p'$ lie in the
first graph of \Cref{eq:strong-subtree-projection-correspondence}, and
\begin{equation*}
y'=\varphi(\pi_{T_X}(x'))
=\varphi(\pi_{T_X}(x))=y.
\end{equation*}
Interchanging $p$ and $p'$, and $(X,x_0)$ and $(Y,y_0)$, proves the other three implications in \Cref{(A2)}.

For the first implication in \Cref{(A3)}, suppose
\begin{equation*}
x'\in[\tau_X(p),x_0]=[\pi_{T_X}(x),x_0]\subseteq T_X.
\end{equation*}
If $p'$ lies in the first graph, then $y'=\varphi(x')$ and its coordinates
have equal root distance. If $p'$ lies in the second graph, then
$x'=\varphi^{-1}(\pi_{T_Y}(y'))$ and
$r_X(x')\leq r_Y(y')$. In either case $\tau_X(p')=x'$. Interchanging the
pairs and then the two rooted trees again gives the remaining three
implications. Thus every two pairs in $R$ are SPC-compatible. Compactness
of $X$ and $Y$ bounds all root distances, so
$\operatorname{dis}_{\mathcal T^*}(R)<\infty$.

We now verify \Cref{eq:spc-distortion-cost}. For a first-graph pair
$(x,\varphi(\pi_{T_X}(x)))$,
\begin{equation*}
\left|r_X(x)-r_Y(\varphi(\pi_{T_X}(x)))\right|
=d_X(x,T_X),
\end{equation*}
and, symmetrically, a second-graph pair arising from $y\in Y$ contributes
$d_Y(y,T_Y)$. The weak relation contains all first-graph pairs arising
from $X\setminus T_X$ and all second-graph pairs arising from
$Y\setminus T_Y$. On the other hand, every pair in
$R_{\varphi}^{\mathrm s}\setminus R_{\varphi}^{\mathrm w}$ is a core pair
$(z,\varphi(z))$ and therefore contributes
$|r_X(z)-r_Y(\varphi(z))|=0$. Since
$R_{\varphi}^{\mathrm w}\subseteq R\subseteq R_{\varphi}^{\mathrm s}$,
\begin{align*}
\sup_{(x,y)\in R}|r_X(x)-r_Y(y)|
&=
\max\left\{
\sup_{x\in X}d_X(x,T_X),
\sup_{y\in Y}d_Y(y,T_Y)
\right\}\\
&=\mathcal E_{X,Y}(T_X,T_Y).
\end{align*}
Since every two pairs are SPC-compatible,
\Cref{eq:pairwise-arboreal-distortion} identifies the arboreal distortion
with the supremum on the left. This proves
\Cref{eq:spc-distortion-cost} and the forward implication in \textup{(i)}.

Conversely, suppose
$\operatorname{dis}_{\mathcal T^*}(R)<\infty$. By
\Cref{lem:finite-distortion-truncation-independence}, the maps $P_X,P_Y$
are well defined. By
\Cref{lem:finite-distortion-rooted-convexity,lem:finite-distortion-nearest-points,lem:finite-distortion-closed-cores},
they reconstruct compact rooted subtrees $T_X,T_Y$ and are their
nearest-point projections. Finally,
\Cref{lem:finite-distortion-induced-isometry} gives a rooted isometry
$\varphi:T_X\to T_Y$ satisfying
\Cref{eq:distortion-induced-core-isometry}.

It remains to prove \Cref{eq:spc-sandwich}.
\begin{equation*}
R_{\varphi}^{\mathrm w}
\subseteq R
\subseteq R_{\varphi}^{\mathrm s}.
\end{equation*}
We start with the upper inclusion $R\subseteq R_{\varphi}^{\mathrm s}$.
For
$(x,y)\in R$, either $r_Y(y)\leq r_X(x)$ or
$r_X(x)\leq r_Y(y)$. In the first case,
$P_Y(y)=\tau_Y(x,y)=y$, and
\Cref{eq:distortion-induced-core-isometry} gives
\begin{equation*}
(x,y)=\bigl(x,\varphi(\pi_{T_X}(x))\bigr),
\end{equation*}
which lies in the first graph of
\Cref{eq:strong-subtree-projection-correspondence}. In the second case,
$P_X(x)=x$ and
\begin{equation*}
(x,y)=\bigl(\varphi^{-1}(\pi_{T_Y}(y)),y\bigr),
\end{equation*}
which lies in the second graph. Hence
\begin{equation}
\label{eq:finite-distortion-upper-spc-inclusion}
R\subseteq R_{\varphi}^{\mathrm s}.
\end{equation}

For the lower inclusion, surjectivity is essential twice. If
$x\in X\setminus T_X$, surjectivity onto $X$ supplies some
$(x,y)\in R$. By
\Cref{eq:finite-distortion-upper-spc-inclusion}, this pair belongs to the
strong relation; it cannot belong to the second graph because its first
coordinate is not in $T_X$. Therefore it is the forced first-graph pair
\begin{equation*}
\bigl(x,\varphi(\pi_{T_X}(x))\bigr)\in R.
\end{equation*}
Surjectivity onto $Y$ symmetrically forces every second-graph pair arising
from $y\in Y\setminus T_Y$ to belong to $R$.

It remains to consider a core pair $(z,\varphi(z))$.
If
$A_Y(\varphi(z))=\varnothing$, surjectivity onto $X$ supplies
$(z,y)\in R$ for some $y\in Y$. The upper inclusion and the empty attachment fiber force
$y=\varphi(z)$. If $A_X(z)=\varnothing$, surjectivity onto $Y$ similarly
supplies $(x,\varphi(z))\in R$ and forces $x=z$. Hence every core pair not
deleted in the weak relation belongs to $R$. 
\end{proof}

\section{Metric Geometry of Arboreal Tree Spaces}
\label{sec:metric-geometry}

This section studies the large-scale and local metric geometry of the spaces $\mathfrak T,\mathfrak T^*$ of 
unpointed and rooted arboreal trees with arboreal Gromov-Hausdorff distance. We first develop persistent
branching as a source of metric lower bounds for $d_{\mathrm{GH}}^{\mathcal{T}}$ and then use it to compare the
arboreal and ordinary Gromov--Hausdorff distances. We next study geodesics in $\mathfrak T$,
including their realization as geodesics in the Hausdorff distance inside a single ambient metric tree and their
systematic nonuniqueness. The remaining subsections address completeness,
nowhere local compactness, and precompactness.

\subsection{Persistent Branching and Metric Lower Bounds}
\label{subsec:persistent-branching-lower-bounds}

The restriction to ambient metric trees makes branching rigid in a way that
ordinary Gromov--Hausdorff distance does not detect.  A subtree \(S\subseteq X\) satisfying
\(d_{\mathrm H}^X(X,S)\leq\delta\) cannot omit a point from which at least two directions of height greater than \(\delta\) emanate.
We first quantify this observation and then use
the resulting filtered branch loci to obtain a direct lower bound for
\(\dght\).

\begin{definition}[\(k\)-persistence]
\label{def:branch-persistence}
For a compact metric tree \(X\) and \(v\in X\), let
\(\mathcal C_X(v)\) be the family of connected components of \(X\setminus\{v\}\) and,
for \(U\in\mathcal C_X(v)\), set
\begin{equation*}
h_v(U):=\sup_{x\in U}d_X(v,x).
\end{equation*}
We call \(h_v(U)\) the \emph{height of \(U\) from \(v\)}. For every integer \(k\geq2\), define
\begin{equation}
\label{eq:branch-persistence}
\operatorname{pers}_X^k(v)
:=
\sup\left\{r\geq0:
\#\{U\in\mathcal C_X(v):h_v(U)>r\}\geq k\right\},
\end{equation}
with value zero if the displayed set is empty. We call
\(\operatorname{pers}_X^k(v)\) the \emph{\(k\)-persistence of \(v\) in
\(X\)}. For \(r>0\), set
\begin{equation*}
B_r^k(X):=\{v\in X:\operatorname{pers}_X^k(v)\geq r\}.
\end{equation*}
We call \(B_r^k(X)\) the \emph{\(r\)-persistent \(k\)-branch locus} of $X$. The closed
convex hull
\begin{equation*}
\Sigma_r^k(X):=
\overline{\operatorname{conv}}\bigl(B_r^k(X)\bigr)
\end{equation*}
is the \emph{\(r\)-persistent \(k\)-branching skeleton}; it is allowed to be
empty.
\end{definition}

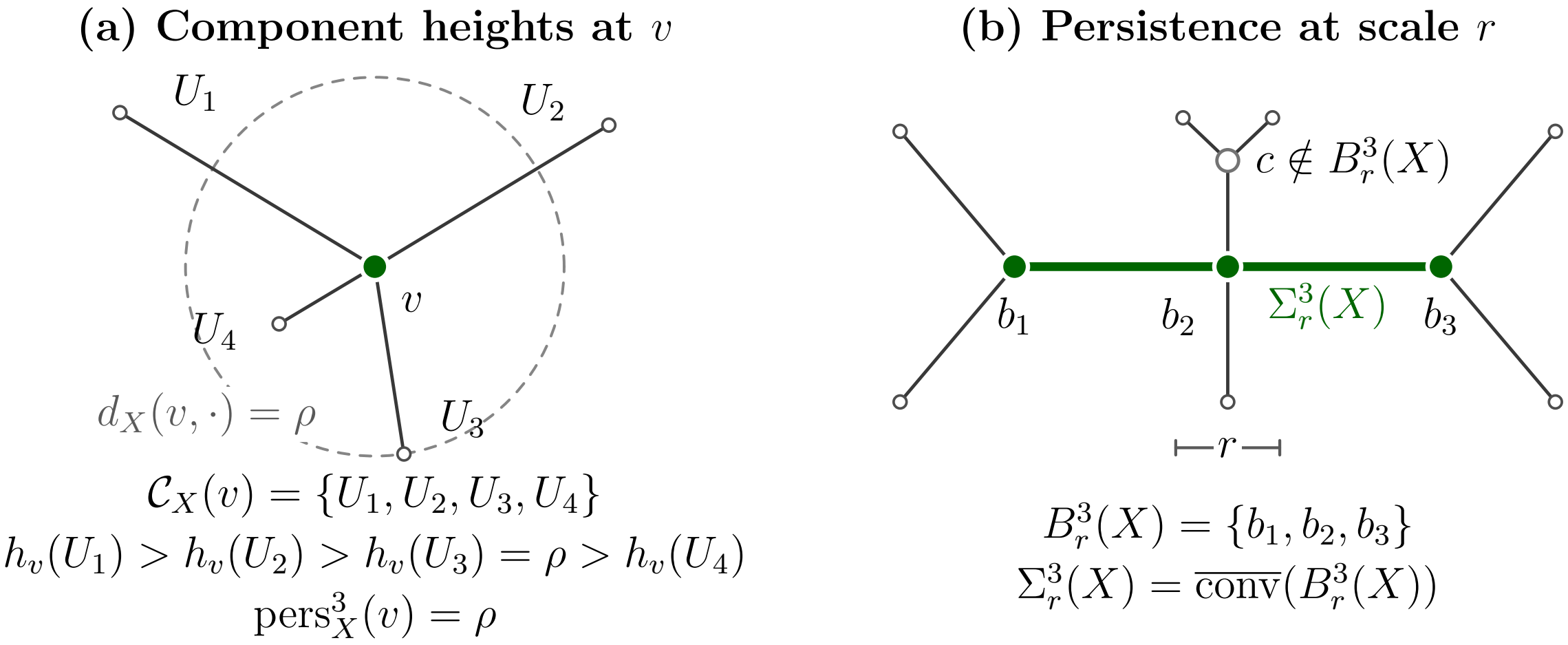
\begin{figure}[htbp]
    \centering
\begin{tikzpicture}[
    x=1cm,
    y=1cm,
    line cap=round,
    line join=round,
    tree edge/.style={draw=black!78,line width=0.9pt},
    skeleton/.style={draw=darkgreen,line width=2.4pt},
    threshold/.style={draw=black!48,dashed,line width=0.75pt},
    persistent/.style={circle,draw=white,fill=darkgreen,
                       line width=1.2pt,inner sep=2.6pt},
    ordinary branch/.style={circle,draw=black!55,fill=white,
                            line width=0.9pt,inner sep=2.1pt},
    leaf/.style={circle,draw=black!70,fill=white,line width=0.7pt,
                 inner sep=1.25pt},
    panel title/.style={font=\bfseries}
]
    \begin{scope}[xshift=3.15cm,yshift=2.45cm]
        \coordinate (v) at (0,0);
        \coordinate (u1) at (-2.45,1.48);
        \coordinate (u2) at (2.25,1.36);
        \coordinate (u3) at (0.28,-1.80);
        \coordinate (u4) at (-0.92,-0.55);

        \draw[threshold] (v) circle[radius=1.82];
        \node[fill=white,inner sep=1.5pt,text=black!65]
            at (-1.62,-1.42) {$d_X(v,\cdot)=\rho$};

        \draw[tree edge] (v) -- (u1);
        \draw[tree edge] (v) -- (u2);
        \draw[tree edge] (v) -- (u3);
        \draw[tree edge] (v) -- (u4);

        \node[persistent,label=below right:{$v$}] at (v) {};
        \node[leaf] at (u1) {};
        \node[leaf] at (u2) {};
        \node[leaf] at (u3) {};
        \node[leaf] at (u4) {};

        \node[fill=white,inner sep=1.5pt] at (-1.72,1.67) {$U_1$};
        \node[fill=white,inner sep=1.5pt] at (1.62,1.58) {$U_2$};
        \node[right] at (0.48,-1.46) {$U_3$};
        \node[left] at (-1.17,-0.62) {$U_4$};

        \node[panel title] at (0,2.28)
            {\textup{(a)} Component heights at \(v\)};
        \node[align=center] at (0,-2.78)
            {\(\mathcal C_X(v)=\{U_1,U_2,U_3,U_4\}\)\\[2pt]
             \(h_v(U_1)>h_v(U_2)>h_v(U_3)=\rho>h_v(U_4)\)\\[2pt]
             \(\operatorname{pers}_X^3(v)=\rho\)};
    \end{scope}

    \begin{scope}[xshift=11.35cm,yshift=2.45cm]
        \coordinate (b1) at (-2.05,0);
        \coordinate (b2) at (0,0);
        \coordinate (b3) at (2.05,0);
        \coordinate (l1) at (-3.15,1.30);
        \coordinate (l2) at (-3.15,-1.30);
        \coordinate (r1) at (3.15,1.30);
        \coordinate (r2) at (3.15,-1.30);
        \coordinate (c) at (0,1.02);
        \coordinate (cu) at (-0.43,1.43);
        \coordinate (cv) at (0.43,1.43);
        \coordinate (m) at (0,-1.30);

        \draw[tree edge] (b1) -- (b2) -- (b3);
        \draw[skeleton] (b1) -- (b2) -- (b3);
        \draw[tree edge] (b1) -- (l1);
        \draw[tree edge] (b1) -- (l2);
        \draw[tree edge] (b3) -- (r1);
        \draw[tree edge] (b3) -- (r2);
        \draw[tree edge] (b2) -- (c);
        \draw[tree edge] (c) -- (cu);
        \draw[tree edge] (c) -- (cv);
        \draw[tree edge] (b2) -- (m);

        \node[persistent,label=below:{$b_1$}] at (b1) {};
        \node[persistent,label={[label distance=2pt]below left:{$b_2$}}] at (b2) {};
        \node[persistent,label=below:{$b_3$}] at (b3) {};
        \node[ordinary branch,label=right:{$c\notin B_r^3(X)$}] at (c) {};

        \node[leaf] at (l1) {};
        \node[leaf] at (l2) {};
        \node[leaf] at (r1) {};
        \node[leaf] at (r2) {};
        \node[leaf] at (cu) {};
        \node[leaf] at (cv) {};
        \node[leaf] at (m) {};

        \node[panel title] at (0,2.28)
            {\textup{(b)} Persistence at scale \(r\)};
        \node[text=darkgreen,fill=white,inner sep=1.5pt]
            at (0.96,-0.38) {$\Sigma_r^3(X)$};
        \node[align=center] at (0,-2.78)
            {\(B_r^3(X)=\{b_1,b_2,b_3\}\)\\[2pt]
             \(\Sigma_r^3(X)=\overline{\operatorname{conv}}(B_r^3(X))\)};

        \draw[black!65,line width=0.8pt] (-0.5,-1.74) -- (0.5,-1.74);
        \draw[black!65,line width=0.8pt] (-0.5,-1.67) -- (-0.5,-1.81);
        \draw[black!65,line width=0.8pt] (0.5,-1.67) -- (0.5,-1.81);
        \node[fill=white,inner sep=1pt] at (0,-1.74) {$r$};
    \end{scope}
\end{tikzpicture}\kern\fontdimen2
    \caption{Branch persistence and the persistent branching skeleton for \(k=3\).
    \textup{(a)} The components of \(X\setminus\{v\}\) are ordered by their
    heights from \(v\); the third-largest height is
    \(\rho:=\operatorname{pers}_X^3(v)\), so \(v\in B_r^3(X)\) exactly when
    \(0<r\leq\rho\).
    \textup{(b)} At the displayed scale \(r\), the filled vertices form
    \(B_r^3(X)=\{b_1,b_2,b_3\}\), and the thick subtree joining them is
    \(\Sigma_r^3(X)=\overline{\operatorname{conv}}(B_r^3(X))\). The hollow
    branch point \(c\) has two short outgoing branches and does not belong
    to \(B_r^3(X)\).}
    \label{fig:branch-persistence}
\end{figure}
\FloatBarrier

\Cref{fig:branch-persistence} summarizes the four objects in \Cref{def:branch-persistence}
at both a single branch point and a fixed global scale.

Equivalently, \(\operatorname{pers}_X^k(v)\) is the \(k\)-th largest height of a
component of \(X\setminus\{v\}\), with value zero if there are fewer than
\(k\) components. Thus it is positive precisely at points of degree at
least \(k\) and records the largest scale below which \(k\) distinct
directions at \(v\) remain visible. In particular, \(k=3\) detects branch
points, whereas \(k=2\) also detects nonbranching interior points.
The metric on \(B_r^k(X)\), not only its cardinality or the persistence
values of its points, records the spatial arrangement of the points with
at least \(k\) directions that survive at scale \(r\).
For every \(r>0\) and every integer \(k\geq2\),
\(B_r^{k+1}(X)\subseteq B_r^k(X)\).

\begin{lemma}[Finiteness of persistent branch loci]
\label{lem:persistent-branch-locus-finite}
For every compact metric tree \(X\), every \(r>0\), and every integer
\(k\geq3\), the set \(B_r^k(X)\) is finite.
\end{lemma}

\begin{proof}
Let \(N\) be a finite \(r/4\)-net in \(X\). For every \(v\in B_r^k(X)\),
choose three points \(x_1,x_2,x_3\) lying in distinct components of
\(X\setminus\{v\}\) and satisfying \(d_X(v,x_i)\geq r\).
These heights are attained because the closure of each component is
compact and adds only \(v\). Choose \(z_i\in N\)
with \(d_X(x_i,z_i)\leq r/4\). The point \(z_i\) lies in the same component of
\(X\setminus\{v\}\) as \(x_i\); otherwise the segment from \(x_i\) to
\(z_i\) would pass through \(v\) and have length at least \(r\).
Consequently, \(v\) is the median determined by \(z_1,z_2,z_3\).  Since a
triple in the finite set \(N\) has a unique median, \(B_r^k(X)\) is contained
in the finite set of medians of triples from \(N\).
\end{proof}

\begin{lemma}[The two-persistent core]
\label{lem:two-persistent-core}
Let \(X\) be a compact metric tree and let
\(0<r\leq\frac{\operatorname{diam}(X)}{2}\). Then \(B_r^2(X)\) is a
subtree that is a finite union of segments, \(B_r^2(X)=\Sigma_r^2(X)\),
and it is the smallest subtree of \(X\),
with respect to inclusion, whose Hausdorff distance from \(X\) is at
most \(r\).

If \(r>\frac{\operatorname{diam}(X)}{2}\), then \(B_r^2(X)=\varnothing\).
\end{lemma}

\par\medskip
\noindent\begin{minipage}{\linewidth}
    \color{black}
    \centering
\begingroup
\color{black}
\begin{tikzpicture}[
    x=1cm,y=1cm,line cap=round,line join=round,
    tree edge/.style={draw=black!55,line width=.95pt},
    core/.style={draw=green!40!black,line width=2.3pt},
    core endpoint/.style={circle,fill=green!40!black,inner sep=1.9pt}
]
    \draw[tree edge] (-4,0)--(4,0);
    \draw[tree edge] (-2,0)--(-2,2.4);
    \draw[tree edge] (.4,0)--(.7,.65);
    \draw[tree edge] (0,0)--(0,-1.2);
    \draw[tree edge] (-.3,-1.6)--(0,-1.2)--(.3,-1.6);
    \draw[tree edge] (2,0)--(3.5,-2);

    \draw[core] (-3,0)--(3,0);
    \draw[core] (-2,0)--(-2,1.4);
    \draw[core] (0,0)--(0,-.7);
    \draw[core] (2,0)--(2.9,-1.2);
    \foreach \p in {(-3,0),(3,0),(-2,1.4),(0,-.7),(2.9,-1.2)}
        \node[core endpoint] at \p {};

    \node[text=green!40!black] at (.3,1.55) {$B_r^2(X)$};
    \node at (3.8,1.8) {$X$};

    \draw[black!55,line width=.65pt] (3,.35)--(4,.35);
    \draw[black!55,line width=.65pt] (3,.27)--(3,.43);
    \draw[black!55,line width=.65pt] (4,.27)--(4,.43);
    \node[above=2pt] at (3.5,.35) {$r$};

    \draw[black!70,line width=.85pt] (-3.7,-2.2)--(-2.7,-2.2);
    \draw[black!70,line width=.85pt] (-3.7,-2.12)--(-3.7,-2.28);
    \draw[black!70,line width=.85pt] (-2.7,-2.12)--(-2.7,-2.28);
    \node[below=3pt] at (-3.2,-2.2) {$r$};
\end{tikzpicture}
\endgroup
    \captionsetup{hypcap=false}
    
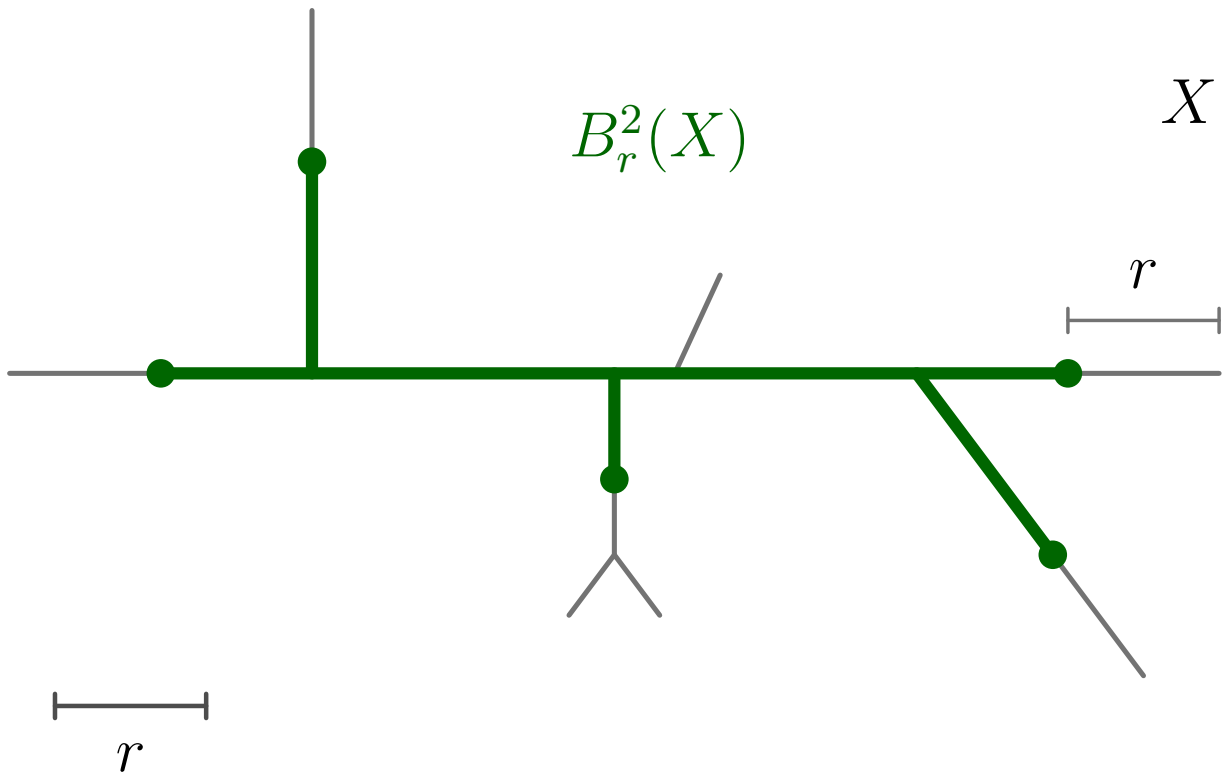
\captionof{figure}{The $r$-core $B_r^2(X)$ of
    \Cref{lem:two-persistent-core}, shown in green. It consists of points
    with at least two directions of height at least $r$; the short twig
    and the lower fork are removed.}
    \label{fig:two-persistent-core}
\end{minipage}
\par\medskip

\begin{proof}
A point \(v\) belongs to \(B_r^2(X)\) precisely when there are
\(a,b\in X\) with \(v\in[a,b]\) and
\(d_X(v,a),d_X(v,b)\geq r\). If \(v_n\to v\) are points of
\(B_r^2(X)\), choose such witnesses \(a_n,b_n\). By compactness, a
subsequence converges to \(a,b\), and passing to the limit in
\(d_X(a_n,b_n)=d_X(a_n,v_n)+d_X(v_n,b_n)\) and the two inequalities
shows that \(v\in B_r^2(X)\). Thus $B_r^2(X)$ is closed.

For distinct \(u,v\in B_r^2(X)\), choose a witness \(a\) at distance
at least \(r\) from \(u\) in a component not containing \(v\), and a
witness \(b\) at distance at least \(r\) from \(v\) in a component not
containing \(u\). Then \([a,b]\) contains \([u,v]\), and every point
of \([u,v]\) is at distance at least \(r\) from both \(a\) and \(b\).
This proves that \(B_r^2(X)\) is convex, and therefore a subtree. Since \(2r\leq\operatorname{diam}(X)\), the
midpoint of a diameter segment belongs to the locus, so it is nonempty.

Set \(C:=B_r^2(X)\). For \(x\notin C\),
let \(q\) be its projection onto the subtree \(C\). If
\(d_X(x,q)>r\), let \(y\in(q,x)\) satisfy \(d_X(x,y)=r\).
Since \(q\in C\), there is a witness \(z\) at distance at least
\(r\) from \(q\) in a component of \(X\setminus\{q\}\) not
containing \(x\). The segment \([x,z]\) contains \(y\), and
\(d_X(y,z)=d_X(y,q)+d_X(q,z)>r\). Thus \(y\in C\), contradicting
the choice of \(q\). This proves \(d_{\mathrm H}^X(X,C)\leq r\).

Finally, let \(S\) be a subtree with \(d_{\mathrm H}^X(X,S)\leq r\).
If \(v\in C\setminus S\), the connected set \(S\) lies in one
component of \(X\setminus\{v\}\). Choose a witness \(a\) in a
different component with \(d_X(a,v)\geq r\). Every segment from
\(a\) to \(S\) passes through \(v\), so
\(d_X(a,S)=d_X(a,v)+d_X(v,S)>r\), since \(S\) is closed.
This contradiction proves \(C\subseteq S\). 
Take \(S\) to be the convex hull of a finite \(r\)-net in \(X\).
Then \(S\) is a finite union of segments and \(d_{\mathrm H}^X(X,S)\leq r\),
so \(C\subseteq S\). Since \(C\) is closed and convex, its intersection
with each of these segments is empty or a closed segment, possibly a point.
Thus \(C\) is a finite union of segments.
\end{proof}

\begin{remark}[Comparison with rooted erasure]
\label{rem:k-directional-persistence}
The two-persistent core is an unrooted analogue of the leaf-length erasure
of \cite[Equation~(2.19) and Lemma~2.6]{EPW06}. Whereas \(R_r(X,\rho)\)
retains the root and points admitting a descendant at distance at least
\(r\), membership of \(v\) in \(B_r^2(X)\) requires two components of
\(X\setminus\{v\}\) of height at least \(r\), independently of any root.
Thus it detects nonbranching geometry:
\(B_r^2([0,L])=[r,L-r]\) for \(0<r\leq L/2\).
In contrast, \(B_r^3(X)\) is a finite set, providing the discrete metric
data used in the precompactness results below.
\end{remark}

\begin{remark}[Isometric copies of persistent cores]
\label{rem:isometric-persistent-cores}
Let \(X,Y\) be compact metric trees and let \(\delta>0\). We call
\(B_\delta^2(X)\) the \emph{\(\delta\)-core} of \(X\); by
\Cref{lem:two-persistent-core}, it is a subtree whenever it is nonempty.
If \(\dght(X,Y)<\delta\), then \(X\) contains an isometric copy of the
\(\delta\)-core of \(Y\), and \(Y\) contains an isometric copy of the
\(\delta\)-core of \(X\).

Indeed, \Cref{thm:common-subtree-formulas} gives a common-subtree matching
\((T_X,T_Y,\varphi)\) with
\[
d_{\mathrm H}^X(X,T_X)<\delta,
\qquad
d_{\mathrm H}^Y(Y,T_Y)<\delta.
\]
By \Cref{lem:two-persistent-core},
\(B_\delta^2(X)\subseteq T_X\) and \(B_\delta^2(Y)\subseteq T_Y\),
with the inclusions automatic when the corresponding core is empty.
Restricting \(\varphi\) and \(\varphi^{-1}\) to these cores gives the
claimed isometric embeddings.
\end{remark}

\begin{corollary}[Exact core-matching criterion]
\label{cor:exact-core-matching}
Let \(X,Y\) be compact metric trees and let
\begin{equation*}
0<r\leq\frac12\min\{\operatorname{diam}(X),\operatorname{diam}(Y)\}.
\end{equation*}
Then \(\dght(X,Y)\leq r\) if and only if there exist subtrees
\(S_X\subseteq X\), \(S_Y\subseteq Y\) and an isometry
\(\varphi:S_X\to S_Y\) such that
\begin{equation*}
B_r^2(X)\subseteq S_X,
\qquad
B_r^2(Y)\subseteq S_Y.
\end{equation*}
\end{corollary}

\begin{proof}
By \Cref{lem:two-persistent-core}, the two inclusions are equivalent to
\begin{equation*}
d_{\mathrm H}^X(X,S_X)\leq r,
\qquad
d_{\mathrm H}^Y(Y,S_Y)\leq r.
\end{equation*}
The conclusion follows from the common-subtree formula and attainment
of its minimum in \Cref{thm:common-subtree-formulas}.
\end{proof}

\begin{remark}[The special role of two directions]
\label{rem:two-direction-exactness}
The forward implication of \Cref{cor:exact-core-matching} remains valid
with \(B_r^2\) replaced by \(\Sigma_r^k\), for any \(k\geq2\), since
\(\Sigma_r^k\subseteq B_r^2\). The converse fails for every \(k\geq3\).
Let \(S_n(a)\) be the star with \(n\) arms of length \(a>0\).
For \(0<r<a\), the \(k\)-branch loci and skeletons of \(S_k(a)\) and
\(S_{k+1}(a)\) are their singleton centers. Matching these centers
satisfies the containment conditions, but \Cref{ex:equal-arm-stars} gives
\begin{equation*}
\dght\bigl(S_k(a),S_{k+1}(a)\bigr)=a>r.
\end{equation*}
Thus containing higher-order branch loci, even their convex hulls, does
not control the Hausdorff error.
\end{remark}

For two later arguments, we also need a uniform bound on the number of
directions that remain visible from a single point at a fixed scale.

\begin{lemma}[Finite deep valence]
\label{lem:deep-valence-finite}
For every compact metric tree \(X\) and every \(r>0\), the quantity
\begin{equation}
\label{eq:deep-valence}
\beta_r(X):=
\max_{v\in X}
\#\left\{
U\in\mathcal C_X(v):h_v(U)\geq r
\right\}
\end{equation}
is finite and depends only on the isometry class of \(X\). For every
integer \(k\geq2\),
\begin{equation*}
B_r^k(X)\neq\varnothing\quad\Longleftrightarrow\quad k\leq\beta_r(X).
\end{equation*}
\end{lemma}

\begin{proof}
Fix \(v\in X\), and from every component counted in
\Cref{eq:deep-valence} choose a point \(x_U\) satisfying
\(d_X(v,x_U)\geq r\). If \(U\neq V\), then the segment
\([x_U,x_V]\) passes through \(v\), and hence
\begin{equation*}
d_X(x_U,x_V)
=d_X(x_U,v)+d_X(v,x_V)\geq2r.
\end{equation*}
Thus the chosen points form a \(2r\)-separated subset of the compact space
\(X\). Compactness gives a uniform bound on their cardinality,
independent of \(v\), so the integer-valued counts have a finite
maximum. The equivalence follows from the component characterization
of \(B_r^k(X)\), and isometries preserve all these quantities.
\end{proof}

\begingroup
\color{black}
\begin{proposition}[Persistence under passage to a subtree]
\label{prop:persistence-under-subtrees}
Let $X$ be a compact metric tree, let $S\subseteq X$ be a subtree,
and let $k\geq2$ be an integer.
Every $v\in X$ with $\operatorname{pers}_X^k(v)>d_{\mathrm H}^X(X,S)$ belongs to
$S$. Moreover, every $v\in S$ satisfies
\begin{equation}
\label{eq:subtree-persistence-bounds}
\operatorname{pers}_X^k(v)-d_{\mathrm H}^X(X,S)
\leq \operatorname{pers}_S^k(v)
\leq \operatorname{pers}_X^k(v).
\end{equation}
Consequently, for every $r>0$ and every $\delta\geq d_{\mathrm H}^X(X,S)$,
\begin{equation}
\label{eq:subtree-persistence-inclusions}
B_{r+\delta}^k(X)\subseteq B_r^k(S)\subseteq B_r^k(X),
\qquad
\Sigma_{r+\delta}^k(X)\subseteq\Sigma_r^k(S)\subseteq\Sigma_r^k(X).
\end{equation}
\end{proposition}

\begin{proof}
Set $h:=d_{\mathrm H}^X(X,S)$.
We first record a simple observation. Let $v\in X$, let $U$ be a
component of $X\setminus\{v\}$, and suppose that $h_v(U)>q+h$ for some
$q\geq0$. Choose $x\in U$ with $d_X(v,x)>q+h$ and $s\in S$ with
$d_X(x,s)\leq h$. Then \Cref{prop:elementary-tree-facts}\ref{item:tree-components} implies $s\in U$. Thus $S\cap U$ contains a point whose distance from $v$ is greater than
$q$.

If $\operatorname{pers}_X^k(v)>h$, applying this observation with $q=0$
to $k$ distinct components of $X\setminus\{v\}$ shows that $S$ meets
all $k$. Since $k\geq2$ and $S$ is connected, it follows that $v\in S$.

Now let $v\in S$. For each component $U$ of $X\setminus\{v\}$, the
intersection $U\cap S$ is geodesically convex by
\Cref{prop:elementary-tree-facts}\ref{item:tree-convexity}, and hence
connected. Thus the nonempty intersections $U\cap S$ are precisely the
components of $S\setminus\{v\}$. In particular, distinct components of
$S\setminus\{v\}$ lie in distinct components of $X\setminus\{v\}$, and
their heights cannot increase upon passing from $X$ to $S$. Hence
$\operatorname{pers}_S^k(v)\leq\operatorname{pers}_X^k(v)$. If
$\operatorname{pers}_X^k(v)\leq h$, the other inequality in
\Cref{eq:subtree-persistence-bounds} is immediate. Otherwise, for every
$0\leq q<\operatorname{pers}_X^k(v)-h$, the observation provides points
of $S$ at distance greater than $q$ from $v$ in $k$ distinct
components of $X\setminus\{v\}$. They lie in $k$ distinct components
of $S\setminus\{v\}$, so $\operatorname{pers}_S^k(v)\geq q$. Letting
$q\uparrow\operatorname{pers}_X^k(v)-h$ proves the remaining inequality.

Finally, if $v\in B_{r+\delta}^k(X)$, then $v\in S$ and
\begin{equation*}
\operatorname{pers}_S^k(v)
\geq\operatorname{pers}_X^k(v)-h
\geq r.
\end{equation*}
This proves $B_{r+\delta}^k(X)\subseteq B_r^k(S)$; the inclusion
$B_r^k(S)\subseteq B_r^k(X)$ follows from
\Cref{eq:subtree-persistence-bounds}. Taking closed convex hulls gives
the corresponding inclusions for the persistent branching skeletons.
\end{proof}
\endgroup

\begin{lemma}[Shifted stability of persistent branch data]
\label{lem:persistent-branch-stability}
Let \((S,T,\phi)\) be a common-subtree matching between compact metric trees
\(X\) and \(Y\), and suppose its cost is at most \(\delta\).  Then, for
every \(r>0\) and every integer \(k\geq2\),
\begin{equation}
\label{eq:persistent-branch-interleaving}
\phi\bigl(B_{r+\delta}^k(X)\bigr)\subseteq B_r^k(Y),
\qquad
\phi^{-1}\bigl(B_{r+\delta}^k(Y)\bigr)\subseteq B_r^k(X).
\end{equation}
Therefore,
\begin{equation}
\label{eq:persistent-skeleton-interleaving}
\phi\bigl(\Sigma_{r+\delta}^k(X)\bigr)\subseteq\Sigma_r^k(Y),
\qquad
\phi^{-1}\bigl(\Sigma_{r+\delta}^k(Y)\bigr)\subseteq\Sigma_r^k(X).
\end{equation}
All four maps in these inclusions are isometric embeddings.
\end{lemma}

\begin{proof}
By \Cref{prop:persistence-under-subtrees} and the cost bound,
\begin{equation*}
B_{r+\delta}^k(X)\subseteq B_r^k(S),
\qquad
B_{r+\delta}^k(Y)\subseteq B_r^k(T).
\end{equation*}
The isometry $\phi:S\to T$ preserves $k$-persistence, while another
application of \Cref{prop:persistence-under-subtrees} gives
$B_r^k(T)\subseteq B_r^k(Y)$ and $B_r^k(S)\subseteq B_r^k(X)$. Hence
\begin{equation*}
\phi\bigl(B_{r+\delta}^k(X)\bigr)
\subseteq \phi\bigl(B_r^k(S)\bigr)
=B_r^k(T)
\subseteq B_r^k(Y),
\end{equation*}
and the other inclusion in \Cref{eq:persistent-branch-interleaving}
follows symmetrically.

An isometry between subtrees maps segments to segments.  It therefore maps
the convex hull of \(B_{r+\delta}^k(X)\) into the convex hull of \(B_r^k(Y)\),
and similarly in the other direction.  Continuity gives the corresponding
statements for the closed convex hulls, proving
\Cref{eq:persistent-skeleton-interleaving}.
\end{proof}

For metric spaces \(A\) and \(C\), write
\(A\preceq_{\mathrm{iso}}C\) if \(A\) is isometric to a subspace of \(C\).
In particular, the empty metric space as isometrically embeddable into every
metric space.

\begin{definition}[Persistent-branching pseudodistance]
\label{def:persistent-branching-distance}
For compact metric trees \(X\) and \(Y\) and every integer \(k\geq2\), define
\begin{equation}
\label{eq:persistent-branching-distance}
\begin{aligned}
d_{\mathrm{br}}^k(X,Y)
:=\inf\bigl\{\delta\geq0:\;&
B_{r+\delta}^k(X)\preceq_{\mathrm{iso}}B_r^k(Y)
\text{ and}\\
&
B_{r+\delta}^k(Y)\preceq_{\mathrm{iso}}B_r^k(X)
\text{ for every }r>0
\bigr\}.
\end{aligned}
\end{equation}
\end{definition}

\begin{proposition}[Persistent-branching lower bound]
\label{prop:persistent-branching-lower-bound}
For every integer \(k\geq2\), the function \(d_{\mathrm{br}}^k\) is a finite pseudometric on isometry classes
of compact metric trees.  For all compact metric trees \(X\) and \(Y\),
\begin{equation}
\label{eq:combined-arboreal-lower-bound}
\dght(X,Y)
\geq
\max\left\{
d_{\mathrm{GH}}(X,Y),d_{\mathrm{br}}^k(X,Y)
\right\}.
\end{equation}
The same \(d_{\mathrm{br}}^k\) term also lower-bounds the pointed arboreal
distance for every choice of roots.
\end{proposition}

\begin{proof}
Fix an integer \(k\geq2\).
The infimum in \Cref{eq:persistent-branching-distance} is finite: if
\(\delta\geq\max\{\operatorname{diam}(X),\operatorname{diam}(Y)\}\), then
\(B_{r+\delta}^k(X)\) and \(B_{r+\delta}^k(Y)\) are empty for every \(r>0\).
Symmetry and \(d_{\mathrm{br}}^k(X,X)=0\) are immediate.

Call a number \(\delta\) admissible for \(X,Y\) if it satisfies the
conditions inside the infimum.  If \(\delta\) is admissible, then every
larger number is admissible because the branch loci decrease as the scale
increases.  If \(\delta\) is admissible for \(X,Y\) and \(\eta\) is
admissible for \(Y,W\), then, for every \(r>0\), composition gives
\begin{equation*}
B_{r+\delta+\eta}^k(X)
\preceq_{\mathrm{iso}}B_{r+\eta}^k(Y)
\preceq_{\mathrm{iso}}B_r^k(W),
\end{equation*}
and likewise in the reverse direction.  Thus \(\delta+\eta\) is admissible
for \(X,W\).  Taking infima proves the triangle inequality.

Now set \(d:=\dght(X,Y)\) and choose an optimal common-subtree matching,
which exists by \Cref{thm:common-subtree-formulas}.  Its cost is \(d\), so
\Cref{lem:persistent-branch-stability} shows that \(d\) is admissible in
\Cref{eq:persistent-branching-distance}.  Hence
\(d_{\mathrm{br}}^k(X,Y)\leq\dght(X,Y)\).  The ordinary
Gromov--Hausdorff term in \Cref{eq:combined-arboreal-lower-bound} is bounded
by \(\dght\) by \Cref{prop:arboreal-basic-bounds}.  Finally,
\(\dght\leq\dghtp\) for every choice of roots, so the persistent-branching
lower bound also applies to \(\dghtp\).
\end{proof}

\begin{example}[A limitation of \(3\)-persistence]
\label{ex:branching-multiplicities}
The lower bound in \Cref{prop:persistent-branching-lower-bound} for
$k=3$ can be arbitrarily far from the arboreal distance. Fix $N>1$.
Let $T_1$ be obtained from $[0,1]$ by attaching four segments of length
$N$ at $0$ and two at $1$, and let $T_2$ be obtained by attaching three
segments of length $N$ at each endpoint. Then
\begin{equation}
\label{eq:branching-multiplicity-distances}
d_{\mathrm{br}}^3(T_1,T_2)=0,
\qquad
d_{\mathrm{GH}}(T_1,T_2)\leq\frac12,
\qquad
\dght(T_1,T_2)=N.
\end{equation}
\end{example}

\begin{proof}
For $0<r\leq N$, each locus $B_r^3(T_i)$ consists of the two endpoints
of the central segment, at distance one; for $r>N$, both loci are empty.
Thus $\delta=0$ is admissible in
\Cref{eq:persistent-branching-distance}, proving the first equality.

To prove $d_{\mathrm{GH}}(T_1,T_2)\leq1/2$, we identify the central segments, three arms at $0$, and two arms at $1$
isometrically. Send the remaining open arm of $T_1$ at $0$ to the
remaining open arm of $T_2$ at $1$, preserving distance from its
attachment point. This defines a surjection $f:T_1\to T_2$.
Distances change only when exactly one point lies in the moved open arm,
and then by at most one. The graph of $f$ is therefore a correspondence
of distortion at most one, so \Cref{eq:gh-correspondence-formula} implies $d_{\mathrm{GH}}(T_1,T_2)\leq1/2$.

Matching the central segments gives $\dght(T_1,T_2)\leq N$.
If $\dght(T_1,T_2)<\delta<N$, then
\Cref{rem:isometric-persistent-cores} places an isometric copy of
$B_\delta^2(T_1)$ in $T_2$. This core is the central segment with each
arm shortened to length $N-\delta>0$, so its vertex at $0$ has degree
five. No subtree of $T_2$ can have such a vertex, since every point of
$T_2$ has degree at most four. This proves the reverse inequality.
\end{proof}

\begin{remark}[What the lower bound retains]
\label{rem:persistent-branching-profile}
Fix an integer \(k\geq2\) and set \(d:=\dght(X,Y)\). Then
\Cref{lem:persistent-branch-stability} gives, for every \(r>0\),
\begin{equation*}
\#B_{r+d}^k(X)\leq\#B_r^k(Y),
\qquad
\#B_{r+d}^k(Y)\leq\#B_r^k(X).
\end{equation*}
Here \(\#\) denotes cardinality, which may be infinite when \(k=2\).
It also implies that
\begin{equation*}
\left|
\sup_{v\in X}\operatorname{pers}_X^k(v)
-
\sup_{w\in Y}\operatorname{pers}_Y^k(w)
\right|
\leq d.
\end{equation*}
These consequences are weaker than
\Cref{eq:persistent-branching-distance}: the latter retains all exact
distances among the points of \(B_r^k\) at each scale. For \(k=3\), this
distinction is essential for the family in \Cref{ex:saul-precompactness}:
for positive parameters, its two persistent branch points always have
\(3\)-persistence one while their mutual distance varies.
\end{remark}

\subsection{Comparison with the Gromov--Hausdorff Distance}

The general inequality
\begin{equation*}
d_{\mathrm{GH}}(X,Y)\leq\dght(X,Y)
\end{equation*}
from \Cref{prop:arboreal-basic-bounds} can be strict.  In fact, there is no
reverse modulus of continuity: trees may become arbitrarily close for
ordinary Gromov--Hausdorff distance while remaining a fixed positive
distance apart for \(\dght\). The isometric containment of persistent
cores from \Cref{rem:isometric-persistent-cores} makes this obstruction
visible directly.

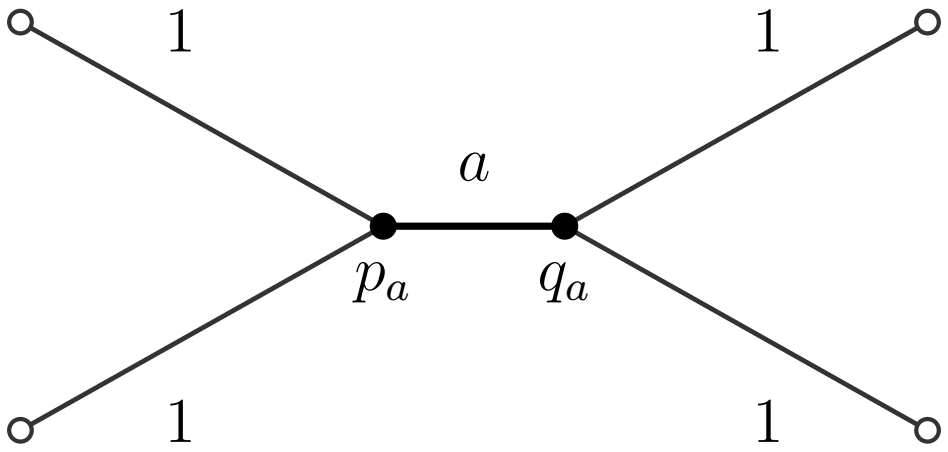
\begin{figure}[htbp]
    \centering
    \begin{tikzpicture}[
        x=1cm,
        y=1cm,
        line cap=round,
        line join=round,
        tree edge/.style={draw=black!80,line width=0.9pt},
        central edge/.style={draw=black,line width=1.35pt},
        branch vertex/.style={circle,fill=black,inner sep=1.8pt},
        leaf/.style={circle,draw=black!80,fill=white,line width=0.8pt,
                     inner sep=1.5pt}
    ]
        \coordinate (p) at (-0.6,0);
        \coordinate (q) at (0.6,0);
        \coordinate (lu) at (-3.0,1.35);
        \coordinate (ll) at (-3.0,-1.35);
        \coordinate (ru) at (3.0,1.35);
        \coordinate (rl) at (3.0,-1.35);

        \draw[tree edge] (p) -- node[pos=0.56,above=7pt] {$1$} (lu);
        \draw[tree edge] (p) -- node[pos=0.56,below=7pt] {$1$} (ll);
        \draw[central edge] (p) -- node[above=4pt] {$a$} (q);
        \draw[tree edge] (q) -- node[pos=0.56,above=7pt] {$1$} (ru);
        \draw[tree edge] (q) -- node[pos=0.56,below=7pt] {$1$} (rl);

        \node[branch vertex,label=below:{$p_a$}] at (p) {};
        \node[branch vertex,label=below:{$q_a$}] at (q) {};
        \node[leaf] at (lu) {};
        \node[leaf] at (ll) {};
        \node[leaf] at (ru) {};
        \node[leaf] at (rl) {};
    \end{tikzpicture}
    \caption{The tree \(T_a\): two unit pendant edges are attached at each
    endpoint of a segment of length \(a\). The drawing is not to scale.}
    \label{fig:ta-family}
\end{figure}

\begin{example}[Ordinary versus arboreal compactness]
\label{ex:saul-precompactness}
For \(0\leq a\leq 1/2\), let \(T_a\) be the finite metric tree obtained by joining
two vertices \(p_a\) and \(q_a\) by an edge of length \(a\) and attaching
two pendant edges of length one at each of these vertices, as illustrated
in \Cref{fig:ta-family}; when $a=0$, the vertices $p_a$ and $q_a$ are
identified.
Then the family
\begin{equation*}
\mathcal F:=\{T_a:0\leq a\leq 1/2\}
\end{equation*}
is compact for \(d_{\mathrm{GH}}\) but not even precompact for \(\dght\).
More precisely,
\begin{equation}
\label{eq:saul-ordinary-distance}
d_{\mathrm{GH}}(T_a,T_b)=\frac12|a-b|
\end{equation}
and
\begin{equation}
\label{eq:saul-separated-family}
\dght(T_a,T_b)=1
\qquad\text{whenever }a\neq b.
\end{equation}
\end{example}

\FloatBarrier

\begin{proof}
We first prove \Cref{eq:saul-ordinary-distance}. Assume without loss of
generality that $a\leq b$. Map $T_b$ onto $T_a$ by mapping corresponding
pendant edges isometrically and the central edge linearly onto the central
edge of $T_a$. The graph of this map is a correspondence of distortion at
most $b-a$, so \Cref{eq:gh-correspondence-formula} gives
$d_{\mathrm{GH}}(T_a,T_b)\leq\frac12|a-b|$. For the other inequality, note that
\begin{equation*}
d_{\mathrm{GH}}(T_a,T_b)\geq\frac{|\operatorname{diam}(T_a)-\operatorname{diam}(T_b)|}{2}
=\frac{|(2+a)-(2+b)|}{2}=\frac{|a-b|}{2}.
\end{equation*}
Therefore, \((\mathcal F,d_{\mathrm{GH}})\) is isometric to the compact
interval $[0,1/4]$.

We next prove the upper bound in
\Cref{eq:saul-separated-family}. Let $S_a\subseteq T_a,S_b\subseteq T_b$ be length $1$ segments containing $[p_a,q_a]$ and $[p_b,q_b]$ respectively.
Then,
\begin{equation*}
d_{\mathrm{H}}^{T_a}(S_a,T_a)
=
d_{\mathrm{H}}^{T_b}(S_b,T_b)=1.
\end{equation*}
Therefore, as $S_a$ and $S_b$ are isometric, the common subtree formula gives $\dght(T_a,T_b)\leq1$.

For the lower bound in \Cref{eq:saul-separated-family}, suppose that
\(\dght(T_a,T_b)<\delta<1\). By
\Cref{rem:isometric-persistent-cores}, each tree contains an isometric
copy of the other's \(\delta\)-core. The core \(B_\delta^2(T_a)\) consists
of the central segment together with the initial segment of length
\(1-\delta\) of each pendant edge. If \(a,b>0\), its two degree-three
vertices must map to the only two branch vertices of \(T_b\).
Preservation of their distance gives \(a=b\). If one parameter is zero,
the corresponding core has a degree-four vertex and cannot embed into
the other tree, whose vertices all have degree at most three.
Thus \(a\neq b\) rules out every such \(\delta\), proving
\(\dght(T_a,T_b)\geq1\). The family \(\mathcal F\) is therefore
\(1\)-separated for \(\dght\) and is not even precompact.
\end{proof}

Taking distinct parameters \(a_n\to a\) in
\Cref{eq:saul-ordinary-distance,eq:saul-separated-family} gives
\begin{equation*}
d_{\mathrm{GH}}(T_{a_n},T_a)\longrightarrow0,
\qquad
\dght(T_{a_n},T_a)=1.
\end{equation*}
Thus no function \(\omega\) with \(\omega(t)\to0\) as \(t\downarrow0\) can
satisfy
\begin{equation*}
\dght(X,Y)\leq\omega\bigl(d_{\mathrm{GH}}(X,Y)\bigr)
\end{equation*}
for all compact metric trees.  In particular, no universal reverse
Lipschitz constant exists.

The preceding family captures the strongest comparison failure.  The next
small calculation gives exact values for a single pair.

For positive numbers \(a,b,c\), let \(T(a,b,c)\) denote the tripod obtained
by joining intervals of lengths \(a,b,c\) at a common endpoint.  We call
that endpoint the junction and the other endpoints the leaves.
This avoids confusing the tripod junction with the metric center, which
need not coincide with it when the three arm lengths are unequal.

\begin{proposition}[A strict comparison]
\label{prop:tripod-gh-comparison}
Let \(I:=[-1,1]\) with its Euclidean metric and let \(T:=T(1,1,1)\).  Then
\begin{equation}
\label{eq:tripod-gh-comparison}
d_{\mathrm{GH}}(I,T)=\frac12,
\qquad
\dght(I,T)=1.
\end{equation}
\end{proposition}

\par\medskip
\noindent\begin{minipage}{\linewidth}
    \color{black}
    \centering
\begingroup
\color{black}
\begin{tikzpicture}[
    x=1cm,y=1cm,line cap=round,line join=round,
    common path/.style={draw=blue!65!black,line width=1.6pt},
    tree edge/.style={draw=black!80,line width=1pt},
    leaf/.style={circle,draw=black!80,fill=white,line width=.8pt,
                 inner sep=1.7pt},
    junction/.style={circle,fill=black,inner sep=1.8pt}
]
    \node at (-2.5,2.15) {$I:=[-1,1]$};
    \node at (2,2.15) {$T:=T(1,1,1)$};

    \draw[common path] (-4,0)--(-1,0);
    \node[above=6pt] at (-3.25,0) {$1$};
    \node[above=6pt] at (-1.75,0) {$1$};
    \draw[black!70,line width=.7pt] (-2.5,-.07)--(-2.5,.07);
    \node[leaf] at (-4,0) {};
    \node[leaf] at (-1,0) {};
    \node[below=7pt] at (-4,0) {$-1$};
    \node[below=7pt] at (-2.5,0) {$0$};
    \node[below=7pt] at (-1,0) {$1$};

    \draw[common path] (.5,0)--(3.5,0);
    \draw[tree edge] (2,0)--(2,1.5);
    \node[below=7pt] at (1.25,0) {$1$};
    \node[below=7pt] at (2.75,0) {$1$};
    \node[right=7pt] at (2,.9) {$1$};
    \node[junction] at (2,0) {};
    \node[leaf] at (.5,0) {};
    \node[leaf] at (3.5,0) {};
    \node[leaf] at (2,1.5) {};
\end{tikzpicture}
\endgroup
    \captionsetup{hypcap=false}
    
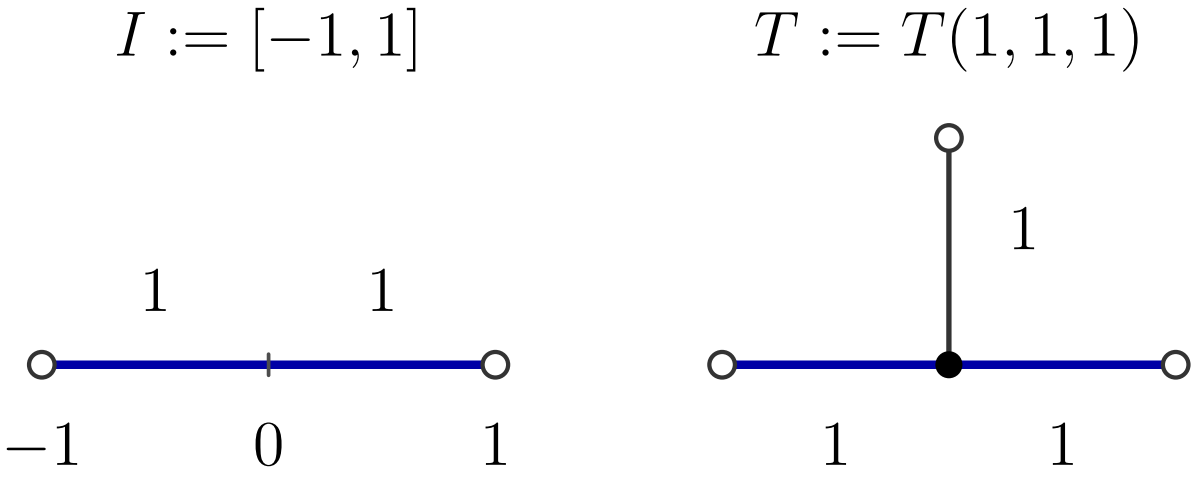
\captionof{figure}{The interval \(I:=[-1,1]\) and the unit tripod
    \(T:=T(1,1,1)\) of \Cref{prop:tripod-gh-comparison}, drawn to the same
    scale. The blue paths are isometric, and the remaining arm of \(T\)
    has length one.}
    \label{fig:interval-unit-tripod}
\end{minipage}
\par\medskip

\begin{proof}
We use the correspondence characterization
\Cref{eq:gh-correspondence-formula}.

Parameterize the three arms of \(T\) by \((i,t)\), where
\(i\in\{1,2,3\}\) and \(0\leq t\leq1\), with the three points \((i,0)\)
identified.  The relation
\begin{equation*}
R:=\{((1,t),-t):0\leq t\leq1\}\cup\{((2,t),t):0\leq t\leq1\}\cup\{((3,t),0):0\leq t\leq1\}
\end{equation*}
is a correspondence between \(T\) and \(I\) with distortion one.  Indeed,
distances within and between the first two arms are preserved, while every
remaining discrepancy is at most the distance of a point on the third arm
from the junction.  Hence \Cref{eq:gh-correspondence-formula} gives
\(d_{\mathrm{GH}}(I,T)\leq1/2\).

Conversely, let \(R'\) be any correspondence and choose \(y_i\in I\)
related to the \(i\)th leaf of \(T\).  If
\(\operatorname{dis}(R')<1\), then
\begin{equation*}
|y_i-y_j|>1
\qquad\text{for all distinct }i,j\in\{1,2,3\},
\end{equation*}
because distinct leaves of \(T\) are at distance two.  Three points of an
interval of length two cannot be pairwise more than one apart: after
ordering them, the two consecutive gaps would have sum greater than two.
Thus every correspondence has distortion at least one, and
\Cref{eq:gh-correspondence-formula} gives
\(d_{\mathrm{GH}}(I,T)\geq1/2\).  Together with the preceding upper bound,
this proves \(d_{\mathrm{GH}}(I,T)=1/2\).

For the arboreal upper bound, identify \(I\) with the diameter formed by two
arms of \(T\).  This common-subtree matching has cost one, so
\(\dght(I,T)\leq1\). For the reverse inequality, suppose that
\(\dght(I,T)<\delta<1\). By \Cref{rem:isometric-persistent-cores},
\(I\) must contain an isometric copy of \(B_\delta^2(T)\), which is the
tripod with three arms of length \(1-\delta>0\). This is impossible
in an interval, so \(\dght(I,T)\geq1\).
\end{proof}

\subsection{Geodesic Geometry}
\label{sec:Geodesic_Geometry}
Recall that $\mathfrak T$ denotes the set of isometry classes of compact metric
trees, and $\mathfrak T^*$ denotes the set of pointed-isometry classes of
compact rooted metric trees.

We first construct canonical geodesics from metric neighborhoods in an
optimal ambient tree. We then realize arbitrary geodesics simultaneously in
one ambient tree before turning to their wildness and nonuniqueness.

\begin{lemma}[Neighborhoods of subtrees]
\label{lem:closed-neighborhood-subtree}
Let $C$ be a compact metric tree, let $A\subseteq C$ be a subtree, and let
$r\geq0$. Then
\begin{equation*}
N_r^C(A):=\{z\in C:d_C(z,A)\leq r\}
\end{equation*}
is a compact subtree of $C$. 
\end{lemma}

\begin{proof}
The distance-to-$A$ function is continuous, so $N_r^C(A)$ is closed in
the compact space $C$, and therefore compact. Moreover, for all points
$x\in N_r^C(A)$, the arc between $\pi_A(x)$ and $x$ has length at most
$r$, and therefore is entirely contained in $N_r^C(A)$. As $A$ itself is
connected and all points of $N_r^C(A)$ can be connected to $A$ via a
segment inside $N_r^C(A)$, $N_r^C(A)$ is connected. Thus, by
\Cref{lem:elementary-tree-geometry}, $N_r^C(A)$ is a subtree of $C$.
\end{proof}

\begin{theorem}[Geodesics]
\label{thm:tree-space-geodesic}
The metric spaces $(\mathfrak T,\dght)$ and
$(\mathfrak T^*,\dghtp)$ are geodesic.
\end{theorem}

\begin{proof}
We prove the unpointed statement first. Let $X,Y\subseteq Z$ be an
intersecting optimal realization supplied by
\Cref{prop:intersecting-optimal-realization}, and write
\begin{equation*}
D:=\dght(X,Y)=d_{\mathrm H}^Z(X,Y).
\end{equation*}
There is nothing to prove when $D=0$. Since $X\cap Y$ is nonempty, the
union $C:=X\cup Y$ is a compact subtree of $Z$. For a subtree
$A\subseteq C$ and $r\geq0$, write
\begin{equation*}
N_r(A):=\{z\in C:d_C(z,A)\leq r\}.
\end{equation*}
For $0\leq t\leq1$, set
\begin{equation}
\label{eq:hausdorff-tree-geodesic}
K_t:=N_{tD}(X)\cap N_{(1-t)D}(Y).
\end{equation}
By \Cref{lem:closed-neighborhood-subtree}, both neighborhoods in this
intersection are compact subtrees of $C$.
Moreover, $X\cap Y\subseteq K_t$, so $K_t$ is nonempty.
It is the intersection of two compact subtrees and is therefore itself a
compact subtree of $C$. The Hausdorff bound defining $D$ gives $K_0=X$ and
$K_1=Y$.

We claim that, for $0\leq s<t\leq1$,
\begin{equation}
\label{eq:hausdorff-tree-geodesic-upper}
d_{\mathrm H}^C(K_s,K_t)\leq(t-s)D.
\end{equation}
Let $p\in K_s$. If $d_C(p,Y)\leq(1-t)D$, then $p\in K_t$. Otherwise,
move from $p$ toward $\pi_Y(p)$ by the distance
\begin{equation*}
d_C(p,Y)-(1-t)D\leq(t-s)D
\end{equation*}
and call the resulting point $q$. Then $d_C(q,Y)=(1-t)D$ and
\begin{equation*}
d_C(q,X)
\leq d_C(p,X)+d_C(p,q)
\leq sD+(t-s)D=tD,
\end{equation*}
so $q\in K_t$. This proves one directed Hausdorff bound. Moving a point of
$K_t$ toward $X$ in the symmetric way proves the other, and hence
\Cref{eq:hausdorff-tree-geodesic-upper}.

The ambient estimate implies
\begin{equation*}
\dght(K_s,K_t)\leq(t-s)D.
\end{equation*}
On the other hand, the triangle inequality and the corresponding bounds
from $X$ to $K_s$ and from $K_t$ to $Y$ give
\begin{align*}
D
&\leq \dght(X,K_s)+\dght(K_s,K_t)+\dght(K_t,Y)\\
&\leq sD+\dght(K_s,K_t)+(1-t)D.
\end{align*}
Therefore $\dght(K_s,K_t)=(t-s)D$, proving that $t\mapsto K_t$ is a
constant-speed geodesic.

For rooted trees, take an optimal pointed realization. The two embedded
roots are the same point $z_0\in X\cap Y$, and $z_0$ belongs to every
$K_t$. Rooting $K_t$ at $z_0$ and repeating the same estimates with
$\dghtp$ proves the pointed statement.
\end{proof}

The preceding theorem constructs one particular geodesic from an optimal
common-subtree matching. We now show that the ambient interpretation applies
to every geodesic, whether or not it arises from that construction.

\begin{definition}[Hausdorff-realizable geodesic]
\label{def:hausdorff-realizable-geodesic}
Let $\gamma:[0,1]\to\mathfrak T$ be a constant-speed geodesic of length
$D$. We say that $\gamma$ is \emph{Hausdorff-realizable in a compact metric
tree} if there are a compact metric tree $Z$ and compact subtrees
$X_t\subseteq Z$, with $X_t$ representing $\gamma(t)$, such that
\begin{equation}
\label{eq:hausdorff-realizable-geodesic}
d_{\mathrm H}^Z(X_s,X_t)=D|s-t|
\qquad
\text{for all }s,t\in[0,1].
\end{equation}
The rooted definition additionally requires a point $z_0\in Z$ that
represents the root of every $X_t$.
\end{definition}

This terminology follows the ordinary Gromov--Hausdorff setting of
\cite[Theorem~1]{MemoliWan23}, where every Gromov--Hausdorff geodesic is
shown to be Hausdorff-realizable in some compact metric space. The point
here is that for the arboreal distance the realizing space can itself be
chosen to be a compact metric tree.

\begin{lemma}[Finite simultaneous realization]
\label{lem:finite-simultaneous-realization}
Let $T_0,\ldots,T_n$ be compact metric trees. There are a compact metric
tree $Z$ and compact subtrees $X_i\subseteq Z$, with $X_i\cong T_i$, such
that
\begin{equation}
\label{eq:finite-simultaneous-realization}
d_{\mathrm H}^Z(X_{i-1},X_i)
=\dght(T_{i-1},T_i)
\qquad
\text{for all }1\leq i\leq n.
\end{equation}
Moreover, $Z$ may be taken to be $\bigcup_{i=0}^nX_i$, and consecutive
subtrees may be taken to intersect. The analogous pointed statement holds
with all roots represented by one point of $Z$.
\end{lemma}

\begin{proof}
Start with $Z_0:=X_0\cong T_0$. Suppose that
$X_0,\ldots,X_{i-1}$ have already been placed in the compact metric tree
$Z_{i-1}=\bigcup_{j=0}^{i-1}X_j$. By
\Cref{cor:optimal-common-subtrees-exist}, choose an optimal common-subtree
matching between $X_{i-1}$ and $T_i$. Glue $T_i$ to $Z_{i-1}$ along the
two matched cores using \Cref{prop:tree-gluing}, and denote its image by
$X_i$.

The gluing retains the metric on $Z_{i-1}$ and on $T_i$. Its cross-distance
formula agrees, on $X_{i-1}\times X_i$, with the two-tree gluing determined
by the chosen matching. Hence the common-subtree formula
\Cref{eq:common-subtree-to-ambient} gives
\Cref{eq:finite-simultaneous-realization}. The matched core is
nonempty, so $X_{i-1}\cap X_i$ is nonempty. After finitely many steps,
$Z:=\bigcup_{i=0}^nX_i$ is a compact metric tree.

For rooted trees, choose optimal rooted matchings. Their cores contain the
roots, so every gluing identifies the new root with the root already in the
ambient tree.
\end{proof}

\begin{theorem}[Ambient realization]
\label{thm:ambient-realization-every-geodesic}
Every geodesic in $(\mathfrak T,\dght)$ is Hausdorff-realizable in a compact
metric tree. Every geodesic in $(\mathfrak T^*,\dghtp)$ has an analogous
rooted Hausdorff realization.

In the unpointed case, the realization may be chosen so that
\begin{equation}
\label{eq:common-point-all-geodesic-slices}
\bigcap_{t\in[0,1]}X_t\neq\varnothing.
\end{equation}
In the rooted case, the common intersection contains the common root.
\end{theorem}

\begin{proof}
Let $\gamma:[0,1]\to\mathfrak T$ be a constant-speed geodesic, choose a
representative $T_t$ of $\gamma(t)$ for every $t$, and set
\begin{equation*}
D:=\dght(T_0,T_1).
\end{equation*}
Thus
\begin{equation}
\label{eq:prescribed-geodesic-distance}
\dght(T_s,T_t)=D|s-t|.
\end{equation}
If $D=0$, the path is constant and the conclusion is immediate, so assume
$D>0$.

For $N\geq1$, let
\begin{equation*}
I_N:=\left\{\frac{k}{N!}:0\leq k\leq N!\right\}.
\end{equation*}
Apply \Cref{lem:finite-simultaneous-realization} to
$(T_t)_{t\in I_N}$ in increasing order. We obtain a compact metric tree
$Z_N=\bigcup_{t\in I_N}X_t^N$ with $X_t^N\cong T_t$ and
\begin{equation*}
d_{\mathrm H}^{Z_N}
\left(X_{k/N!}^N,X_{(k+1)/N!}^N\right)
=\frac{D}{N!}.
\end{equation*}
The triangle inequality for Hausdorff distance gives, for all $s,t\in I_N$,
\begin{equation*}
d_{\mathrm H}^{Z_N}(X_s^N,X_t^N)\leq D|s-t|.
\end{equation*}
The reverse inequality follows from
\Cref{eq:prescribed-geodesic-distance}, because $Z_N$ is an admissible
ambient metric tree. Consequently,
\begin{equation}
\label{eq:grid-slices-exact}
d_{\mathrm H}^{Z_N}(X_s^N,X_t^N)=D|s-t|
\qquad\text{for all }s,t\in I_N.
\end{equation}

We next record the uniform compactness estimate needed for the limiting
argument. Given $\varepsilon>0$, choose $N_0$ so that
$D/N_0!<\varepsilon/3$. For each $q\in I_{N_0}$, choose a finite
$\varepsilon/3$-net $A_q$ in $T_q$. Since
$I_{N_0}\subseteq I_N$ whenever $N\geq N_0$, corresponding copies of these
nets lie in $X_q^N$. If $z\in Z_N$, then $z\in X_t^N$ for some $t\in I_N$.
Choose $q\in I_{N_0}$ with $|t-q|\leq1/N_0!$. By
\Cref{eq:grid-slices-exact}, $z$ lies within $\varepsilon/3$ of
$X_q^N$, and hence within $2\varepsilon/3$ of the copied net $A_q$.
Therefore the spaces $Z_N$ have, for every $\varepsilon>0$, finite
$\varepsilon$-nets whose cardinalities are bounded independently of $N$.
They also have uniformly bounded diameter, since every point of $Z_N$ lies
within $D$ of $X_0^N$ and hence
\begin{equation}
\label{eq:ambient-grid-diameter}
\operatorname{diam}(Z_N)
\leq\operatorname{diam}(T_0)+2D.
\end{equation}

Choose compatible basepoints in the copies $X_0^N$ and take a nonprincipal
pointed ultralimit $Z_\omega$ of the $Z_N$. It is complete by
\cite[Proposition~10.63]{DK}, geodesic by \cite[Lemma~10.51]{DK}, and
satisfies the four-point condition by passage to the ultralimit. Thus it is
a complete metric tree. The uniform covering estimate above passes to the
ultralimit: after padding each finite net to the same cardinality, the
ultralimits of its labeled points form an $\varepsilon$-net in $Z_\omega$.
Hence $Z_\omega$ is totally bounded and therefore compact.

For each rational $t\in[0,1]$, one has $t\in I_N$ for every sufficiently
large $N$. Let $X_t\subseteq Z_\omega$ be the ultralimit of the corresponding
subtrees $X_t^N$. Since every $X_t^N$ is isometric to the fixed compact tree
$T_t$, the constant-ultralimit identification
\cite[Exercise~10.44]{DK} and functoriality
\cite[Lemma~10.48]{DK} show that $X_t\cong T_t$. Given rational $s,t$,
\Cref{eq:grid-slices-exact} gives
\begin{equation*}
d_{\mathrm H}^{Z_\omega}(X_s,X_t)\leq D|s-t|.
\end{equation*}
The opposite inequality again follows from
\Cref{eq:prescribed-geodesic-distance}. Therefore equality holds.

For an arbitrary $t\in[0,1]$, choose rational numbers $q_j\to t$. The
compact subsets $X_{q_j}$ form a Hausdorff-Cauchy sequence in the compact
space $Z_\omega$, and hence have a nonempty compact Hausdorff limit $X_t$.
The limit is independent of the rational sequence because
\begin{equation*}
d_{\mathrm H}^{Z_\omega}(X_q,X_{q'})
=D|q-q'|
\end{equation*}
for rational $q,q'$. It is connected: otherwise two disjoint relatively
open-and-closed pieces of $X_t$ would have positive separation, and all
sufficiently close $X_{q_j}$ would meet two disjoint neighborhoods without
meeting their complement, contradicting their connectedness. Thus $X_t$ is
a compact subtree by \Cref{lem:elementary-tree-geometry}. Moreover,
\begin{equation*}
\dght(T_t,X_t)
\leq \dght(T_t,T_{q_j})
+d_{\mathrm H}^{Z_\omega}(X_{q_j},X_t)
\longrightarrow0,
\end{equation*}
so $X_t\cong T_t$. Approximation by rational times now yields
\begin{equation*}
d_{\mathrm H}^{Z_\omega}(X_s,X_t)=D|s-t|
\end{equation*}
for all $s,t\in[0,1]$.

It remains to prove that $\bigcap_{t\in[0,1]}X_t\neq\varnothing$. First note that for all $s,t$,
\begin{equation*}
d_{\mathrm H}^{Z_\omega}(X_s,X_t)=\dght(X_s,X_t)=D|s-t|,
\end{equation*}
so by \Cref{prop:intersecting-optimal-realization} we have
$X_s\cap X_t\neq\varnothing$.
By \Cref{prop:subtree-facts}\ref{item:subtree-helly}, every finite subfamily of
$(X_t)_{t\in[0,1]}$ has nonempty intersection. Thus these closed subsets of
the compact tree $Z_\omega$ have the finite-intersection property.
Compactness of $Z_\omega$ proves
\Cref{eq:common-point-all-geodesic-slices}.

For a rooted geodesic, use the rooted form of
\Cref{lem:finite-simultaneous-realization}, taking the common grid root as
the basepoint of each $Z_N$. Its ultralimit $z_0$ belongs to every rational
slice $X_t$. The Hausdorff limits defining the irrational slices also contain
$z_0$. Moreover, the constant-ultralimit identifications are rooted, and all
ambient upper bounds and final zero-distance arguments above apply to
$\dghtp$. This gives the asserted rooted Hausdorff realization.
\end{proof}

The common-subtree construction from \Cref{thm:tree-space-geodesic} describes distinguished geodesics
but does not classify all geodesics. 
We now turn to nonuniqueness.

\begin{theorem}[Geodesic wildness]
\label{thm:geodesic-wildness}
Let $\gamma:[0,1]\to(\mathfrak T,\dght)$ be any geodesic of positive
length. There are uncountably many pairwise distinct geodesics with the same
endpoints as $\gamma$. More precisely, every Hausdorff realization of
$\gamma$ with a common point can be modified by branches that appear and
then disappear. The same conclusions hold in
$(\mathfrak T^*,\dghtp)$.
\end{theorem}

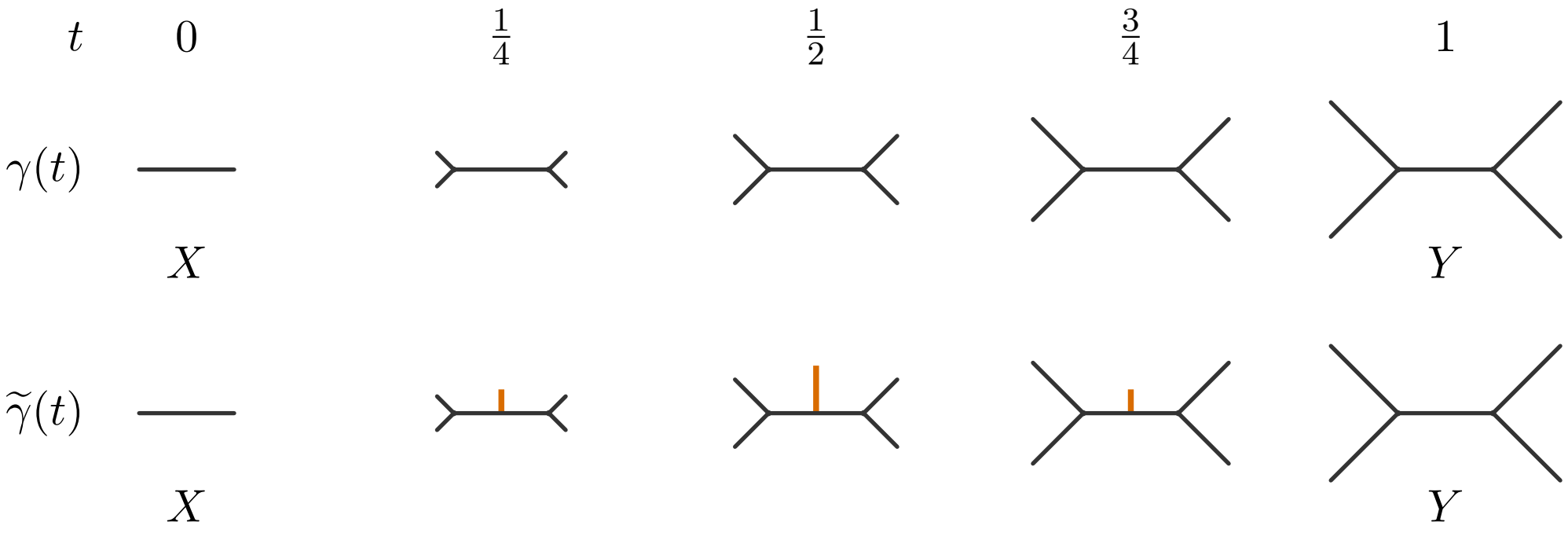
\begin{figure}[htbp]
    \centering
\begingroup
\color{black}
\begin{tikzpicture}[
    x=1cm,y=1cm,line cap=round,line join=round,
    core/.style={draw=black!80,line width=1pt},
    branch/.style={draw=black!80,line width=1pt},
    temporary/.style={draw=orange!85!black,line width=1.4pt,line cap=butt},
    font=\small
]
    \foreach \i/\t/\time in {0/0/0,1/.25/\frac14,2/.5/\frac12,3/.75/\frac34,4/1/1} {
        \node at ({2.65*\i},1.12) {$\time$};
        \foreach \row in {0,1} {
            \begin{scope}[shift={({2.65*\i},{-2.05*\row})}]
                \ifdim\t pt>0pt
                    \foreach \side in {-1,1} {
                        \foreach \up in {-1,1} {
                            \draw[branch] ({\side*.4},0)--
                                ({\side*(.4+.8*\t/sqrt(2))},{\up*.8*\t/sqrt(2)});
                        }
                        \fill[black!80] ({\side*.4},0) circle (.025);
                    }
                \fi
                \ifnum\row=1
                    \pgfmathsetmacro{\height}{.8*min(\t,1-\t)}
                    \ifdim\height pt>0pt
                        \draw[temporary] (0,0)--(0,\height);
                    \fi
                \fi
                \draw[core] (-.4,0)--(.4,0);
            \end{scope}
        }
    }
    \node[anchor=east] at (-.72,1.12) {$t$};
    \node[anchor=east] at (-.72,0) {$\gamma(t)$};
    \node[anchor=east] at (-.72,-2.05) {$\widetilde\gamma(t)$};
    \foreach \y in {0,-2.05} {
        \node at (0,{\y-.78}) {$X$};
        \node at (10.6,{\y-.78}) {$Y$};
    }
\end{tikzpicture}
\endgroup
    \caption{Two geodesics with the same endpoints, illustrating
    \Cref{thm:geodesic-wildness}. The central segment has length one.
    In the top row, four branches of length $t$ grow from its endpoints.
    In the bottom row, an additional orange branch of length
    $\min\{t,1-t\}$ appears and disappears at the midpoint of the central
    segment. Varying the temporary
    branch's length to $c\min\{t,1-t\}$, $0<c\leq1$, gives uncountably
    many distinct geodesics.}
    \label{fig:geodesic-wildness}
\end{figure}

\begin{proof}
Write $D>0$ for the length of $\gamma$. Let $(X_t)_{t\in[0,1]}$ be any
Hausdorff realization of $\gamma$ in a metric tree $Z$, with a common
point $p\in\cap_{t\in[0,1]}X_t$. Such a realization exists by
\Cref{thm:ambient-realization-every-geodesic}. Consider a new tree $Z'$ obtained by attaching to $Z$ a copy of the interval $[0,D]$, with $0$ identified to the point $p\in Z$.

For any $D$-Lipschitz function $f:[0,1]\to[0,D]$ with $f(0)=f(1)=0$, we claim that the family of trees
\begin{equation*}
Y_t:=X_t\cup[0,f(t)]\subseteq Z'
\end{equation*}
forms a $\dght$-geodesic with speed $D$. Indeed, \Cref{prop:hausdorff-wedge} implies that, for all $t,s\in[0,1]$,
\begin{equation}
\label{re94rewds}
\dght(Y_t,Y_s)
\leq 
d_{\mathrm{H}}^{Z'}(Y_t,Y_s)
\leq
\max(d_{\mathrm{H}}^{Z}(X_t,X_s),d_{\mathrm{H}}^{[0,D]}([0,f(t)],[0,f(s)]))\leq D|s-t|.
\end{equation}
On the other hand, $Y_0=X_0$ and $Y_1=X_1$, so $\dght(Y_0,Y_1)=D$. The triangle inequality then
forces equality in \eqref{re94rewds} for every $s,t\in[0,1]$; that is,
\[
\dght(Y_t,Y_s)=D|t-s|.
\]
Consequently, $(Y_t)_{t\in[0,1]}$ is a constant-speed geodesic from $Y_0$
to $Y_1$ with speed $D$.

Distinct $D$-Lipschitz functions $f:[0,1]\to[0,D]$ with $f(0)=f(1)=0$
give distinct geodesics. Indeed, for any compact metric tree $X$, any
$p\in X$, and $0\leq s<t$, attaching segments of lengths $s$ and $t$
at $p$ gives nested trees $T_s\subsetneq T_t$. The trees $T_s$ and $T_t$ are nonisometric, since no compact metric space is isometric to a proper subspace of itself (see \cite[Theorem~1.6.14]{BBI}). In particular, the functions
$f_c(t):=cD\min\{t,1-t\}$, $0<c\leq1$, give uncountably many
pairwise distinct geodesics.

In the rooted case take $p$ to be the common root and retain it as the root
of every tree $Y_t$. The same argument, with $\dghtp$ in place of $\dght$, proves the pointed
statement.
\end{proof}

Geodesicity does not make $\mathfrak T$ itself a metric tree: geodesics
need not be unique.

\begin{corollary}[Nonunique geodesics]
\label{prop:tree-space-nonunique-geodesics}
The geodesic metric space $(\mathfrak T,\dght)$ is not a metric tree.
\end{corollary}

\begin{proof}
By \Cref{thm:tree-space-geodesic,thm:geodesic-wildness}, distinct points
of $(\mathfrak T,\dght)$ are joined by distinct geodesics, contrary to
uniqueness of arcs in a metric tree.
\end{proof}

\subsection{Completeness and Nowhere Local Compactness}

The successive-gluing mechanism used above for finite families also places a
rapidly Cauchy sequence in one compact ambient metric tree. We use that
realization first to prove completeness and then combine deep valence with
wedged stars to rule out compact neighborhoods at every tree.

\begin{theorem}[Completeness and nowhere local compactness]
\label{prop:tree-space-completeness-local-compactness}
The spaces $(\mathfrak T,\dght)$ and $(\mathfrak T^*,\dghtp)$ are complete
and nowhere locally compact.
\end{theorem}

\begin{example}[An equilateral family of stars]
\label{ex:equal-arm-stars}
The failure of local compactness at the one-point tree already appears in
the following family of stars.
Let $P$ be the one-point tree and, for $a>0$ and $n\geq3$, let $S_n(a)$ be
the star with $n$ arms, each of length $a$. The diameter lower bound from
\Cref{prop:arboreal-basic-bounds} and the center matching give
\begin{equation}
\label{eq:star-distance-to-point}
\dght(P,S_n(a))=a.
\end{equation}
If $m\neq n$, matching the centers gives
$\dght(S_m(a),S_n(a))\leq a$. For the lower bound, assume $m<n$
and suppose that $\dght(S_m(a),S_n(a))<\delta<a$.
By \Cref{rem:isometric-persistent-cores}, $S_m(a)$ must contain an
isometric copy of $B_\delta^2(S_n(a))=S_n(a-\delta)$. Its center
has degree $n>m$, which is impossible in $S_m(a)$. Thus
\begin{equation}
\label{eq:pairwise-star-distance}
\dght(S_m(a),S_n(a))=a
\qquad\text{for all distinct }m,n\geq3.
\end{equation}
Rooting every star at its center gives the same two formulas for $\dghtp$.
Thus every neighborhood of the one-point tree contains an infinite
equilateral family, and consequently has noncompact closure.
\end{example}

\begin{proof}[Proof of \Cref{prop:tree-space-completeness-local-compactness}]
\emph{Completeness.}
Let $(X_n)$ be a $\dght$-Cauchy sequence. Passing to a subsequence and
relabeling, we may assume that
\begin{equation}
\label{eq:rapid-arboreal-cauchy}
d_n:=\dght(X_n,X_{n+1})<2^{-n}
\qquad\text{for all }n\geq1.
\end{equation}
For every $n$, choose an optimal common-subtree matching
$(A_n,B_n,\phi_n)$ between $X_n$ and $X_{n+1}$, as supplied by
\Cref{cor:optimal-common-subtrees-exist}.

We repeat the inductive construction from the proof of
\Cref{lem:finite-simultaneous-realization}. Start with $Z_1:=X_1$. Having
constructed a compact metric tree
\begin{equation*}
Z_n=\bigcup_{k=1}^n X_k,
\end{equation*}
glue $Z_n$ and $X_{n+1}$ along the copy of $A_n$ in $X_n\subseteq Z_n$ and
the copy $B_n\subseteq X_{n+1}$, using $\phi_n$ for the identification.
By \Cref{prop:tree-gluing}, the transition map
\begin{equation*}
\eta_n:Z_n\longrightarrow Z_{n+1}
\end{equation*}
and the map from $X_{n+1}$ into $Z_{n+1}$ are isometric embeddings. We
identify $Z_n$ with its image under $\eta_n$. The cross-distance formula in
the gluing, restricted to $X_n\times X_{n+1}$, is the one associated with
the chosen common-subtree matching. Hence
\Cref{eq:common-subtree-to-ambient} gives
\begin{equation}
\label{eq:successive-cauchy-hausdorff}
d_{\mathrm H}^{Z_{n+1}}(X_n,X_{n+1})=d_n<2^{-n}.
\end{equation}
This defines explicit compatible isometric embeddings
\begin{equation*}
j_n:X_n\longrightarrow
U:=\bigcup_{n\geq1}Z_n
=\bigcup_{n\geq1}j_n(X_n).
\end{equation*}
We suppress the maps $j_n$ from the notation below, and consider $X_n$ as subspaces of $U$.

The coherent metric makes $U$ a metric tree, as both connectedness and the four-point condition are preserved under infinite nested unions. 
Moreover, for $m>n$,
\begin{equation}
\label{eq:cauchy-tail-hausdorff}
d_{\mathrm H}^{U}(X_n,X_m)
\leq\sum_{k=n}^{m-1}d_k
<\sum_{k=n}^{\infty}2^{-k}
=2^{1-n}.
\end{equation}

The space $U$ is totally bounded. To see this, fix $\varepsilon>0$ and
choose $N$ so that $2^{1-N}<\varepsilon/2$. A finite
$\varepsilon/2$-net for the compact tree $Z_N$ is an $\varepsilon$-net for
all of $U$: every point added after stage $N$ lies in some $X_m$ and, by
\Cref{eq:cauchy-tail-hausdorff}, is within $\varepsilon/2$ of
$X_N\subseteq Z_N$. Thus the completion $Z$ of $U$ is compact. Moreover, $Z$ is a metric tree, as it inherits both connectedness and the four-point condition from its dense subspace $U$. 

For $N\geq1$, define the compact tail closure
\begin{equation*}
K_N:=\overline{\bigcup_{n\geq N}X_n}^{\,Z}.
\end{equation*}
The sets $K_N$ are nonempty, compact, and nested, so
\begin{equation*}
X_\infty:=\bigcap_{N\geq1}K_N
\end{equation*}
is nonempty and compact.
\Cref{eq:cauchy-tail-hausdorff} gives
\begin{equation}
\label{eq:tail-closure-bound}
d_{\mathrm H}^Z(X_N,K_N)\leq2^{1-N}.
\end{equation}
Also,
\begin{equation}
\label{eq:nested-tail-convergence}
d_{\mathrm H}^Z(K_N,X_\infty)\longrightarrow0.
\end{equation}
Indeed, otherwise there would be $\varepsilon>0$, indices $N_i\to\infty$,
and points $z_i\in K_{N_i}$ with
$d_Z(z_i,X_\infty)\geq\varepsilon$. A convergent subsequence of $(z_i)$ has
a limit $z\in Z$. For each fixed $N$, eventually
$K_{N_i}\subseteq K_N$, so $z\in K_N$. Thus $z\in X_\infty$, a
contradiction. Combining
\Cref{eq:tail-closure-bound,eq:nested-tail-convergence} yields
\begin{equation}
\label{eq:cauchy-limit-hausdorff}
d_{\mathrm H}^Z(X_N,X_\infty)\longrightarrow0.
\end{equation}

The limit $X_\infty$ is connected. Otherwise it would
be the union of two nonempty compact sets at positive distance. For all
large $N$, Hausdorff convergence would force the connected tree $X_N$ to
meet disjoint neighborhoods of both sets while remaining in their union, a
contradiction. By \Cref{lem:elementary-tree-geometry}, $X_\infty$ is
therefore a compact subtree of $Z$. Finally,
\begin{equation*}
\dght(X_N,X_\infty)
\leq d_{\mathrm H}^Z(X_N,X_\infty)
\longrightarrow0.
\end{equation*}

For a $\dghtp$-Cauchy sequence, choose optimal rooted common-subtree
matchings in the same construction. Every transition identifies the new
root with the root already present, producing a common point $z_0\in U$.
Since $z_0\in X_n$ for every $n$, it also belongs to $X_\infty$. All the
preceding Hausdorff estimates therefore take place in one rooted ambient
tree and prove pointed completeness.

\medskip
\noindent\emph{Nowhere local compactness.}
See \Cref{rem:alternative-nowhere-local-compactness} for an alternative proof. Fix $T\in\mathfrak T$, a point $p\in T$, and $a>0$. For $n\geq3$, let
$T_n(a)$ be the wedge at $p$ of $T$ and an $n$-armed star whose arms all
have length $a$. Matching the copy of $T$ in $T_n(a)$ with $T$ itself gives
\begin{equation}
\label{eq:wedge-star-near-tree}
\dght\bigl(T,T_n(a)\bigr)\leq a.
\end{equation}
Choose integers $3\leq n_1<n_2<\cdots$ recursively so that
\begin{equation}
\label{eq:deep-valence-subsequence-choice}
n_{j+1}>
\max_{1\leq i\leq j}\beta_{a/2}\bigl(T_{n_i}(a)\bigr).
\end{equation}
This is possible by \Cref{lem:deep-valence-finite}.

We claim that
\begin{equation}
\label{eq:nowhere-local-separated-family}
\dght\bigl(T_{n_i}(a),T_{n_j}(a)\bigr)\geq\frac a2
\qquad\text{for all distinct }i,j.
\end{equation}
Suppose instead that $i<j$ and the distance is less than $a/2$.
By \Cref{rem:isometric-persistent-cores}, $T_{n_i}(a)$ contains an
isometric copy of the $a/2$-core of $T_{n_j}(a)$. This core contains
the initial segment of length $a/2$ of each of the $n_j$ new arms.
Their images give $n_j$ distinct directions of height at least $a/2$
at the image of $p$. Consequently,
\begin{equation*}
\beta_{a/2}\bigl(T_{n_i}(a)\bigr)\geq n_j,
\end{equation*}
contradicting \Cref{eq:deep-valence-subsequence-choice}. This proves
\Cref{eq:nowhere-local-separated-family}.

Given any neighborhood of $T$, choose $R>0$ such that it contains the open
$R$-ball about $T$, and then choose $0<a<R$. By
\Cref{eq:wedge-star-near-tree}, all the trees $T_{n_j}(a)$ lie in that
neighborhood, while \Cref{eq:nowhere-local-separated-family} shows that
they have no convergent subsequence. Thus $T$ has no relatively compact
neighborhood.

For a rooted tree $(T,p)$, attach every new star at the root and retain $p$
as root. The rooted common-subtree matching gives
$\dghtp((T,p),(T_n(a),p))\leq a$, while
\begin{equation*}
\dghtp\bigl((T_{n_i}(a),p),(T_{n_j}(a),p)\bigr)
\geq\dght\bigl(T_{n_i}(a),T_{n_j}(a)\bigr)
\geq\frac a2.
\end{equation*}
Hence $\mathfrak T^*$ is nowhere locally compact as well.
\end{proof}

\begin{remark}[Alternative proof of nowhere local compactness]
\label{rem:alternative-nowhere-local-compactness}
Fix $T\in\mathfrak T$, a point $p\in T$ and $a>0$. We will prove that the closed ball $B\subseteq\mathfrak T$ of radius $2a$ centered at $T$ is not compact. For $n\geq3$, let
$T_n(a)$ be the wedge at $p$ of $T$ and an $n$-armed star whose arms all
have length $a$. Then $\dght(T,T_n(a))\leq a$ by \Cref{thm:common-subtree-formulas}, as $T$ is a common subtree of both $T$ and $T_n$. Suppose for the sake of contradiction that there is a sequence $(k_n)\to\infty$ such that $(T_{k_n})$ converges to some tree $T_\infty\in\mathfrak T$. 

As $T_\infty$ is compact, there must be an $a/2$-net of $T_\infty$, with some finite number $N$ of points. Therefore, for big enough $n$, the tree $T_{k_n}$ must have an $a$-net with at most $N$ points. But that is impossible if $k_n>N$, because by construction the tree $T_{k_n}$ has $k_n$ points at pairwise distance $2a$ (and so each of the disjoint $a$-neighborhoods of these $k_n$ points must contain a different element of the $a$-net).  As the sequence $(T_n)_{n\in\mathbb{N}}$ is in $B$ and has no convergent subsequence, we conclude that $B$ is not compact.
\end{remark}

\subsection{Characterization of Arboreal Precompactness}
\label{subsec:arboreal-precompactness-characterization}

We characterize precompact families of trees by combining
ordinary Gromov--Hausdorff precompactness with finiteness of the isometry
types of persistent branch data at every positive scale. We first prove
the unrooted criterion, then derive the rooted criterion by attaching
three arms at the root.

\subsubsection{Unrooted Trees}
\label{subsubsec:unrooted-arboreal-precompactness}

In this section, we prove that ordinary Gromov--Hausdorff precompactness, together with
finiteness of the persistent branch data, is both necessary and
sufficient for arboreal precompactness of a family of trees with respect to $\dght$.

\begin{proposition}[Necessary branching control]
\label{prop:necessary-branching-control}
If a family \(\mathcal F\) of compact metric trees is precompact with
respect to \(\dght\), then, for every \(r>0\), only finitely many isometry
types of the finite metric spaces
\begin{equation*}
\bigl(B_r^3(X),d_X|_{B_r^3(X)}\bigr),
\qquad X\in\mathcal F,
\end{equation*}
occur.
\end{proposition}

\begin{proof}
Choose \(0<\delta<r\) and a finite open \(\delta\)-net
\(\{Y_1,\ldots,Y_N\}\) for \(\mathcal F\).  For each \(X\in\mathcal F\),
choose \(j\) with \(\dght(X,Y_j)<\delta\) and a common-subtree matching of
cost less than \(\delta\).  By
\Cref{lem:persistent-branch-stability}, this matching embeds \(B_r^3(X)\)
isometrically into the finite metric space \(B_{r-\delta}^3(Y_j)\).
Each of
the sets \(B_{r-\delta}^3(Y_j)\) has only finitely many subsets, so only
finitely many isometry types of \(B_r^3(X)\) can occur.
\end{proof}

We record the following facts used in the sufficiency argument.

\begin{lemma}[Finite spans are determined by their marked points]
\label{lem:finite-tree-spans}
Let \(A\subseteq X\) and \(A'\subseteq X'\) be finite nonempty subsets of
metric trees. Every isometry \(f:A\to A'\) extends uniquely to an isometry
\begin{equation*}
\overline f:
\overline{\operatorname{conv}}_X(A)
\longrightarrow
\overline{\operatorname{conv}}_{X'}(A').
\end{equation*}
\end{lemma}

\begin{proof}
Fix \(a_0\in A\). Since \(A\) is finite, its convex hull is the finite union
\begin{equation*}
\overline{\operatorname{conv}}_X(A)
=\bigcup_{a\in A}[a_0,a].
\end{equation*}
For \(a,b\in A\), the rooted segments \([a_0,a]\) and \([a_0,b]\) have a
common initial segment of length
\begin{equation}
\label{eq:finite-span-overlap}
\frac12\bigl(d_X(a_0,a)+d_X(a_0,b)-d_X(a,b)\bigr).
\end{equation}
Indeed, their last common point is the median \(m(a_0,a,b)\), and the
displayed identity follows by writing the three distances through that
median. Thus the marked metric on \(A\) determines the hull by gluing the
intervals \([0,d_X(a_0,a)]\) along the initial subintervals prescribed by
\Cref{eq:finite-span-overlap}.

The isometry \(f\) preserves all the lengths and overlap parameters in this
description. Sending a point at distance \(t\) from \(a_0\) on
\([a_0,a]\) to the point at distance \(t\) from \(f(a_0)\) on
\([f(a_0),f(a)]\) is therefore well defined on overlaps and produces an
isometry of the two hulls. Any extension of \(f\) must act this way on each
segment \([a_0,a]\), which proves uniqueness.
\end{proof}

We recall the classical GH precompactness criterion; see
\cite[Section~7.4, in particular Theorem~7.4.15]{BBI}.

\begin{theorem}[Gromov's precompactness criterion]
\label{thm:gh-precompactness-criterion}
A family \(\mathcal F\) of nonempty compact metric spaces is precompact
for \(d_{\mathrm{GH}}\) if and only if both of the following hold.
\begin{enumerate}[label=\textup{(\roman*)}]
\item There is \(D<\infty\) such that \(\operatorname{diam}(X)\leq D\)
for every \(X\in\mathcal F\).
\item For every \(\eta>0\), there is \(N(\eta)\in\mathbb N\) such that
every \(X\in\mathcal F\) admits an open \(\eta\)-net with at most
\(N(\eta)\) points.
\end{enumerate}
\end{theorem}

\begin{lemma}[Uniform deep valence]
\label{lem:uniform-deep-valence}
Let \(\mathcal F\) be a family of compact metric trees that is precompact
for \(d_{\mathrm{GH}}\). There is \(D<\infty\) such that
\begin{equation*}
\operatorname{diam}(T)\leq D
\qquad\text{for all }T\in\mathcal F,
\end{equation*}
and, for every \(r>0\), there is an integer \(M_r\) such that
\begin{equation}
\label{Eq:UBConnComp}
\beta_r(T)\leq M_r
\qquad\text{for all }T\in\mathcal F.
\end{equation}
\end{lemma}

\begin{proof}
\Cref{thm:gh-precompactness-criterion} gives the uniform diameter bound and,
for every \(\eta>0\), a number \(N(\eta)\) such that every
\(T\in\mathcal F\) has an open \(\eta\)-net with at most \(N(\eta)\)
points. Fix \(r>0\), \(T\in\mathcal F\),
and \(v\in T\). From every component of \(T\setminus\{v\}\) of height
at least \(r\), choose a point at distance at least \(r\) from
\(v\). Points chosen from distinct components are at least \(2r\) apart.
Assigning them to points of an open \(r/2\)-net is injective, and hence
the number of components is at most \(N(r/2)\). Therefore, \Cref{Eq:UBConnComp} is satisfied with $M_r:=N(r/2)$.
\end{proof}

The next lemma gives a \(\dght\)-approximation of a compact tree using its persistent branching skeleton and finitely many attached segments.

\begin{lemma}[Skeleton-and-stem approximation]
\label{lem:skeleton-and-stem-approximation}
Let \(T\) be a compact metric tree and let \(r>0\).
\begin{enumerate}[label=\textup{(\roman*)}]
\item If \(\Sigma_r^3(T)\neq\varnothing\), there are a finite index set
\(\mathcal I_r(T)\), points
\begin{equation*}
a_U\in B_r^3(T),
\qquad
x_U\in T
\qquad\text{for all }U\in\mathcal I_r(T),
\end{equation*}
and a compact subtree
\begin{equation}
\label{eq:skeleton-and-stem-model}
A_r(T)
:=
\Sigma_r^3(T)\cup
\bigcup_{U\in\mathcal I_r(T)}[a_U,x_U]
\end{equation}
such that
\begin{equation}
\label{eq:skeleton-and-stem-error}
d_{\mathrm H}^{T}\bigl(T,A_r(T)\bigr)\leq r.
\end{equation}
Each segment \([a_U,x_U]\) has length greater than \(r\), meets
\(\Sigma_r^3(T)\) only at \(a_U\), and, for each \(a\in B_r^3(T)\), at most
\(\beta_r(T)\) of these segments are attached at \(a\).

\item If \(\Sigma_r^3(T)=\varnothing\), every diameter segment \(J\subseteq T\)
satisfies
\begin{equation}
\label{eq:empty-skeleton-diameter-approximation}
d_{\mathrm H}^{T}(T,J)\leq r.
\end{equation}
\end{enumerate}
\end{lemma}

\par\medskip
\noindent\begin{minipage}{\linewidth}
    \color{black}
    \centering
\begingroup
\color{black}
\begin{tikzpicture}[
    x=1cm,y=1cm,line cap=round,line join=round,
    discarded/.style={draw=black!50,line width=.95pt},
    stem/.style={draw=blue!65!black,line width=1.8pt},
    skeleton/.style={draw=green!40!black,line width=2.5pt},
    persistent/.style={circle,fill=green!40!black,inner sep=2.2pt}
]
    \draw[stem] (-2,0)--(-4,1.2);
    \draw[stem] (-2,0)--(-3.4,-1.6);
    \draw[stem] (2,0)--(4,1);
    \draw[stem] (2,0)--(3.8,-1.5);
    \draw[stem] (0,1.8)--(-.9,3.2);
    \draw[stem] (0,1.8)--(1.1,3.5);

    \draw[discarded] (-3,.6)--(-3,1.2);
    \draw[discarded] (-2.7,-.8)--(-3.3,-.85);
    \draw[discarded] (3,.5)--(3,1.15);
    \draw[discarded] (2.9,-.75)--(3.45,-.7);
    \draw[discarded] (-.45,2.5)--(-1,2.55);
    \draw[discarded] (.55,2.65)--(.2,3);
    \draw[discarded] (-.8,0)--(-.9,-.65);
    \draw[discarded] (0,.9)--(.6,1);

    \draw[skeleton] (-2,0)--(2,0);
    \draw[skeleton] (0,0)--(0,1.8);
    \foreach \p in {(-2,0),(0,0),(2,0),(0,1.8)}
        \node[persistent] at \p {};
    \node[below right=2pt] at (-2,0) {$a_U$};
    \node[circle,fill=blue!65!black,inner sep=1.7pt,
          label=above left:{$x_U$}] at (-4,1.2) {};
    \node[text=blue!65!black,below=5pt] at (-3.25,.75) {$[a_U,x_U]$};
    \node[text=green!40!black] at (1.3,1.65) {$\Sigma_r^3(T)$};
    \node at (3.7,2.55) {$T$};

    \draw[black!65,line width=.8pt] (-3.7,-2.2)--(-2.7,-2.2);
    \draw[black!65,line width=.8pt] (-3.7,-2.12)--(-3.7,-2.28);
    \draw[black!65,line width=.8pt] (-2.7,-2.12)--(-2.7,-2.28);
    \node[below=3pt] at (-3.2,-2.2) {$r$};
    \node at (.8,-2.35) {$d_{\mathrm H}^{T}(T,A_r(T))\leq r$};
\end{tikzpicture}
\endgroup
    \captionsetup{hypcap=false}
    
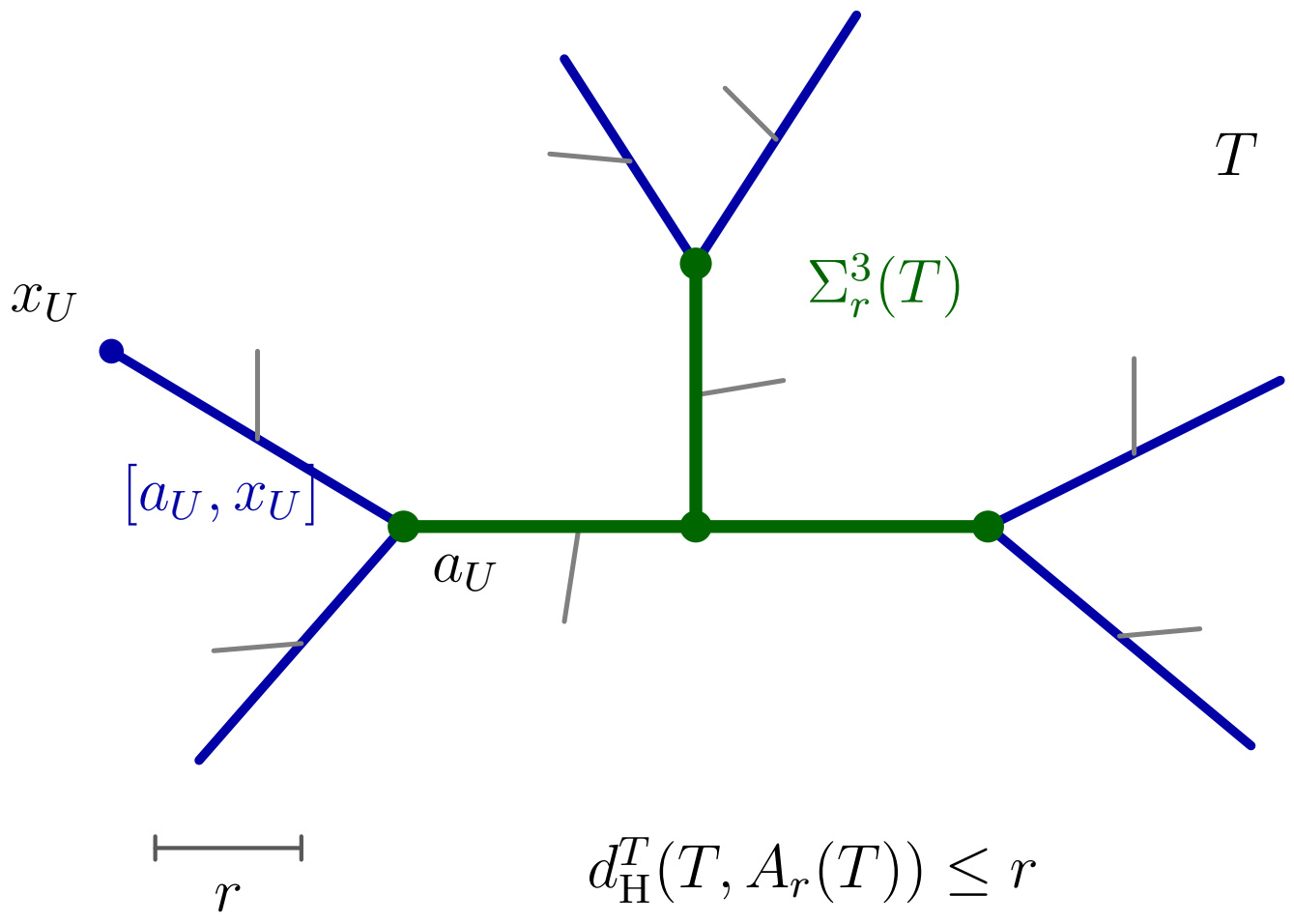
\captionof{figure}{The nonempty-skeleton case of
    \Cref{lem:skeleton-and-stem-approximation}: the green skeleton and
    blue stems form $A_r(T)$. Green dots mark $B_r^3(T)$;
    every point on the omitted gray twigs lies within distance $r$ of $A_r(T)$.}
    \label{fig:skeleton-and-stem-approximation}
\end{minipage}
\par\medskip

\begin{proof}
Suppose first that \(H:=\Sigma_r^3(T)\) is nonempty. For every connected
component \(U\) of \(T\setminus H\),
\Cref{lem:subtree-projection-gates} supplies a unique gate
\begin{equation*}
a_U\in\overline U\cap H.
\end{equation*}
Since a component is closed relative to \(T\setminus H\),
\Cref{eq:component-unique-gate} also gives
\(\overline U=U\cup\{a_U\}\).
Choose \(x_U\in\overline U\) maximizing distance from \(a_U\). We first
show that
\begin{equation}
\label{eq:component-stem-approximation}
d_{\mathrm H}^{T}\bigl(\overline U,[a_U,x_U]\bigr)\leq r.
\end{equation}

Suppose instead that \(x\in\overline U\) has distance greater than \(r\)
from \([a_U,x_U]\), and let \(q\) be its projection onto that segment.
We will show that \(q\in U\) and \(q\in B_r^3(T)\subseteq H\), a
contradiction. Since \(x\neq a_U\) and \(x_U\) maximizes distance from
\(a_U\), both \(x,x_U\) belong to \(U\). The gate property puts \(q\)
on both \([x,a_U]\) and \([x,x_U]\), so convexity gives
\(q\in[x,x_U]\subseteq U\); in particular, \(q\neq a_U\).
By maximality of \(x_U\), \(d_T(a_U,x_U)\geq d_T(a_U,x)\).
Subtracting \(d_T(a_U,q)\) from both sides gives
\begin{equation*}
d_T(q,x_U)\geq d_T(q,x)>r.
\end{equation*}

It remains to find a third deep direction from \(q\). Choose
\(b\in B_r^3(T)\). If \(b=a_U\), choose a component of height at least \(r\) of
\(T\setminus\{a_U\}\) different from the one containing \(U\). If
\(b\neq a_U\), choose a component of height at least \(r\) of
\(T\setminus\{b\}\) that does not contain \(a_U\). Such a component exists
because \(b\in B_r^3(T)\). In either case choose a point \(y\) in that
component with \(d_T(b,y)\geq r\). The segment from \(q\) to \(y\)
passes through \(a_U\) and \(b\), and \(q\neq a_U\), so
\begin{equation*}
d_T(q,y)>r.
\end{equation*}
The points \(x,x_U,y\) lie in three distinct components of
\(T\setminus\{q\}\) and are all more than \(r\) from \(q\). Hence
\(q\in B_r^3(T)\subseteq H\), contradicting \(q\in U\). This proves
\Cref{eq:component-stem-approximation}.

Let \(\mathcal I_r(T)\) consist of those components \(U\) for which
\begin{equation*}
d_T(a_U,x_U)>r.
\end{equation*}
We claim that \(a_U\in B_r^3(T)\) for every such \(U\). Every endpoint of the
finite tree \(H=\overline{\operatorname{conv}}(B_r^3(T))\) belongs to
\(B_r^3(T)\): otherwise a terminal segment could be removed while retaining
the convex hull of \(B_r^3(T)\). Thus the claim is immediate when \(a_U\) is
an endpoint of \(H\).
Otherwise there are \(b_1,b_2\in B_r^3(T)\) such that
\(a_U\in(b_1,b_2)\). For \(i=1,2\), choose a component of height at least \(r\) of
\(T\setminus\{b_i\}\) not containing \(a_U\), and choose \(y_i\) in that
component with \(d_T(b_i,y_i)\geq r\). Also choose \(z\in U\) with
\(d_T(a_U,z)>r\). The points \(y_1,y_2,z\) lie in three distinct
components of \(T\setminus\{a_U\}\), and each is more than \(r\) from
\(a_U\). Thus \(a_U\in B_r^3(T)\), as claimed.

Note that $\mathcal I_r(T)$ is finite: indeed, the points $x_U$, with $U\in \mathcal I_r(T)$, are pairwise at distance at least $2r$, so as $T$ is compact there can only be finitely many of them.
Consequently, \(A_r(T)\) in
\Cref{eq:skeleton-and-stem-model} is a finite union of compact subtrees with
each added segment meeting \(H\), and hence is a compact subtree.

We conclude the proof of part
\textup{(i)} by proving \Cref{eq:skeleton-and-stem-error}.
Let \(x\in T\setminus H\), and let \(U\) be its component of
\(T\setminus H\). If \(U\notin\mathcal I_r(T)\), then
\(d_T(x,H)\leq r\). If \(U\in\mathcal I_r(T)\), then
\Cref{eq:component-stem-approximation} puts \(x\) within \(r\) of
\([a_U,x_U]\). 

For part \textup{(ii)}, let \(J:=[p_0,p_1]\) be a diameter segment and let
\(x\in T\). Write \(q:=\pi_J(x)\). If \(d_T(x,q)>r\), maximality of the
diameter forces
\begin{equation*}
d_T(q,p_0)>r,
\qquad
d_T(q,p_1)>r;
\end{equation*}
otherwise the distance from \(x\) to the opposite endpoint would exceed
\(d_T(p_0,p_1)=\operatorname{diam}(T)\). The points \(x,p_0,p_1\) would
then lie in three distinct components of \(T\setminus\{q\}\), all at
distance greater than \(r\) from \(q\). This would put \(q\) in \(B_r^3(T)\),
contrary to \(\Sigma_r^3(T)=\varnothing\). Therefore every point of \(T\) is
within \(r\) of \(J\), proving
\Cref{eq:empty-skeleton-diameter-approximation}.
\end{proof}

\begin{theorem}[Arboreal precompactness criterion]
\label{thm:arboreal-precompactness-criterion}
For a family \(\mathcal F\) of compact metric trees, the following are
equivalent.
\begin{enumerate}[label=\textup{(\roman*)}]
\item The family \(\mathcal F\) is precompact with respect to \(\dght\).
\item The family \(\mathcal F\) is precompact with respect to
\(d_{\mathrm{GH}}\), and, for every \(r>0\), only finitely many isometry
types of the finite metric spaces
\begin{equation*}
\bigl(B_r^3(T),d_T|_{B_r^3(T)}\bigr),
\qquad T\in\mathcal F,
\end{equation*}
occur.
\end{enumerate}
\end{theorem}

\begin{remark}
In \Cref{ex:saul-precompactness}, fix
\(0<r<1\). For every \(0<a\leq 1/2\), the locus \(B_r^3(T_a)\) consists
of the two branch points at distance \(a\). Varying \(a\) thus gives
infinitely many isometry types of two-point spaces, violating
condition~\textup{(ii)}.
\end{remark}

\begin{proof}[Proof of \Cref{thm:arboreal-precompactness-criterion}]
Suppose first that \textup{(i)} holds. Since
\(d_{\mathrm{GH}}\leq\dght\) by
\Cref{prop:arboreal-basic-bounds}, the family is precompact for
\(d_{\mathrm{GH}}\). The required finiteness of the persistent branch
loci is exactly \Cref{prop:necessary-branching-control}. Thus
\textup{(ii)} holds.
Conversely, assume \textup{(ii)}. By \Cref{prop:tree-space-completeness-local-compactness}, it suffices to show that $\mathcal F$ is totally bounded, since its closure will then be complete and totally bounded, hence compact.

The rest of the proof is devoted to, for fixed $\varepsilon>0$, constructing a finite $\varepsilon$-net for $\mathcal{F}$. Put
\(\rho:=\varepsilon/4\). By \Cref{lem:uniform-deep-valence}, there are
constants \(D<\infty\) and \(M\in\mathbb N\) such that
\begin{equation}
\label{eq:uniform-precompactness-bounds}
\operatorname{diam}(T)\leq D,
\qquad
\beta_\rho(T)\leq M
\qquad\text{for all }T\in\mathcal F.
\end{equation}
Only finitely many isometry types of \(B_\rho^3(T)\) occur. We may therefore
partition \(\mathcal F\) into finitely many subfamilies and work on one for
which \(B_\rho^3(T)\) has a fixed isometry type \(B\).

First suppose that \(B=\varnothing\). For each \(T\) choose a diameter
segment \(J_T\). By
\Cref{lem:skeleton-and-stem-approximation},
\begin{equation*}
d_{\mathrm H}^{T}(T,J_T)\leq\rho.
\end{equation*}
Shorten \(J_T\), from one endpoint, to a segment \(J'_T\) whose length is
\begin{equation*}
\rho\left\lfloor\frac{\operatorname{diam}(T)}{\rho}\right\rfloor.
\end{equation*}
Then
\begin{equation*}
d_{\mathrm H}^{T}(T,J'_T)<2\rho.
\end{equation*}
By \Cref{eq:uniform-precompactness-bounds}, $J'$ can only have finitely many possible lengths, and
hence only finitely many isometry types of \(J'_T\), occur. So $\mathcal{F}$ has a finite $\varepsilon$-net in this case.

Now suppose that \(B\neq\varnothing\). By
\Cref{lem:finite-tree-spans}, the marked skeleton
\begin{equation*}
\bigl(\Sigma_\rho^3(T),B_\rho^3(T)\bigr)
\end{equation*}
has a fixed isometry type. Choose the approximation \(A_\rho(T)\) from
\Cref{lem:skeleton-and-stem-approximation}. At each point of
\(B_\rho^3(T)\), at most \(M\) stems occur, and every stem has length at most
\(D\). Shorten each stem of length \(\ell\) to length
\begin{equation*}
\rho\left\lfloor\frac{\ell}{\rho}\right\rfloor.
\end{equation*}
Because \(\ell>\rho\), the shortened stems are nondegenerate, and less than
\(\rho\) has been removed. Let \(Q_\rho(T)\) be the resulting subtree.
Then
\begin{equation*}
d_{\mathrm H}^{T}\bigl(A_\rho(T),Q_\rho(T)\bigr)<\rho
\end{equation*}
and hence
\begin{equation}
\label{eq:quantized-tree-approximation}
\dght\bigl(T,Q_\rho(T)\bigr)
\leq
d_{\mathrm H}^{T}\bigl(T,Q_\rho(T)\bigr)
<2\rho.
\end{equation}
The isometry type of \(Q_\rho(T)\) is determined by the fixed marked
skeleton and, at each of its finitely many marked points, a multiset of at
most \(M\) lengths drawn from the finite set
\begin{equation*}
\left\{\rho,2\rho,\ldots,
\rho\left\lfloor\frac{D}{\rho}\right\rfloor\right\}.
\end{equation*}
Consequently, only finitely many isometry types of \(Q_\rho(T)\) occur. So $\mathcal{F}$ has a finite $\varepsilon$-net in this case, which concludes the proof that $\mathcal{F}$ is totally bounded.
\end{proof}

\subsubsection{Rooted Trees}
\label{subsubsec:rooted-arboreal-precompactness}

For a compact rooted metric tree \((X,x_0)\) and \(r>0\), define its
\emph{rooted \(r\)-persistent branch locus} by
\begin{equation}
\label{eq:rooted-persistent-branch-locus}
\widehat B_r(X,x_0):=\{x_0\}\cup
\left\{v\in X\setminus\{x_0\}:
\#\{U\in\mathcal C_X(v):x_0\notin U,\ h_v(U)\geq r\}\geq2\right\}.
\end{equation}

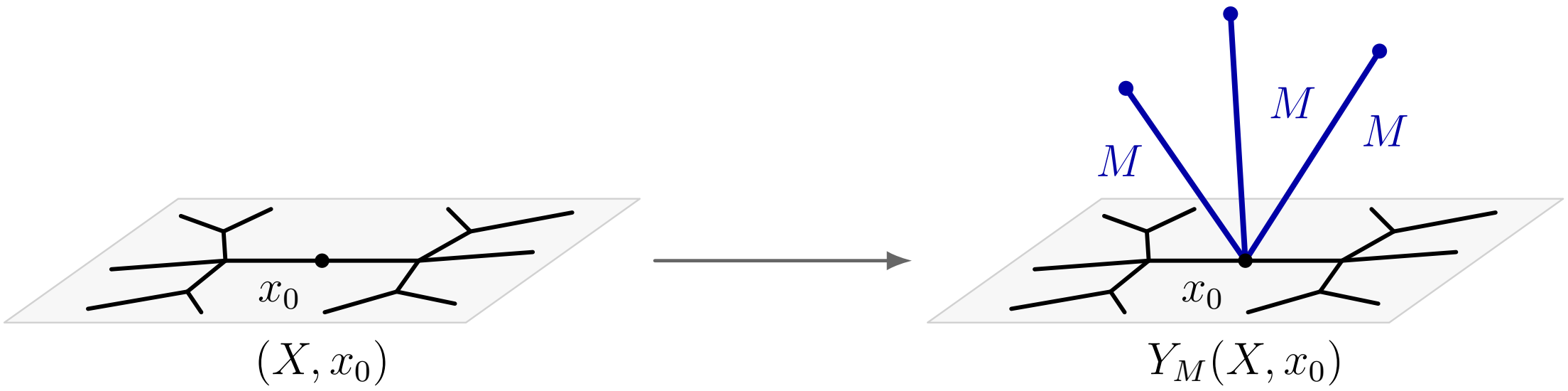
\begin{figure}[htbp]
    \centering
\begingroup
\color{black}
\begin{tikzpicture}[
    x={(1cm,0cm)},y={(.45cm,.32cm)},z={(0cm,1cm)},
    line cap=round,line join=round,
    original tree/.style={draw=black,line width=1.1pt},
    added arm/.style={draw=blue!65!black,line width=1.5pt},
    root point/.style={circle,fill=black,inner sep=1.35pt},
    arm endpoint/.style={circle,fill=blue!65!black,inner sep=1.4pt}
]
    \def\attachmentflattree{\filldraw[fill=black!3,draw=black!18,line width=.45pt]
            (-2.15,-1.8,0)--(2.15,-1.8,0)--(2.15,1.8,0)
            --(-2.15,1.8,0)--cycle;
        \draw[original tree] (-1.85,-.25,0)--(-.9,0,0)
            --(.9,0,0)--(1.85,.25,0);
        \draw[original tree] (-.9,0,0)--(-1.3,.85,0)--(-1.9,1.3,0);
        \draw[original tree] (-1.3,.85,0)--(-1.15,1.5,0);
        \draw[original tree] (-.9,0,0)--(-.85,-.9,0)--(-1.55,-1.4,0);
        \draw[original tree] (-.85,-.9,0)--(-.45,-1.5,0);
        \draw[original tree] (.9,0,0)--(1,.85,0)--(.5,1.5,0);
        \draw[original tree] (1,.85,0)--(1.7,1.4,0);
        \draw[original tree] (.9,0,0)--(1.1,-.9,0)--(.7,-1.5,0);
        \draw[original tree] (1.1,-.9,0)--(1.8,-1.25,0);
    }
    \def\attachmentflatroot{\node[root point,label=below left:{$x_0$}] at (0,0,0) {};
    }

    \begin{scope}[xshift=-4.3cm]
        \attachmentflattree
        \attachmentflatroot
        \node at (0,0,-.95) {$(X,x_0)$};
    \end{scope}

    \draw[black!60,line width=.9pt,-{Latex[length=2.4mm]}]
        (-1.2,0,0)--(1.2,0,0);

    \begin{scope}[xshift=4.3cm]
        \attachmentflattree
        \coordinate (raised rear) at (-.625,1.08253175,1.95);
        \coordinate (raised left) at (-.625,-1.08253175,1.95);
        \coordinate (raised right) at (1.25,0,1.95);
        \draw[added arm] (0,0,0)--(raised rear)
            node[pos=.64,right=4pt,text=blue!65!black] {$M$};
        \draw[added arm] (0,0,0)--(raised left)
            node[pos=.58,left=4pt,text=blue!65!black] {$M$};
        \draw[added arm] (0,0,0)--(raised right)
            node[pos=.62,right=4pt,text=blue!65!black] {$M$};
        \foreach \p in {raised rear,raised left,raised right}
            \node[arm endpoint] at (\p) {};
        \attachmentflatroot
        \node at (0,0,-.95) {$Y_M(X,x_0)$};
    \end{scope}
\end{tikzpicture}
\endgroup
    \caption{\(Y_M(X,x_0)\) is obtained by attaching three segments of
    length \(M\) to \(X\) at \(x_0\).}
    \label{fig:rooted-three-arm-attachment}
\end{figure}

Thus we retain the root and points with two directions of height at least
\(r\) away from it. Let \(Y_M(X,x_0)\) be the unrooted tree obtained by
attaching three segments of length \(M>0\) to \(X\) at \(x_0\); see
\Cref{fig:rooted-three-arm-attachment}.

\FloatBarrier

Then
\begin{equation}
\label{eq:rooted-locus-via-attachment}
B_r^3\bigl(Y_M(X,x_0)\bigr)=\widehat B_r(X,x_0)
\qquad(0<r\leq M).
\end{equation}
Indeed, the added arms make the root persistent and, at every other point
of \(X\), make the direction towards the root have height greater than
\(M\). Points on the added arms other than the root have degree at most
two. In particular, \(\widehat B_r(X,x_0)\) is finite by
\Cref{lem:persistent-branch-locus-finite}, taking \(M\geq r\).

\begin{lemma}[Encoding roots by three fixed arms]
\label{lem:rooted-precompactness-attachment}
For every fixed \(M>0\), a family \(\mathcal F^*\) of compact rooted metric
trees is precompact for \(\dghtp\) if and only if
\(\{Y_M(X,x_0):(X,x_0)\in\mathcal F^*\}\) is precompact for \(\dght\).
\end{lemma}

\begin{proof}
By \Cref{prop:tree-space-completeness-local-compactness}, it suffices to
work with total boundedness.

The map $(X,x_0)\mapsto Y_M(X,x_0)$ is $1$-Lipschitz, because extending a rooted common-subtree matching
along the three added arms preserves its cost (see \Cref{prop:hausdorff-wedge}). This proves the forward implication.

Conversely, fix \(0<\varepsilon<M/2\) and a finite open
\(\varepsilon\)-net \(T_1,\ldots,T_N\) for the attached trees.
By \Cref{thm:common-subtree-formulas}, choose a common-subtree matching
\((S,S_i,\varphi)\) between \(Y_M(X,x_0)\) and some \(T_i\), with
\(S\subseteq Y_M(X,x_0)\), \(S_i\subseteq T_i\), and cost less than
\(\varepsilon\). The subtree \(S\) contains
\(x_0\) and an initial segment of length greater than \(M/2\) in each
added arm. Hence \(p:=\varphi(x_0)\) belongs to
\(B_{M/2}^3(T_i)\), and those segments enter three distinct components
\(U_1,U_2,U_3\) of \(T_i\setminus\{p\}\), each of height greater than
\(M/2\). Put \(Q:=T_i\setminus(U_1\cup U_2\cup U_3)\), rooted at \(p\).
Restricting \(\varphi\) to \(S\cap X\), whose image is \(S_i\cap Q\),
gives a rooted matching between \((X,x_0)\) and \((Q,p)\) of
cost less than \(\varepsilon\): the original directions at \(x_0\) map
outside the three removed components, and paths into any removed
component pass through the retained root. Thus neither Hausdorff error
increases. There are only finitely many choices of \(i,p,U_1,U_2,U_3\),
by \Cref{lem:persistent-branch-locus-finite,lem:deep-valence-finite}.
The resulting \((Q,p)\) form a finite rooted \(\varepsilon\)-net.
\end{proof}

\begin{theorem}[Rooted arboreal precompactness criterion]
\label{thm:rooted-arboreal-precompactness-criterion}
A family \(\mathcal F^*\) of compact rooted metric trees is precompact for
\(\dghtp\) if and only if its underlying trees are precompact for
\(d_{\mathrm{GH}}\) and, for every \(r>0\), there are only finitely many
root-preserving isometry types of
\begin{equation*}
\bigl(\widehat B_r(X,x_0),d_X|_{\widehat B_r(X,x_0)},x_0\bigr),
\qquad (X,x_0)\in\mathcal F^*.
\end{equation*}
\end{theorem}

\begin{proof}
We first prove $\implies$. Ordinary GH precompactness follows from
\(d_{\mathrm{GH}}\leq\dght\leq\dghtp\). For each \(r>0\), choose
\(M\geq r\). By \Cref{lem:rooted-precompactness-attachment}, the family
\(\mathcal F_M:=\{Y_M(X,x_0):(X,x_0)\in\mathcal F^*\}\)
is arboreally precompact. By \Cref{thm:arboreal-precompactness-criterion},
there are finite metric spaces \(A_1,\ldots,A_N\) such that every
\(B_r^3(Y)\), \(Y\in\mathcal F_M\), is isometric to some \(A_j\).
By \Cref{eq:rooted-locus-via-attachment}, every
\((\widehat B_r(X,x_0),x_0)\) is therefore rooted-isometric to an element of
\begin{equation*}
\{(A_j,a):1\leq j\leq N,\ a\in A_j\}.
\end{equation*}
Thus at most \(\sum_{j=1}^N|A_j|<\infty\) rooted isometry types occur.

Conversely, fix any \(M>0\) and set
\(\mathcal F_M:=\{Y_M(X,x_0):(X,x_0)\in\mathcal F^*\}\).
Adding three intervals of fixed length preserves uniform diameter and covering
bounds, so \(\mathcal F_M\) is ordinarily GH-precompact by
\Cref{thm:gh-precompactness-criterion}. For
\(0<r\leq M\), the spaces \(B_r^3(Y)\), \(Y\in\mathcal F_M\), have
finitely many isometry types by \Cref{eq:rooted-locus-via-attachment}.
Therefore, by \Cref{thm:arboreal-precompactness-criterion},
\(\mathcal F_M\) is arboreally precompact, and then
\Cref{lem:rooted-precompactness-attachment} gives precompactness of
\(\mathcal F^*\) for \(\dghtp\).
\end{proof}

\section{Polynomial-Time Computation for Finite Trees}
\label{sec:finite-tree-algorithm}

This section turns the common-subtree characterization into an exact
algorithm for finite metric trees. We specify the finite-tree model and
the rooted recursion, prove the recursion correct, reduce the unrooted
problem to finitely many rooted instances together with a common-segment
case, and conclude with the resulting complexity bounds.
All complexity bounds count unit-cost real-arithmetic operations; see
\Cref{subsec:complexity}.

\subsection{Finite Metric Trees}

A \emph{finite metric tree} is the metric realization of a finite
combinatorial tree with positive edge lengths. Its canonical vertex set
consists of all points of degree zero, one, or at least three; the closures
of the components between consecutive vertices are its edges. For a rooted
finite metric tree $(X,x_0)$, we also declare $x_0$ to be a vertex. Thus the
root may have degree two, in which case it subdivides an otherwise canonical
edge. All non-root vertices have degree zero, one, or at least three.

If $(X,x_0)$ is rooted, its \emph{branches at the root} are the closures of
the connected components of $X\setminus\{x_0\}$. Each branch is regarded as
a rooted subtree with root $x_0$.

\subsection{The Rooted Algorithm}
\label{subsec:rooted-algorithm}

We define recursively a quantity
\begin{equation*}
D\bigl((X,x_0),(Y,y_0)\bigr)
\end{equation*}
for finite rooted metric trees. In
\Cref{thm:rooted-algorithm-correctness} we prove that it equals
$\dghtp((X,x_0),(Y,y_0))$.

We distinguish three types of rooted trees according to the degree of the
root:
\begin{enumerate}[label=\textup{Type \arabic*:},leftmargin=*]
\setcounter{enumi}{-1}
\item $\deg_X(x_0)=0$, so $X=\{x_0\}$.
\item $\deg_X(x_0)=1$.
\item $\deg_X(x_0)\geq2$.
\end{enumerate}
The rules below are symmetric in the two input trees, so we interchange the
inputs whenever necessary to put them in the indicated order.

\paragraph{Type 0 against any type.}
If $X=\{x_0\}$, define
\begin{equation}
\label{eq:rooted-algorithm-point}
D\bigl((X,x_0),(Y,y_0)\bigr)
:=
d_{\mathrm H}^Y\bigl(Y,\{y_0\}\bigr)
=h_{y_0}(Y).
\end{equation}
Here $h_{y_0}(Y)=\max_{y\in Y}d_Y(y_0,y)$ is the height of $Y$ from $y_0$.

\begin{figure}[ht]
    \centering
    \begin{tikzpicture}[
        x=1cm,
        y=1cm,
        line cap=round,
        line join=round,
        vertex/.style={circle,fill=black,inner sep=1.5pt},
        tree edge/.style={draw=black!80,line width=0.85pt},
        common stem/.style={draw=blue!65!black,line width=1.8pt},
        core box/.style={draw=black!55,dashed,rounded corners=2pt}
    ]
        \coordinate (x0) at (-3,1.65);
        \coordinate (x1) at (-3,0);
        \coordinate (y0) at (3,1.65);
        \coordinate (y1p) at (3,0);
        \coordinate (y1) at (3,-0.62);

        \draw[core box] (-4.55,0.27) rectangle (-1.45,-2.02);
        \draw[core box] (1.45,0.27) rectangle (4.55,-2.02);

        \draw[common stem] (x0) -- node[left=4pt] {$a_1$} (x1);
        \draw[common stem] (y0) -- node[left=4pt] {$a_1$} (y1p);
        \draw[tree edge] (y1p) -- (y1);
        \draw[<->,>=latex,black!70] (3.55,1.65) --
            node[right=3pt] {$b_1$} (3.55,-0.62);

        \draw[tree edge] (x1) -- (-4.02,-0.92)
            -- (-4.38,-1.68);
        \draw[tree edge] (-4.02,-0.92) -- (-3.66,-1.70);
        \draw[tree edge] (x1) -- (-2.70,-1.05)
            -- (-3.05,-1.75);
        \draw[tree edge] (-2.70,-1.05) -- (-2.25,-1.72);
        \draw[tree edge] (x1) -- (-1.78,-1.48);

        \draw[tree edge] (y1) -- (2.04,-1.25)
            -- (1.78,-1.78);
        \draw[tree edge] (2.04,-1.25) -- (2.44,-1.82);
        \draw[tree edge] (y1) -- (3.38,-1.22)
            -- (3.08,-1.82);
        \draw[tree edge] (3.38,-1.22) -- (3.78,-1.78);
        \draw[tree edge] (y1) -- (4.20,-1.66);

        \node[vertex,label=above left:{$x_0$}] at (x0) {};
        \node[vertex,label=above left:{$x_1$}] at (x1) {};
        \node[vertex,label=above right:{$y_0$}] at (y0) {};
        \node[vertex,label=left:{$y_1'$}] at (y1p) {};
        \node[vertex,label=right:{$y_1$}] at (y1) {};

        \node[font=\bfseries] at (-3,2.50) {$X$};
        \node[font=\bfseries] at (3,2.50) {$Y$};
        \node at (0,2.20) {$a_1\leq b_1$};
        \node[fill=white,inner sep=1.5pt] at (-1.82,-1.76) {$X_1$};
        \node[fill=white,inner sep=1.5pt] at (4.13,-1.76) {$Y_1'$};
    \end{tikzpicture}
    \caption{The common initial stem in the Type 1 against Type 1 recursion.}
    \label{fig:rooted-algorithm-stem}
\end{figure}
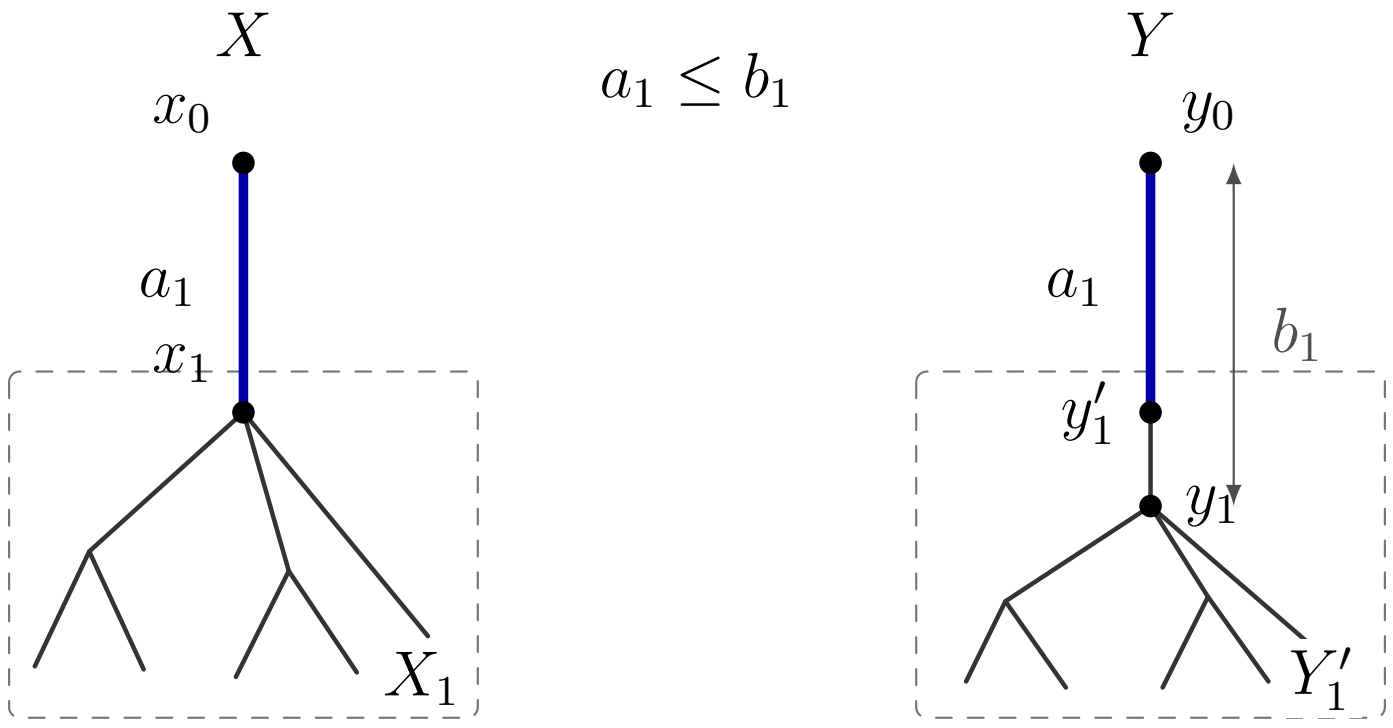

\paragraph{Type 1 against Type 1.}
Let $x_1$ and $y_1$ be the vertices adjacent to $x_0$ and $y_0$, and set
\begin{equation*}
a_1:=d_X(x_0,x_1),
\qquad
b_1:=d_Y(y_0,y_1).
\end{equation*}
After interchanging the inputs if necessary, assume $a_1\leq b_1$. Let
$y_1'\in[y_0,y_1]$ be the unique point satisfying
\begin{equation*}
d_Y(y_0,y_1')=a_1,
\end{equation*}
and define the rooted subtrees
\begin{equation*}
X_1:=X\setminus[x_0,x_1),
\qquad
Y_1':=Y\setminus[y_0,y_1').
\end{equation*}
The recursive rule is
\begin{equation}
\label{eq:rooted-algorithm-stem}
D\bigl((X,x_0),(Y,y_0)\bigr)
:=
D\bigl((X_1,x_1),(Y_1',y_1')\bigr).
\end{equation}
\Cref{fig:rooted-algorithm-stem} shows the common initial stem removed in this step.

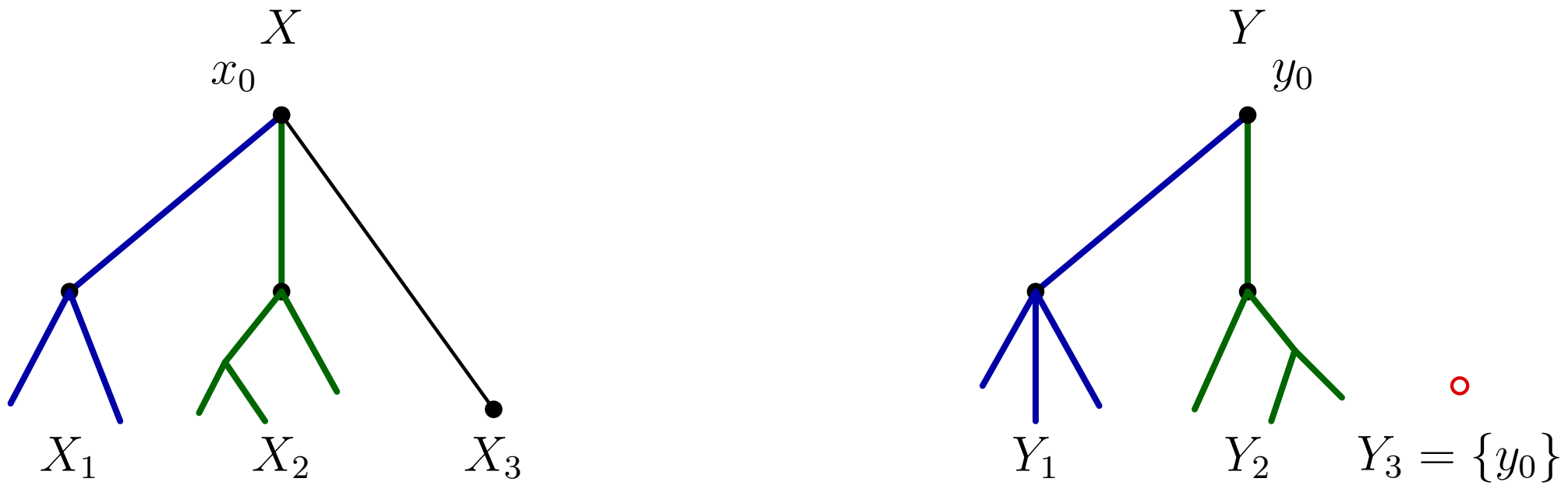
\begin{figure}[ht]
    \centering
    \begin{tikzpicture}[
        x=1cm,
        y=1cm,
        line cap=round,
        line join=round,
        vertex/.style={circle,fill=black,inner sep=1.5pt},
        branch/.style={draw=black,line width=0.85pt},
        first pair/.style={draw=blue!65!black,line width=1.5pt},
        second pair/.style={draw=green!40!black,line width=1.5pt}
    ]
        \coordinate (x0) at (-4.1,1.75);
        \coordinate (y0) at (4.1,1.75);

        \foreach \xx/\yy/\sty/\k in {
            -5.9/0.25/first pair/1,
            -4.1/0.25/second pair/2,
            -2.3/-0.75/branch/3
        } {
            \draw[\sty] (x0) -- (\xx,\yy);
            \node[vertex] at (\xx,\yy) {};
            \node at (\xx,-1.16) {$X_{\k}$};
        }

        \draw[first pair] (-5.9,0.25) -- (-6.40,-0.70);
        \draw[first pair] (-5.9,0.25) -- (-5.47,-0.85);

        \draw[second pair] (-4.1,0.25)
            -- (-4.58,-0.35) -- (-4.80,-0.78);
        \draw[second pair] (-4.58,-0.35) -- (-4.24,-0.85);
        \draw[second pair] (-4.1,0.25) -- (-3.63,-0.60);

        \foreach \xx/\sty/\k in {
            2.3/first pair/1,
            4.1/second pair/2
        } {
            \draw[\sty] (y0) -- (\xx,0.25);
            \node[vertex] at (\xx,0.25) {};
            \node at (\xx,-1.16) {$Y_{\k}$};
        }

        \draw[first pair] (2.3,0.25) -- (1.85,-0.55);
        \draw[first pair] (2.3,0.25) -- (2.30,-0.85);
        \draw[first pair] (2.3,0.25) -- (2.84,-0.72);

        \draw[second pair] (4.1,0.25) -- (3.65,-0.75);
        \draw[second pair] (4.1,0.25)
            -- (4.50,-0.25) -- (4.30,-0.85);
        \draw[second pair] (4.50,-0.25) -- (4.90,-0.65);

        \draw[red!85!black,line width=0.8pt] (5.9,-0.55) circle[radius=1.9pt];
        \node at (5.9,-1.16) {$Y_3=\{y_0\}$};

        \node[vertex,label=above left:{$x_0$}] at (x0) {};
        \node[vertex,label=above right:{$y_0$}] at (y0) {};

        \node at (-4.1,2.50) {$X$};
        \node at (4.1,2.50) {$Y$};
    \end{tikzpicture}
    \caption{Branches paired by the Type~2 recursion. Here $Y_3=\{y_0\}$ (denoted by a red circle) is a placeholder branch added because $\deg_Y(y_0)<\deg_X(x_0)$.}
    \label{fig:rooted-algorithm-branches}
\end{figure}

\paragraph{Type 2 against Types 1 and 2.}
Assume $X$ has Type 2 and $Y$ has Type 1 or Type 2. Set
\begin{equation*}
n:=\deg_X(x_0),
\qquad
m:=\deg_Y(y_0),
\end{equation*}
and, after perhaps interchanging $X$ and $Y$ when both have Type 2, assume
$n\geq m$. Let $X_1,\ldots,X_n$ be the branches of $X$ at $x_0$, and let
$Y_1,\ldots,Y_m$ be the branches of $Y$ at $y_0$.
For notational convenience, extend the latter list to length $n$ by setting
\begin{equation*}
Y_j:=\{y_0\}
\qquad(m<j\leq n).
\end{equation*}
These added one-point rooted trees serve as placeholders for branches of
$X$ that are not paired with an actual branch of $Y$.
\Cref{fig:rooted-algorithm-branches} shows the branch lists and the added placeholders.
Form the $n\times n$ matrix
\begin{equation}
\label{eq:rooted-algorithm-matrix}
D_{ij}
:=
D\bigl((X_i,x_0),(Y_j,y_0)\bigr),
\qquad 1\leq i,j\leq n.
\end{equation}
For each permutation $\sigma\in \mathfrak S_n$, set
\begin{equation}
\label{eq:rooted-algorithm-permutation-cost}
D_\sigma:=\max_{1\leq i\leq n}D_{i,\sigma(i)}.
\end{equation}
The recursive rule is the bottleneck assignment
\begin{equation}
\label{eq:rooted-algorithm-branches}
D\bigl((X,x_0),(Y,y_0)\bigr)
:=
\min_{\sigma\in \mathfrak S_n}D_\sigma.
\end{equation}

For an $n\times n$ matrix $M$, the subroutine
$\textsc{BottleneckAssignment}(M)$ returns
\begin{equation*}
\min_{\sigma\in \mathfrak S_n}\max_{1\leq i\leq n}M_{i,\sigma(i)}.
\end{equation*}
It is implemented by thresholding $M$ and solving bipartite perfect-matching
instances, as described in \Cref{subsec:complexity}.

\begin{algorithm}[htbp]
\caption{Rooted arboreal Gromov--Hausdorff distance}
\label{alg:rooted-distance}
\begin{algorithmic}[1]
\Require Finite rooted metric trees $(X,x_0)$ and $(Y,y_0)$
\Ensure $D\bigl((X,x_0),(Y,y_0)\bigr)$
\Function{RootedDistance}{$(X,x_0),(Y,y_0)$}
    \If{$X=\{x_0\}$}
        \State \Return $h_{y_0}(Y)$
    \EndIf
    \If{$Y=\{y_0\}$}
        \State \Return $h_{x_0}(X)$
    \EndIf
    \If{$\deg_X(x_0)=\deg_Y(y_0)=1$}
        \State Let $x_1,y_1$ be the vertices adjacent to $x_0,y_0$
        \State $a_1:=d_X(x_0,x_1)$; $b_1:=d_Y(y_0,y_1)$
        \If{$a_1>b_1$}
            \State \Return \Call{RootedDistance}{$(Y,y_0),(X,x_0)$}
        \EndIf
        \State Choose $y_1'\in[y_0,y_1]$ with $d_Y(y_0,y_1')=a_1$
        \State $X_1:=X\setminus[x_0,x_1)$;
        $Y_1':=Y\setminus[y_0,y_1')$
        \State \Return
        \Call{RootedDistance}{$(X_1,x_1),(Y_1',y_1')$}
    \EndIf
    \If{$\deg_X(x_0)<\deg_Y(y_0)$}
        \State \Return \Call{RootedDistance}{$(Y,y_0),(X,x_0)$}
    \EndIf
    \State $n:=\deg_X(x_0)$; $m:=\deg_Y(y_0)$
    \State Let $X_1,\ldots,X_n$ and $Y_1,\ldots,Y_m$ be the root branches
    \For{$j=m+1,\ldots,n$}
        \State $Y_j:=\{y_0\}$
    \EndFor
    \For{$i=1,\ldots,n$}
        \For{$j=1,\ldots,n$}
            \State $D_{ij}:=$
            \Call{RootedDistance}{$(X_i,x_0),(Y_j,y_0)$}
        \EndFor
    \EndFor
    \State \Return \Call{BottleneckAssignment}{$(D_{ij})$}
\EndFunction
\end{algorithmic}
\end{algorithm}
\FloatBarrier

\Cref{alg:rooted-distance} is well founded. In the Type 1 rule, at least the
first edge of the tree with the shorter initial edge is removed. In the
Type 2 rule, every branch of the Type 2 tree has fewer edges than that tree.
Each nontrivial call reaches one of these rules after at most one input
exchange, which merely normalizes the order. The subsequent recursive calls
strictly decrease the total number of edges, so the recursion terminates.
The rules are also invariant under interchanging the inputs: in the branch
case, interchanging the inputs transposes the matrix and does not change
its optimal bottleneck value.

\FloatBarrier
\subsection{Correctness of the Rooted Algorithm}
The Type 1 rule is justified by cancellation of the common initial stem.

\begin{lemma}[Common-stem cancellation]
\label{lem:common-stem-cancellation}
Let $(X,x_0)$ and $(Y,y_0)$ be finite rooted trees of Type 1, and use the
notation of \Cref{eq:rooted-algorithm-stem}. Then
\begin{equation}
\label{eq:common-stem-cancellation}
\dghtp\bigl((X,x_0),(Y,y_0)\bigr)
=
\dghtp\bigl((X_1,x_1),(Y_1',y_1')\bigr).
\end{equation}
\end{lemma}

\begin{proof}
Take a rooted common-subtree matching $(S_X,S_Y,\psi)$ between
$(X_1,x_1)$ and $(Y_1',y_1')$. Adjoin $[x_0,x_1]$ to $S_X$ and
$[y_0,y_1']$ to $S_Y$, and extend $\psi$ by the unique root-preserving
isometry between these two segments. Since the full stems are included, the
resulting rooted matching between $X$ and $Y$ has the same cost:
\begin{align*}
d_{\mathrm H}^X\bigl(X,S_X\cup[x_0,x_1]\bigr)
&=d_{\mathrm H}^{X_1}(X_1,S_X),\\
d_{\mathrm H}^Y\bigl(Y,S_Y\cup[y_0,y_1']\bigr)
&=d_{\mathrm H}^{Y_1'}(Y_1',S_Y).
\end{align*}
The pointed common-subtree formula therefore gives the inequality ``$\leq$''
in \Cref{eq:common-stem-cancellation}.

Conversely, let $(T_X,T_Y,\varphi)$ be a rooted common-subtree matching
between $(X,x_0)$ and $(Y,y_0)$. 
We have two cases. 
\begin{itemize}
    \item $x_1\in T_X$. Then, as $T_X$ is a subtree containing $x_0$, the interval $I_X:=[x_0,x_1]$ is contained in $T_X$. So, as $\varphi:T_X\to T_Y$ is an isometry and $\varphi(x_0)=y_0$, 
    it must map $I_X$ isometrically to $I_Y:=[y_0,y_1']$ (see \Cref{fig:rooted-algorithm-stem}), 
    so that $\varphi(x_1)=y_1'$. 
    Therefore, letting $T_{X_1}:=T_X\setminus[x_0,x_1)$ and $T_{Y_1'}:=T_Y\setminus[y_0,y_1')$, the map $\varphi|_{T_{X_1}}$ is a common-subtree matching between $(X_1,x_1)$ and $(Y_1',y_1')$.
    So to conclude the inequality we want in this case, it will be enough to check that 
\begin{equation*}
\mathcal E_{X,Y}(T_X,T_Y)
=
\mathcal E_{X_1,Y_1'}(T_{X_1},T_{Y_1'}).
\end{equation*}
So using \Cref{eq:common-subtree-cost}, it will be enough to check the following equality,
\begin{equation}
\label{eq:439erofpsdlorl}
d_{\mathrm{H}}^X(X,T_X)=d_{\mathrm{H}}^{X_1}(X_1,T_{X_1}),
\end{equation}
and its analogue in $Y$, which is proved similarly. Now, for any $x\in X\setminus X_1=[x_0,x_1)$, we have $d_X(x,T_X)=0$. And for any $x\in X_1$, we have $d_X(x,T_X)=d_X(x,T_{X_1})$, because the point $\tau\in T_X$ which is closest to $x$ cannot be in $[x_0,x_1)$, otherwise we would have $d_X(x_1,x)<d_X(\tau,x)$. Therefore \Cref{eq:439erofpsdlorl} holds.

\item $x_1\not\in T_X$. Then, as $T_X$ is a subtree and contains $x_0$, it must be contained in the interval $[x_0,x_1)$ (see \Cref{fig:rooted-algorithm-stem}). So for all $x\in X_1$, we have $d_X(x,T_X)>d_X(x,x_1)$. Therefore, 
\begin{equation*}
d_{\mathrm{H}}^X(X,T_X)\geq h_{x_1}(X_1).
\end{equation*} 
Similarly, 
\begin{equation*}
d_{\mathrm{H}}^Y(Y,T_Y)\geq h_{y_1'}(Y_1').
\end{equation*}
Taking the maximum of both expressions, we conclude using \Cref{eq:pointed-arboreal-upper-bound}:
\begin{equation*}
\mathcal E_{X,Y}(T_X,T_Y)\geq
\max(h_{x_1}(X_1),h_{y_1'}(Y_1'))
\geq
\dghtp\bigl((X_1,x_1),(Y_1',y_1')\bigr)\qedhere
\end{equation*}
\end{itemize}

\end{proof}

The Type 2 rule follows from a branchwise decomposition of the pointed
distance.

\begin{proposition}[Root-branch decomposition]
\label{prop:root-branch-decomposition}
Let $(X,x_0)$ have Type 2 and let $(Y,y_0)$ have Type 1 or Type 2.
Use the lists $X_1,\ldots,X_n$ and $Y_1,\ldots,Y_n$ from the Type 2 rule,
including the added one-point rooted trees in the latter list. Then
\begin{equation}
\label{eq:root-branch-decomposition}
\dghtp\bigl((X,x_0),(Y,y_0)\bigr)
=
\min_{\sigma\in \mathfrak S_n}
\max_{1\leq i\leq n}
\dghtp\bigl((X_i,x_0),(Y_{\sigma(i)},y_0)\bigr).
\end{equation}
\end{proposition}

\begin{proof}
Fix $\sigma\in \mathfrak S_n$. For each $i$, choose an optimal rooted
common-subtree matching, denoted by
\begin{equation*}
(S_i,S_i',\varphi_i),
\end{equation*}
between $(X_i,x_0)$ and $(Y_{\sigma(i)},y_0)$. Such a matching exists by
\Cref{cor:optimal-common-subtrees-exist}. The unions
\begin{equation*}
S_X:=\bigcup_{i=1}^nS_i,
\qquad
S_Y:=\bigcup_{i=1}^nS_i'
\end{equation*}
are rooted subtrees of $X$ and $Y$. The maps $\varphi_i$ combine to an
isometry $\varphi:S_X\to S_Y$, because both unions carry the corresponding
wedge metrics. By \Cref{prop:hausdorff-wedge},
\begin{align*}
\mathcal E_{X,Y}(S_X,S_Y)
&=
\max_{1\leq i\leq n}
\mathcal E_{X_i,Y_{\sigma(i)}}(S_i,S_i')\\
&=
\max_{1\leq i\leq n}
\dghtp\bigl((X_i,x_0),(Y_{\sigma(i)},y_0)\bigr).
\end{align*}
The pointed common-subtree formula \eqref{eq:pointed-common-subtree-formula}
proves that the left-hand side of
\Cref{eq:root-branch-decomposition} is at most this quantity. Since
$\sigma$ was arbitrary, this proves ``$\leq$''.

For the reverse inequality, choose an optimal pointed ambient realization
of $(X,x_0)$ and $(Y,y_0)$ using
\Cref{prop:optimal-arboreal-realization}, and identify $X$ and $Y$ with
their images in the ambient rooted tree $(Z,z_0)$. Apply
\Cref{prop:branch-matching} to the two families of branches. There is a
permutation $\alpha\in \mathfrak S_n$ such that
\begin{equation*}
X_i\cap Y_j=\{z_0\}
\qquad\text{whenever }j\neq\alpha(i).
\end{equation*}
For each $i$, let $Z_i:=X_i\cup Y_{\alpha(i)}$. The trees $Z_i$ meet
pairwise only at $z_0$, so $X\cup Y$ is their wedge by
\Cref{prop:internal-wedge}. Hence \Cref{prop:hausdorff-wedge} gives
\begin{align*}
\dghtp\bigl((X,x_0),(Y,y_0)\bigr)
&=d_{\mathrm H}^Z(X,Y)\\
&=\max_{1\leq i\leq n}
d_{\mathrm H}^{Z_i}(X_i,Y_{\alpha(i)})\\
&\geq\max_{1\leq i\leq n}
\dghtp\bigl((X_i,x_0),(Y_{\alpha(i)},y_0)\bigr)\\
&\geq\min_{\sigma\in \mathfrak S_n}
\max_{1\leq i\leq n}
\dghtp\bigl((X_i,x_0),(Y_{\sigma(i)},y_0)\bigr).
\end{align*}
This is the required reverse inequality.
\end{proof}

\begin{theorem}[Correctness of the rooted algorithm]
\label{thm:rooted-algorithm-correctness}
For all finite rooted metric trees $(X,x_0)$ and $(Y,y_0)$,
\begin{equation}
\label{eq:rooted-algorithm-correctness}
D\bigl((X,x_0),(Y,y_0)\bigr)
=
\dghtp\bigl((X,x_0),(Y,y_0)\bigr).
\end{equation}
\end{theorem}

\begin{proof}
We argue by induction on the total number of edges of $X$ and $Y$. If
$X=\{x_0\}$ has Type 0, every rooted common-subtree matching has
$T_X=\{x_0\}$ and $T_Y=\{y_0\}$. Therefore
\begin{equation*}
\dghtp\bigl((X,x_0),(Y,y_0)\bigr)
=d_{\mathrm H}^Y\bigl(Y,\{y_0\}\bigr)
=D\bigl((X,x_0),(Y,y_0)\bigr)
\end{equation*}
by \Cref{eq:pointed-common-subtree-formula,eq:rooted-algorithm-point}.

If both inputs have Type 1, the induction hypothesis applies to the
truncated pair. Using \Cref{eq:rooted-algorithm-stem} and
\Cref{lem:common-stem-cancellation},
\begin{align*}
D\bigl((X,x_0),(Y,y_0)\bigr)
&=D\bigl((X_1,x_1),(Y_1',y_1')\bigr)\\
&=\dghtp\bigl((X_1,x_1),(Y_1',y_1')\bigr)\\
&=\dghtp\bigl((X,x_0),(Y,y_0)\bigr).
\end{align*}

In the remaining case, one input has Type 2. Order and pad the branches as
in the recursive definition. Every branch pair has smaller total edge
count, so the induction hypothesis, \Cref{eq:rooted-algorithm-branches}, and
\Cref{prop:root-branch-decomposition} give
\begin{align*}
D\bigl((X,x_0),(Y,y_0)\bigr)
&=\min_{\sigma\in \mathfrak S_n}\max_{1\leq i\leq n}
D\bigl((X_i,x_0),(Y_{\sigma(i)},y_0)\bigr)\\
&=\min_{\sigma\in \mathfrak S_n}\max_{1\leq i\leq n}
\dghtp\bigl((X_i,x_0),(Y_{\sigma(i)},y_0)\bigr)\\
&=\dghtp\bigl((X,x_0),(Y,y_0)\bigr).
\end{align*}
This completes the induction.
\end{proof}

\subsection{From Rooted to Unrooted Trees}

For a finite metric tree $X$, let
\begin{equation*}
\operatorname{Br}(X):=\{x\in X:\deg_X(x)\geq3\}
\end{equation*}
be its set of branch vertices, and define
\begin{equation}
\label{eq:branch-root-candidate}
R_{\mathrm{br}}(X,Y)
:=
\min_{\substack{x\in\operatorname{Br}(X)\\
                  y\in\operatorname{Br}(Y)}}
\dghtp\bigl((X,x),(Y,y)\bigr).
\end{equation}
We use the convention that this minimum is $+\infty$ when one of the two
sets of branch vertices is empty.

Let $C_{\mathrm{seg}}(X,Y)$ be the infimum of the cost over
common-subtree matchings
\begin{equation*}
(T_X,T_Y,\varphi)
\end{equation*}
for which $T_X$ and $T_Y$ are segments (i.e. isometric to some interval $[a,b]\subseteq\mathbb{R}$). Here and below, a segment is
allowed to be degenerate, so a one-point subtree is a segment.

\begin{proposition}[Branch-vertex reduction]
\label{prop:branch-vertex-reduction}
For finite metric trees $X$ and $Y$,
\begin{equation}
\label{eq:branch-vertex-reduction}
\dght(X,Y)
=
\min\left\{
R_{\mathrm{br}}(X,Y),
C_{\mathrm{seg}}(X,Y)
\right\}.
\end{equation}
\end{proposition}

\begin{proof}
The unpointed distance is no larger than any pointed distance, and it is no
larger than the cost of any common-segment matching. Hence the left-hand
side of \Cref{eq:branch-vertex-reduction} is at most both candidates on the
right.

Conversely, choose an optimal common-subtree matching
$(T_X,T_Y,\varphi)$. If $T_X$ is a segment, its cost is at least
$C_{\mathrm{seg}}(X,Y)$, and therefore the segment candidate attains
$\dght(X,Y)$. If $T_X$ is not a segment, it has a point $v$ of degree at
least three in $T_X$. Then $v\in\operatorname{Br}(X)$ and
$\varphi(v)\in\operatorname{Br}(Y)$. By
\Cref{cor:optimal-roots-from-common-subtree},
\begin{equation*}
\dghtp\bigl((X,v),(Y,\varphi(v))\bigr)=\dght(X,Y),
\end{equation*}
so the branch-root candidate equals $\dght(X,Y)$ instead. This proves the
reverse inequality.
\end{proof}

\subsection{The Common-Segment Case}

For a compact metric tree $X$ and $0\leq\lambda\leq\operatorname{diam}(X)$,
define its \emph{segment radius at length $\lambda$} by
\begin{equation}
\label{eq:segment-radius-length}
\operatorname{sr}_{\lambda}(X)
:=
\min_{\substack{S\subseteq X\text{ a segment}\\
                  \operatorname{length}(S)=\lambda}}
d_{\mathrm H}^X(X,S).
\end{equation}
The unrestricted segment radius is
\begin{equation}
\label{eq:segment-radius}
\operatorname{sr}(X)
:=
\min_{S\subseteq X\text{ a segment}}d_{\mathrm H}^X(X,S).
\end{equation}

The next proposition both evaluates these quantities and shows that the
minima in \Cref{eq:segment-radius-length,eq:segment-radius} are attained.

\begin{proposition}[Centered subsegments of a given diameter]
\label{prop:centered-diameter-subsegments}
Let $X$ be a compact metric tree and let $S:=[a,b]$ be a diameter segment,
so its endpoints realize the diameter of $X$. Write
\begin{equation*}
L:=d_X(a,b)=\operatorname{diam}(X),
\qquad
D:=d_{\mathrm H}^X(X,S).
\end{equation*}
Then $D=\operatorname{sr}(X)$. Moreover, for
$0\leq\lambda\leq L$, let $S_\lambda\subseteq S$ be the centered segment of
length $\lambda$, that is, the subsegment with the same midpoint as $S$.
Writing $c_X$ for the center of $X$, which is the midpoint of $S$ by
\Cref{lem:compact-tree-center}, this means
\begin{equation*}
S_\lambda:=\{p\in S:d_X(p,c_X)\leq\lambda/2\}.
\end{equation*}
Then
\begin{equation}
\label{eq:centered-diameter-subsegments}
\operatorname{sr}_{\lambda}(X)
=d_{\mathrm H}^X(X,S_\lambda)
=
\max\left\{
D,
\frac{L-\lambda}{2}
\right\}.
\end{equation}
\end{proposition}

\par\medskip
\noindent\begin{minipage}{\linewidth}
    \color{black}
    \centering
\begingroup
\color{black}
\begin{tikzpicture}[
    x=1cm,y=1cm,line cap=round,line join=round,
    branch/.style={draw=black!60,line width=.9pt},
    diameter/.style={draw=blue!65!black,line width=2pt},
    height path/.style={draw=green!40!black,line width=2pt},
    vertex/.style={circle,fill=black,inner sep=1.6pt},
    dimension/.style={draw=black!55,line width=.65pt,
        {Latex[length=1.7mm]}-{Latex[length=1.7mm]}}
]
    \draw[branch] (1,0)--(.8,.55)--(.55,.7);
    \draw[branch] (.8,.55)--(1.1,.7);
    \draw[branch] (2,0)--(1.8,-.7)--(1.3,-1.1);
    \draw[branch] (1.8,-.7)--(2.2,-1.15);
    \draw[branch] (5.6,0)--(5.9,1)--(5.5,1.6);
    \draw[branch] (5.9,1)--(6.5,1.3);
    \draw[branch] (5.1,0)--(4.7,-1.1)--(4.2,-1.55);
    \draw[branch] (4.7,-1.1)--(5,-1.8);
    \draw[branch] (7.5,0)--(7.9,.9)--(8.5,1.3);
    \draw[branch] (7.9,.9)--(7.65,1.5);
    \draw[branch] (8.7,0)--(8.9,-.55)--(9.35,-.8);
    \draw[branch] (8.9,-.55)--(8.55,-.9);

    \draw[branch] (3.4,1.15)--(2.75,1.7)--(2.4,2.05);
    \draw[branch] (2.75,1.7)--(2.9,2.2);
    \draw[branch] (3.4,2.1)--(3.95,2.5);
    \draw[height path] (3.4,0)--(3.4,2.9);
    \node[vertex,fill=green!40!black,label=above:{$x$}] at (3.4,2.9) {};
    \node[anchor=west] at (3.7,2.9) {$h:=d_X(x,S)$};

    \draw[diameter] (0,0)--(10,0);
    \node[vertex,label=below left:{$a$}] at (0,0) {};
    \node[vertex,label=below right:{$b$}] at (10,0) {};
    \node[vertex,label={[label distance=1pt]below:{$p$}}] at (3.4,0) {};
    \node[text=blue!65!black,above=5pt] at (9.25,0) {$S:=[a,b]$};

    \draw[dimension] (0,-2.25)--(3.4,-2.25)
        node[midway,below=4pt,text=black] {$d_X(a,p)$};
    \draw[dimension] (3.4,-2.25)--(10,-2.25)
        node[midway,below=4pt,text=black] {$d_X(p,b)$};
    \foreach \t in {0,3.4,10}
        \draw[black!45,line width=.65pt] (\t,-2.13)--(\t,-2.37);
\end{tikzpicture}
\endgroup
    \captionsetup{hypcap=false}
    
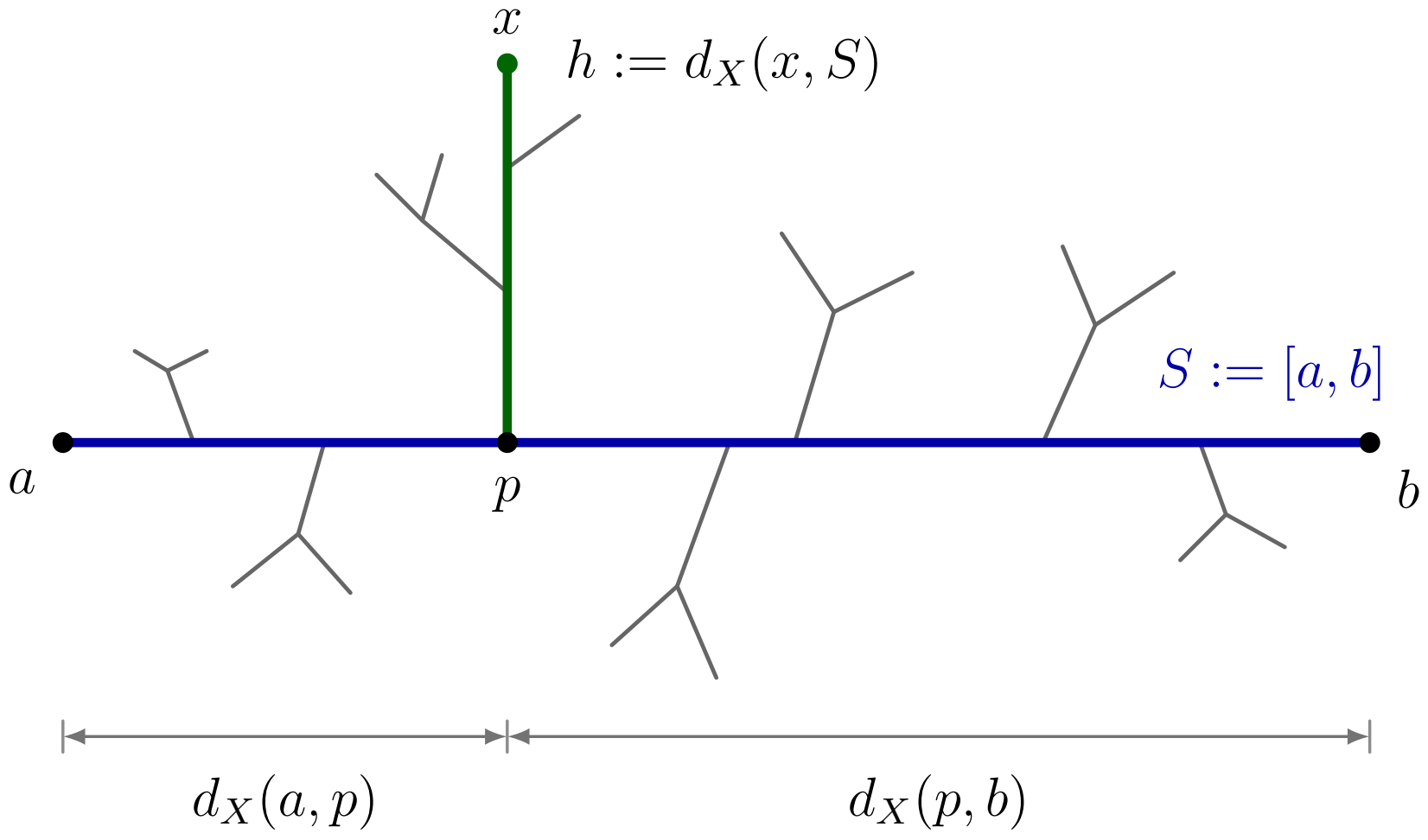
\captionof{figure}{Along the diameter $S:=[a,b]$ of
    \Cref{prop:centered-diameter-subsegments}, a branch attached at $p$
    has height (maximal distance to $S$) at most
    $\min\{d_X(a,p),d_X(p,b)\}$; otherwise a path to an endpoint
    would be longer than the diameter.}
    \label{fig:diameter-branch-heights}
\end{minipage}
\par\medskip

\begin{proof}

We first prove that the diameter segment realizes the unrestricted segment
radius. This is immediate if $D=0$, so suppose $D>0$. Since the center
$c_X$ belongs to $S$, \Cref{lem:compact-tree-center} gives
\begin{equation*}
D=d_{\mathrm H}^X(X,S)
\leq d_{\mathrm H}^X\bigl(X,\{c_X\}\bigr)
=\frac{L}{2}.
\end{equation*}
Suppose for contradiction that a segment $T\subseteq X$ satisfies
\begin{equation*}
\delta:=d_{\mathrm H}^X(X,T)<D.
\end{equation*}
We claim that $S_{L-2\delta}\subseteq T$. If not, then one of the following two cases must occur: 
\begin{itemize}
    \item $T\cap S=\varnothing$. Let $[p,q]$ be the unique bridge
from $S$ to $T$, with $p\in S$ and $q\in T$. Then,
\begin{equation*}
\max\{d_X(a,T),d_X(b,T)\}
=\max\{d_X(a,p),d_X(b,p)\}
+d_X(p,T)
\geq\frac{d_X(a,b)}{2}
\geq D,
\end{equation*}
which contradicts $d_{\mathrm H}^X(X,T)<D$.

\item $J:=T\cap S$ is a nonempty segment which does not contain $S_{L-2\delta}$. Write $J=[\alpha,\beta]$, with
$\alpha$ the endpoint nearer $a$ and $\beta$ the endpoint nearer $b$.
By \Cref{prop:hausdorff-intersection}, and using that $J$ does not contain $S_{L-2\delta}$,
\begin{equation*}
\max\{d_X(a,T),d_X(b,T)\}
=\max\{d_X(a,J),d_X(b,J)\}>\delta,
\end{equation*}
which contradicts the definition of $\delta$.
\end{itemize}

Choose $y\in X$ with $d_X(y,S)=D$, and set $z:=\pi_S(y)$. Since neither
$[a,y]$ nor $[b,y]$ can be longer than the diameter $S$, 
\begin{equation}
\label{eq:diameter-projection-bounds}
D\leq d_X(a,z),
\qquad
D\leq d_X(z,b).
\end{equation}
Thus $T$ contains points of $S$ on both sides of $z$. Since $T$ is itself
a segment, it cannot intersect $[z,y]$ in more than one point. Consequently $z$ is a nearest point of $T$ to $y$, and
\begin{equation*}
d_X(y,T)=d_X(y,z)=D,
\end{equation*}
contradicting the definition of $\delta$. Hence every segment has
Hausdorff cost at least $D$, and $\operatorname{sr}(X)=D$.

Now we prove the second part. Fix $\lambda\in[0,L]$ and put
$r:=(L-\lambda)/2$, the length trimmed from each end of $S$ to obtain
$S_\lambda$. Every segment $T$ of length $\lambda$ satisfies
\begin{equation*}
d_{\mathrm H}^X(X,T)\geq D
\end{equation*}
by the first part. The standard diameter bound under Hausdorff distance
also gives
\begin{equation*}
L\leq\lambda+2d_{\mathrm H}^X(X,T),
\end{equation*}
and hence $
d_{\mathrm H}^X(X,T)\geq\max\{D,r\}$.

It remains to prove
\begin{equation*}
d_{\mathrm H}^X(X,S_\lambda)=\max\{D,r\}.
\end{equation*}
In view of the lower bound above, it suffices to establish the
inequality $\leq$.
Let $y\in X$, set
$z:=\pi_S(y)$, and write
\begin{equation*}
h:=d_X(y,z),
\qquad
t:=d_X(a,z).
\end{equation*}
If $z\in S_\lambda$, then
$d_X(y,S_\lambda)=h\leq D$. Otherwise, if $t<r$, the diameter bound for the segment
$[y,b]$ gives
\begin{equation*}
h+L-t\leq L,
\end{equation*}
and hence $h\leq t$. Therefore
\begin{equation*}
d_X(y,S_\lambda)=h+r-t\leq r.
\end{equation*}
Similarly, if $d_X(z,b)<r$ we also obtain $d_X(y,S_\lambda)\leq r$. Taking the supremum over $y\in X$
proves $d_{\textup{H}}^X(X,S_\lambda)\leq\max(D,r)$, and the
lower bound was established above.
\end{proof}

\begin{corollary}[Optimal common-segment cost]
\label{cor:optimal-common-segment-cost}
For finite metric trees $X$ and $Y$,
\begin{equation}
\label{eq:optimal-common-segment-cost}
C_{\mathrm{seg}}(X,Y)
=
\max\left\{
\operatorname{sr}(X),
\operatorname{sr}(Y),
\frac{1}{2}
\left|\operatorname{diam}(X)-\operatorname{diam}(Y)\right|
\right\}.
\end{equation}
\end{corollary}

\begin{proof}
Two segments are isometric exactly when they have the same length. Hence,
writing $L_X:=\operatorname{diam}(X)$ and
$L_Y:=\operatorname{diam}(Y)$,
\begin{equation*}
C_{\mathrm{seg}}(X,Y)
=
\min_{0\leq\lambda\leq\min\{L_X,L_Y\}}
\max\left\{
\operatorname{sr}_{\lambda}(X),
\operatorname{sr}_{\lambda}(Y)
\right\}.
\end{equation*}
By \Cref{prop:centered-diameter-subsegments}, the expression being
minimized is nonincreasing in $\lambda$. Its minimum therefore occurs at
$\lambda=\min\{L_X,L_Y\}$. Substituting
\Cref{eq:centered-diameter-subsegments} gives
\Cref{eq:optimal-common-segment-cost}.
\end{proof}

Combining the branch-point reduction with the common-segment computation
gives the unrooted algorithm.

\begin{theorem}[Exact unrooted reduction]
\label{thm:exact-unrooted-reduction}
For finite metric trees $X$ and $Y$,
\begin{equation}
\label{eq:exact-unrooted-reduction}
\dght(X,Y)
=\min\left\{R_{\mathrm{br}}(X,Y),
\max\left\{
\operatorname{sr}(X),
\operatorname{sr}(Y),
\frac{1}{2}
\left|\operatorname{diam}(X)-\operatorname{diam}(Y)\right|
\right\}
\right\}.
\end{equation}
Here $R_{\mathrm{br}}(X,Y)$ is the branch-root minimum from
\Cref{eq:branch-root-candidate}.
\end{theorem}

\begin{proof}
Substitute \Cref{eq:optimal-common-segment-cost} into
\Cref{eq:branch-vertex-reduction}.
\end{proof}

\subsection{Complexity}
\label{subsec:complexity}

Each recursive call in \Cref{alg:rooted-distance} operates on a rooted
subtree. We store each input tree once and pass a constant-size \emph{state}
record to each call, avoiding the cost of constructing or copying the
subtree's vertices and edges. We count each field access, comparison,
and real arithmetic operation at unit cost.

\subsubsection{Shared storage for an input tree}
\label{subsec:revised-shared-storage}
We store each input tree using three object types. An asterisk denotes
a pointer, square brackets denote an array with constant-time length access,
and \texttt{Real} denotes a real-valued field.
\begin{verbatim}
Tree   { vertices : Vertex*[]; }
Vertex { adj : Arc*[]; maxH : Real; }
Arc    { head : Vertex*; reverse : Arc*;
         length : Real; H : Real; }
\end{verbatim}
The \texttt{Tree} object $T_X$ stores an array $T_X.\texttt{vertices}$ of
pointers to the \texttt{Vertex} objects of $X$. We write $v$ for both a
vertex and its object. An \texttt{Arc} object represents a directed edge.
Write $\overrightarrow{vw}$ for the edge directed from $v$ to $w$ and
for its \texttt{Arc} object in a record. For each edge incident to $v$,
the array $v.\texttt{adj}$ contains a pointer to its outgoing arc at $v$.
For $e=\overrightarrow{vw}$, the field \texttt{head} points to $w$,
\texttt{reverse} points to $\overrightarrow{wv}$, and \texttt{length} stores
the positive edge length $\ell(vw)$.

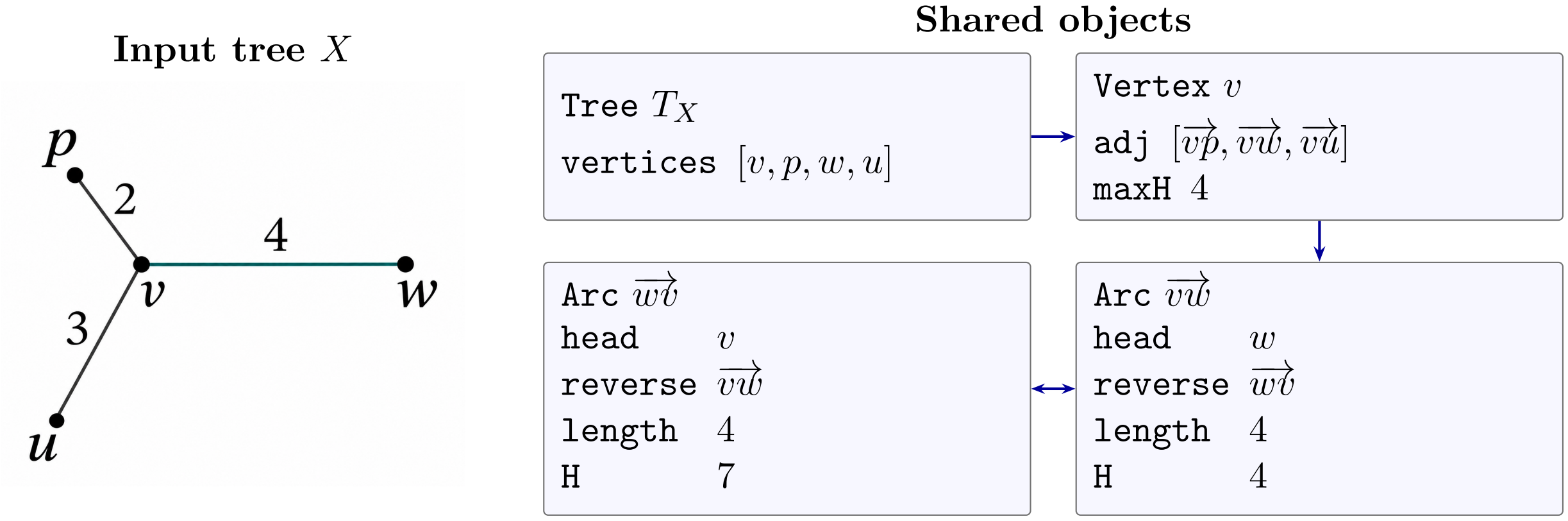
\begin{figure}[H]
\centering
\begin{minipage}[c]{.29\linewidth}
\centering
{\small\bfseries Input tree $X$}\par\smallskip
\begingroup
\pdfcompresslevel=0
\immediate\pdfobj stream attr{
  /Type /XObject /Subtype /Image /Width 1345 /Height 1169
  /ColorSpace /DeviceRGB /BitsPerComponent 8
  /Filter [/ASCIIHexDecode /FlateDecode]
  /DecodeParms [null << /Predictor 15 /Colors 3 /BitsPerComponent 8 /Columns 1345 >>]
\edef\dghtImageId{\the\pdflastobj}\dghtInlineImage{\linewidth}{1345}{1169}{\dghtImageId}
\end{minipage}\hfill
\begin{minipage}[c]{.685\linewidth}
\centering
{\small\bfseries Shared objects}\par\smallskip
\begin{tikzpicture}[
  record/.style={draw=black!55, rounded corners=1.3pt, fill=blue!3,
    text width=.413\linewidth, inner xsep=5pt, inner ysep=4pt,
    align=left, font=\small},
  pointer/.style={draw=blue!60!black, line width=.8pt,
    -{Stealth[length=4.5pt]}}]
\node[record,minimum height=49pt] (tree) {
  \textbf{\texttt{Tree}} \(T_X\)\\[3pt]
  \texttt{vertices}\enspace \([v,p,w,u]\)};
\node[record,minimum height=49pt,right=13pt of tree] (vertex) {
  \textbf{\texttt{Vertex}} \(v\)\\[3pt]
  \texttt{adj}\enspace \([\overrightarrow{vp},\overrightarrow{vw},\overrightarrow{vu}]\)\\
  \texttt{maxH}\enspace \(4\)};
\node[record,below=12pt of tree] (back) {
  \textbf{\texttt{Arc}} \(\overrightarrow{wv}\)\\[2pt]
  \begin{tabular}{@{}l@{\enspace}l@{}}
  \texttt{head}&\(v\)\\
  \texttt{reverse}&\(\overrightarrow{vw}\)\\
  \texttt{length}&\(4\)\\
  \texttt{H}&\(7\)
  \end{tabular}};
\node[record,below=12pt of vertex] (out) {
  \textbf{\texttt{Arc}} \(\overrightarrow{vw}\)\\[2pt]
  \begin{tabular}{@{}l@{\enspace}l@{}}
  \texttt{head}&\(w\)\\
  \texttt{reverse}&\(\overrightarrow{wv}\)\\
  \texttt{length}&\(4\)\\
  \texttt{H}&\(4\)
  \end{tabular}};
\draw[pointer] (tree.east) -- (vertex.west);
\draw[pointer] (vertex.south) -- (out.north);
\draw[draw=blue!60!black,line width=.8pt,
  {Stealth[length=4pt]}-{Stealth[length=4pt]}] (back.east) -- (out.west);
\end{tikzpicture}
\end{minipage}
\caption[The input tree and its shared storage]{The input tree $X$ and selected objects in its shared storage.
The blue arrows show an entry of each pointer array and the reverse
pointers between the arcs $\overrightarrow{vw}$ and $\overrightarrow{wv}$.
The path from $p$ to $w$ has length $2+4=6$. The two arc heights are
$H(\overrightarrow{vw})=4$ and $H(\overrightarrow{wv})=4+\max\{2,3\}=7$.
At $v$, the largest outgoing height is~$4$.}
\label{fig:revised-storage}
\end{figure}

Let $C(\overrightarrow{vw})$ be the branch consisting of $v$, the edge $vw$, and
all points beyond $w$. The arc field $e.\texttt{H}$ stores the branch height
$H(\overrightarrow{vw})=\max_{x\in C(\overrightarrow{vw})}d(v,x)$, where $d$ is the tree
metric. The largest outgoing height, stored in $v.\texttt{maxH}$, is the
greatest distance from $v$ in $X$ (zero for a singleton). The shared objects in
\Cref{fig:revised-storage} remain unchanged during the recursion.
We account for their \hyperlink{dght-shared-storage-cost}{construction
cost} at the end of this subsection.

\Needspace{7\baselineskip}
\noindent\textbf{BuildTree$(X)$}\par
\noindent\emph{Input.} The weighted adjacency lists of a finite tree $X$
with $k$ edges and $k+1$ indexed vertices. Each entry gives a neighbor
and the length of the connecting edge.\\
\emph{Output.} The shared \texttt{Tree} object $T_X$, including its arc
heights and vertex maxima.
\begin{enumerate}[itemsep=2pt]
\item Create $T_X$ with $k+1$ vertex slots. For each input vertex $v$,
store a pointer to its new \texttt{Vertex} object in slot $v$. Allocate
$v.\texttt{adj}$ with one slot per neighbor and initialize a temporary
write index to zero.
\item Traverse the input from any vertex in depth-first order. On
discovering a child $w$ from its parent $v$, create the two \texttt{Arc}
objects $\overrightarrow{vw}$ and $\overrightarrow{wv}$. Set their
\texttt{head} pointers to $w$ and $v$, respectively, set both
\texttt{length} fields to $\ell(vw)$, and point each \texttt{reverse} field
to the other arc. Place a pointer to each arc in its tail's next free
slot and increment the corresponding write index. Save the discovery order and each child's
incoming arc.
\item Visit the nonroot vertices $w$ in reverse discovery order. For
the incoming arc $e=\overrightarrow{vw}$, fill
\[
 e.\texttt{H}\gets e.\texttt{length}+
 \max_{f\in w.\texttt{adj},\ f\ne e.\texttt{reverse}} f.\texttt{H},
\]
taking the empty maximum to be zero. The arcs in this maximum point
toward children of $w$ and have already been processed.
\item Visit each vertex $v$ in discovery order. The preceding pass
filled the heights toward its children. If $v$ has a parent, the
parent's visit supplied the height toward it. Scan $v.\texttt{adj}$ for
the two largest heights $M_1\geq M_2$, counting ties and using zero for
missing entries. Set $v.\texttt{maxH}\gets M_1$.
For each outgoing arc $e$ to a child, fill its reverse height with
$e.\texttt{length}+M_2$ if $e.\texttt{H}=M_1$, and with
$e.\texttt{length}+M_1$ otherwise.
\item Return $T_X$.
\end{enumerate}
\noindent\hypertarget{dght-shared-storage-cost}{\emph{Construction cost.}}
The input lists contain $2k$ entries. The traversal discovers each
undirected edge once and creates its paired arcs in constant time.
Step~3 scans each nonroot adjacency array once. Step~4 scans each array
once for the maxima and once for the child updates. The array lengths
sum to $2k$, so construction takes $\Theta(k+1)$ time. The returned object contains
$k+1$ vertex records, $2k$ arc records and $2k$ adjacency slots, using
$\Theta(k+1)$ space. The stack, traversal order, incoming arcs and write
indices use $O(k+1)$ temporary space.

\subsubsection{State records representing rooted subtrees}
\label{subsec:revised-state-records}
Fix a tree $T$ already stored by the shared objects in
\Cref{subsec:revised-shared-storage}. A \emph{state} is a tagged record
whose pointers refer to these objects.
\begin{verbatim}
PointState    { }
VertexState   { vertex : Vertex*; excluded : Arc* or null; }
ForwardState  { edge   : Arc*;    offset   : Real; }
TwoSidedState { edge   : Arc*;    offset   : Real; }
\end{verbatim}
Constructor arguments appear in field order, and
\texttt{null} denotes an absent pointer. Write
$\bullet:=\operatorname{PointState}()$.
The tag distinguishes records with identical payload types.

For $A\ne\bullet$, let $S_A\subseteq T$ be the subtree represented by
$A$ and $r_A\in S_A$ its root. The tag and fields determine both.

\emph{$A=\operatorname{PointState}()$.}
This payload-free record represents the isometry type of a one-point
rooted tree. Its position in $T$ is not retained.

\emph{$A=\operatorname{VertexState}(v,b)$.}
Here $v$ names the \texttt{Vertex} object referenced by \texttt{vertex},
and $b$ is the value of \texttt{excluded}, either \texttt{null}
or an entry of $v.\texttt{adj}$. Set $r_A=v$.
If $b=\texttt{null}$, set $S_A=T$. If $b$ points to $\overrightarrow{vp}$,
retain $v$ and every branch at $v$ except the one toward $p$.

\emph{$A=\operatorname{ForwardState}(e,t)$.}
The \texttt{edge} field holds $e=\overrightarrow{vw}$ and \texttt{offset}
holds $0\leq t<\ell(vw)$. Let $z\in[v,w]$ satisfy $d(v,z)=t$.
Set $r_A=z$ and retain $[z,w]$ together with all branches at $w$
except the one toward $v$.

\emph{$A=\operatorname{TwoSidedState}(e,t)$.}
Here $e=\overrightarrow{vw}$ and $0<t<\ell(vw)$. With $z$ defined as
above, set
$r_A=z$ and $S_A=T$. This type initializes a root inside an edge.

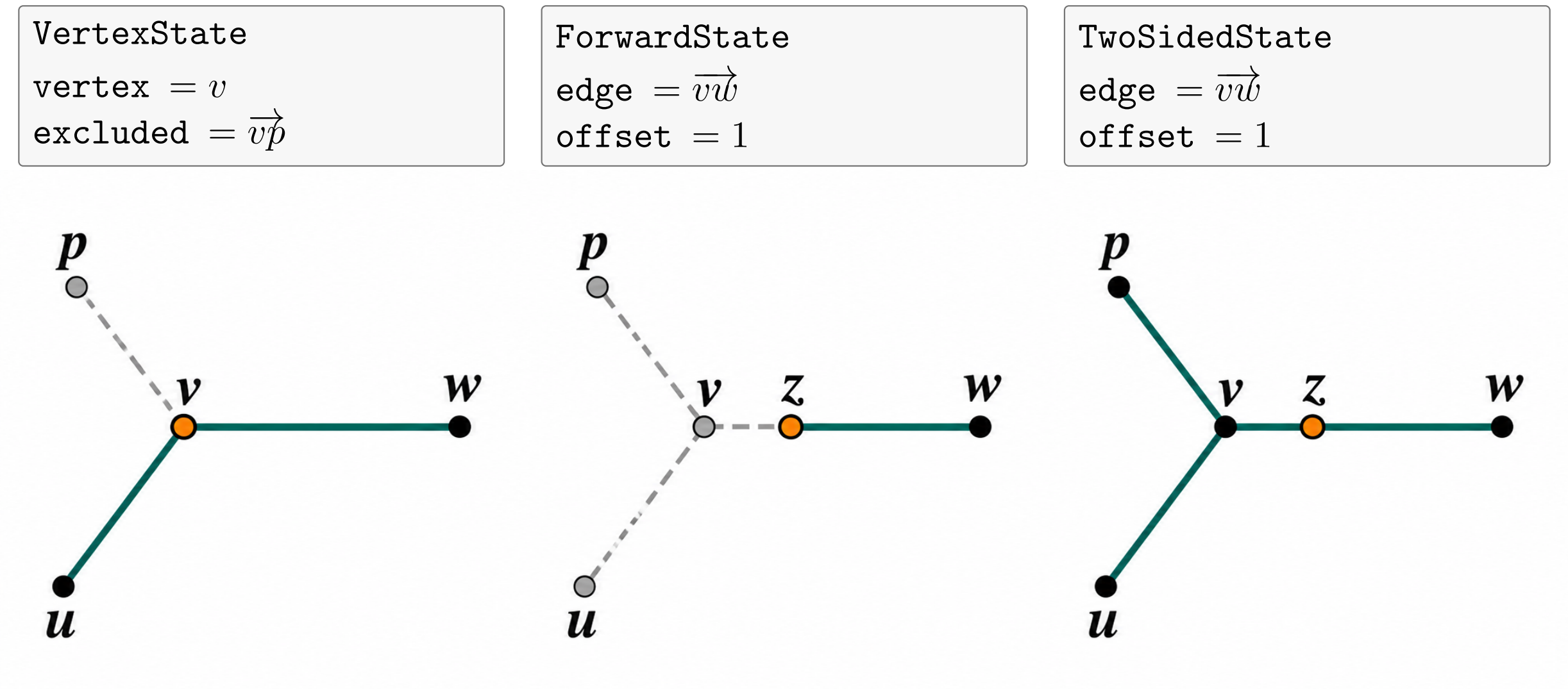
\begin{figure}[H]
\centering
\begin{minipage}{.98\linewidth}
\centering
\begin{tikzpicture}[x=\linewidth,y=1pt,
  state/.style={draw=black!55, rounded corners=1.3pt, fill=black!3,
    text width=.292\linewidth, minimum height=47pt,
    inner xsep=4pt, inner ysep=3pt, align=left, font=\small}]
\path (0,0) -- (1,0);
\node[state] at (.1667,0) {\textbf{\texttt{VertexState}}\\[2pt]
  \texttt{vertex}\enspace \(=v\)\\
  \texttt{excluded}\enspace \(=\overrightarrow{vp}\)};
\node[state] at (.5,0) {\textbf{\texttt{ForwardState}}\\[2pt]
  \texttt{edge}\enspace \(=\overrightarrow{vw}\)\\
  \texttt{offset}\enspace \(=1\)};
\node[state] at (.8333,0) {\textbf{\texttt{TwoSidedState}}\\[2pt]
  \texttt{edge}\enspace \(=\overrightarrow{vw}\)\\
  \texttt{offset}\enspace \(=1\)};
\end{tikzpicture}\par
\begingroup
\pdfcompresslevel=0
\immediate\pdfobj stream attr{
  /Type /XObject /Subtype /Image /Width 2172 /Height 724
  /ColorSpace /DeviceRGB /BitsPerComponent 8
  /Filter [/ASCIIHexDecode /FlateDecode]
  /DecodeParms [null << /Predictor 15 /Colors 3 /BitsPerComponent 8 /Columns 2172 >>]
\edef\dghtImageId{\the\pdflastobj}\dghtInlineImage{\linewidth}{2172}{724}{\dghtImageId}
\end{minipage}
\caption[Three state records for the input tree]{Three state records for the tree in \Cref{fig:revised-storage}.
Solid teal segments form the retained subtree, the orange dot marks its
root, and dashed segments are omitted. At left, excluding $\overrightarrow{vp}$
retains the branches toward $u$ and $w$. The other two records locate
the same root $z$ with $d(v,z)=1$ along $\overrightarrow{vw}$. The forward state
retains $[z,w]$ and the two-sided state retains the whole tree.}
\label{fig:revised-states}
\end{figure}

The edge pointer and offset locate an interior root in the shared tree.
\Cref{fig:revised-states} illustrates the three state types with pointer
fields.

\begin{example}
If $v$ is the root of $T$, then
$\operatorname{VertexState}(v,\texttt{null})$ represents $(T,v)$.
\end{example}

\paragraph{Normalization for the recursion.}
Type~0 recognizes a singleton by the record $\bullet$. Type~1 reads a
forward arc and an offset whenever the root has one retained direction.
We write $\operatorname{Normalize}(A)$ for the conversion that supplies
these records. For example, if $v$ is a leaf with outgoing arc $f$, the
record in the preceding example becomes $\operatorname{ForwardState}(f,0)$.
Both represent $(T,v)$.

\Needspace{15\baselineskip}
Write $e=\overrightarrow{vw}$ and $\ell=e.\texttt{length}$.
For $\operatorname{VertexState}(v,b)$, let $d_v$ count the retained
directions at $v$, that is, the entries of $v.\texttt{adj}$ other than
$b$. If $d_v=1$, let $f$ be the unique such entry.
Endpoint offsets are allowed as temporary inputs to
$\operatorname{Normalize}$. Apply the endpoint row before the vertex rule.
\begin{center}
\small
\renewcommand{\arraystretch}{1.15}
\begin{tabular}{@{}ll@{}}
\hline
Input & Output or next step\\
\hline
$\operatorname{ForwardState}(e,\ell)$ &
$\operatorname{VertexState}(w,e.\texttt{reverse})$, then vertex row\\
$\operatorname{TwoSidedState}(e,0)$ &
$\operatorname{VertexState}(v,\texttt{null})$, then vertex row\\
$\operatorname{TwoSidedState}(e,\ell)$ &
$\operatorname{VertexState}(w,\texttt{null})$, then vertex row\\
$\operatorname{VertexState}(v,b)$, $d_v=0$ & $\bullet$\\
$\operatorname{VertexState}(v,b)$, $d_v=1$ &
$\operatorname{ForwardState}(f,0)$\\
Any other valid state & Unchanged\\
\hline
\end{tabular}
\end{center}
The array length gives $d_v$ in constant time. When $d_v=1$, at most two
entries need inspection to find $f$. Thus normalization costs $O(1)$.
The endpoint rule ensures that the next Type~1 call reads a strictly
positive remaining length from each input. Either orientation with its
corresponding offset is valid for a two-sided interior root.

\subsubsection{Geometric quantities and operations on state records}
\label{subsec:revised-state-queries}
Throughout this subsection, $A$ denotes a normalized state record.

\paragraph{Root degree and height.}
For $A\ne\bullet$, let $q(A)$ count the components of
$S_A\setminus\{r_A\}$ and let $h(A)=\max_{x\in S_A}d(r_A,x)$.
The table gives both quantities in $O(1)$ time from the stored fields,
with $e=\overrightarrow{vw}$ and $\ell=e.\texttt{length}$.
\begingroup\small
\[
\begin{array}{c|c|l}
 A & q(A) & h(A)\\ \hline
 \bullet & 0 & 0\\
 \operatorname{VertexState}(v,\texttt{null})
   & |v.\texttt{adj}| & v.\texttt{maxH}\\
 \operatorname{VertexState}(v,b),\ b\ne\texttt{null}
   & |v.\texttt{adj}|-1 & b.\texttt{reverse}.\texttt{H}-b.\texttt{length}\\
 \operatorname{ForwardState}(e,t)
   & 1 & H(\overrightarrow{vw})-t\\
 \operatorname{TwoSidedState}(e,t)
   & 2 & \max\{H(\overrightarrow{vw})-t,\ H(\overrightarrow{wv})-(\ell-t)\}
\end{array}
\]
\endgroup

\paragraph{Advancing along a stem.}
If $q(A)=1$, then $A=\operatorname{ForwardState}(e,t)$. Define
\[
\begin{aligned}
 a(A)&:=e.\texttt{length}-t,\\
 \operatorname{Advance}(A,a)&:=
 \operatorname{Normalize}(\operatorname{ForwardState}(e,t+a)),
 \quad 0\leq a\leq a(A).
\end{aligned}
\]
Here $a(A)$ is the distance to the next input vertex, not necessarily the
height. Advancing moves the root to $r'$ a distance $a$ toward
$e.\texttt{head}$ and represents $(S_A\setminus[r_A,r'),r')$.
The operation takes $O(1)$ time.

\Needspace{9\baselineskip}
\paragraph{Splitting a state at its root.}
For $A\ne\bullet$, $\operatorname{SplitAtRoot}(A)$ returns a list of
state records, one for each component $U$ of $S_A\setminus\{r_A\}$.
The record for $U$ represents $(U\cup\{r_A\},r_A)$. Distinct components
have separate entries even when their rooted subtrees are isometric.
\begingroup\small
\[
\begin{aligned}
 \operatorname{SplitAtRoot}(\bullet)&=[],\\
 \operatorname{SplitAtRoot}(\operatorname{VertexState}(v,b))
   &=[\operatorname{ForwardState}(e,0):e\in v.\texttt{adj},\ e\ne b],\\
 \operatorname{SplitAtRoot}(\operatorname{ForwardState}(e,t))
   &=[\operatorname{ForwardState}(e,t)],\\
 \operatorname{SplitAtRoot}(\operatorname{TwoSidedState}(e,t))
   &=[\operatorname{ForwardState}(e,t),
       \operatorname{ForwardState}(e.\texttt{reverse},e.\texttt{length}-t)].
\end{aligned}
\]
\endgroup
Constructing the list takes $O(q(A)+1)$ time and copies no subtree.

\subsubsection{Algorithms and complexity}
\label{subsec:revised-state-algorithm}
The following recursion computes the rooted arboreal Gromov--Hausdorff
distance between the trees represented by $A$ and $B$
(\Cref{alg:rooted-distance,thm:rooted-algorithm-correctness}).
Given the shared input objects from $\operatorname{BuildTree}$, normalize
the two initial records once. Recursive calls receive
normalized records from $\operatorname{Advance}$ or $\operatorname{SplitAtRoot}$
and share the same input objects.

\medskip
\noindent\textbf{RootedDistance$(A,B)$}
\begin{enumerate}[itemsep=2pt]
\item \emph{Type 0.} If $A=\bullet$, return $h(B)$. If $B=\bullet$,
return $h(A)$.
\item \emph{Type 1.} If $q(A)=q(B)=1$, set $a=\min\{a(A),a(B)\}$ and return
\[
 \operatorname{RootedDistance}(\operatorname{Advance}(A,a),
 \operatorname{Advance}(B,a)).
\]
\item \emph{Type 2.} Exchange $A,B$ if necessary so that
$r=q(A)\geq s=q(B)$. Form $[A_1,\ldots,A_r]=\operatorname{SplitAtRoot}(A)$
and $[B_1,\ldots,B_s]=\operatorname{SplitAtRoot}(B)$, and set
\[
 D_{ij}=\begin{cases}
 \operatorname{RootedDistance}(A_i,B_j),&j\leq s,\\
 h(A_i),&j>s,
 \end{cases}
 \qquad 1\leq i,j\leq r.
\]
Return $\operatorname{BottleneckAssignment}(D)
=\min_{\sigma\in\mathfrak S_r}\max_{1\leq i\leq r}D_{i,\sigma(i)}$,
where $\mathfrak S_r$ denotes the permutations of $\{1,\ldots,r\}$.
\end{enumerate}
The entries $j>s$ implement the singleton placeholders without recursive
calls. Keeping original degree-two vertices only divides common-stem
cancellation into shorter steps.
The proof of \Cref{lem:common-stem-cancellation} applies to equal-length
initial stems with no branching before their far endpoints, so the Type~1
rule may stop at a subdivision vertex.

For an input tree $T$, its \emph{branch vertices} form the set
$\operatorname{Br}(T):=\{v\in T:\deg_T(v)\geq3\}$.
The unrooted reduction in \Cref{thm:exact-unrooted-reduction} tests
pairs of these vertices, one from each tree. Its common-segment candidate
uses the diameter length $L_T=\operatorname{diam}(T)$ and the segment
radius $\operatorname{sr}(T)$ from \eqref{eq:segment-radius}.

\Needspace{12\baselineskip}
\medskip
\noindent\textbf{UnrootedDistance$(X,Y)$}
\begin{enumerate}[itemsep=2pt]
\item Construct $T_X$ and $T_Y$ using $\operatorname{BuildTree}$.
For each input tree $T$, enumerate $\operatorname{Br}(T)$ by scanning
the vertex array for $|v.\texttt{adj}|\geq3$, and compute
\[
 (L_T,\operatorname{sr}(T))\gets\operatorname{DiameterAndSegmentRadius}(T).
\]
\item Set $c=\max\{\operatorname{sr}(X),\operatorname{sr}(Y),
\tfrac12|L_X-L_Y|\}$.
\item For each $(v,w)\in\operatorname{Br}(X)\times\operatorname{Br}(Y)$, set
\[
 c\leftarrow\min\{c,\operatorname{RootedDistance}
 (\operatorname{VertexState}(v,\texttt{null}),
  \operatorname{VertexState}(w,\texttt{null}))\}.
\]
\item Return $c$.
\end{enumerate}

\Needspace{10\baselineskip}
\medskip
\noindent\textbf{DiameterAndSegmentRadius$(T)$}
\begin{enumerate}[itemsep=2pt]
\item Choose a vertex $a$ maximizing $a.\texttt{maxH}$. Traverse $T$
from $a$ with initial distance zero. For each child, store its parent
and its distance from $a$ by adding the edge length to the parent's
distance. Choose a farthest vertex $b$ and set $L_T=d(a,b)$.
\item Start with all vertices unmarked. Follow the parent pointers from
$b$ to $a$, marking every vertex on the diameter path $P_T=[a,b]$.
\item Set $R=0$. For each marked vertex $v$, scan $v.\texttt{adj}$.
For each arc $e$ whose head is unmarked, set $R\leftarrow\max\{R,e.\texttt{H}\}$.
\item Return $(L_T,R)$.
\end{enumerate}
Diameter endpoints can be chosen among the vertices, so maximizing
the stored farthest distance makes $P_T$ a diameter segment.
Each branch leaving $P_T$ meets it at its attachment vertex, and its arc
height is its greatest distance to $P_T$. Thus
$R=d_{\mathrm H}^T(T,P_T)=\operatorname{sr}(T)$ by
\Cref{prop:centered-diameter-subsegments}. If $T=P_T$, the maximum stays
zero, including when $T$ is a singleton. In \Cref{fig:revised-storage}, the path from $u$ to $w$ has length
$7$ and the off-path branch $\overrightarrow{vp}$ has height $2$, so the
subroutine returns $(7,2)$.

For a tree with $k$ edges, choosing $a$ scans $k+1$ vertices, the
traversal examines $2k$ adjacency entries, and marking the path takes
at most $k+1$ vertex visits. Step~3 scans at most $2k$ entries with
constant work per entry. The subroutine takes $O(k+1)$ time and
$O(k+1)$ temporary space.

\paragraph{Proof quantities and assignment cost.}
For $A\ne\bullet$, let $e(A)$ count the positive-length edge pieces in
$S_A$, retaining all original vertices and splitting an edge at an
interior root. Set $e(\bullet)=0$. Root branches partition these pieces,
so $e(A)=\sum_{B\in\operatorname{SplitAtRoot}(A)}e(B)$.
An advance removes one piece exactly when it reaches the next vertex.
A whole tree with $k$ edges has count $k$ at a vertex root and $k+1$ at
an interior root.
For the $r\times r$ assignment matrix, bipartite matching and the
Hopcroft--Karp bound give $O(r^{5/2}\log r)=O(r^3)$ operations for
$r\geq2$ \cite[Chapter~6]{BDM}.
Sorting the matrix entries costs $O(r^2\log r)$. Binary search finds
the smallest threshold admitting a perfect matching in $O(\log r)$ tests,
each taking $O(r^{5/2})$ operations by Hopcroft--Karp.

\begin{proposition}[Real-arithmetic complexity]
\label{thm:finite-tree-complexity}
Let $X$ and $Y$ be finite metric trees with $m$ and $n$ edges, respectively, and set
\[
 K:=\max\{2,\max_{x\in X}\deg_X(x),\max_{y\in Y}\deg_Y(y)\}.
\]
With the state representation and preprocessing above, the rooted distance
between specified roots can be computed in
\begin{equation}
 O\bigl(K^3mn+m+n+1\bigr), \label{eq:rooted-complexity}
\end{equation}
and the unrooted distance can be computed in
\begin{equation}
 O\bigl(K^3m^2n^2+m+n+1\bigr). \label{eq:unrooted-complexity}
\end{equation}
These bounds do not require memoization, either within a rooted computation
or across different root pairs.
\end{proposition}

\begin{proof}
The two calls to $\operatorname{BuildTree}$ take $O(m+n+1)$ time by
\Cref{subsec:revised-shared-storage}.

\paragraph{Cost of one rooted recursion.}
Fix $X,Y$ and $K$. For integers $u,v\geq0$, let $N(u,v)$ be the
supremum of the total cost of $\operatorname{RootedDistance}(A,B)$ after
preprocessing, including all recursive descendants. Take the supremum
over normalized records, one from each tree in either order, with
$e(A)=u$ and $e(B)=v$, allowing every valid offset. Set $N(u,v)=0$ if
there are no such pairs. When $u=0$ or $v=0$, Type~0 takes $O(1)$ time.
For a Type~1 call, recall
\[
 a=\min\{a(A),a(B)\},\qquad
 A'=\operatorname{Advance}(A,a),\quad
 B'=\operatorname{Advance}(B,a).
\]
Put $u'=e(A')$ and $v'=e(B')$. The normalized forward records have
$a(A),a(B)>0$. Advancing by their minimum reaches the next vertex in at
least one input, so $u'\leq u$, $v'\leq v$, and $u'+v'<u+v$.
There is one recursive child, with constant local work.

In a Type~2 call, after the possible exchange, relabel
$u=e(A)$ and $v=e(B)$; the proposed bound is symmetric in $u,v$.
Let $r\geq s\geq1$, $r\geq2$, be the numbers of
actual branches after the possible exchange; both are at most $K$.
Set $u_i:=e(A_i)$ and $v_j:=e(B_j)$ for these branches.
Each size is positive, and
\[
 \sum_{i=1}^r u_i=u,\qquad \sum_{j=1}^s v_j=v.
\]
Enumerating branches, filling the $r\times r$ matrix, and solving its
bottleneck assignment cost $O(K^3)$ apart from the recursive calls.
In particular, the $r(r-s)$ placeholder entries are included in this local
cost. Thus the recursive calls contribute at most
\begin{equation}
 \sum_{i=1}^r\sum_{j=1}^s N(u_i,v_j). \label{eq:complexity-branch-recurrence}
\end{equation}

\paragraph{Induction using the shifted-product bound.}
Choose a constant $C>0$ large enough to
cover the local work, and define
\[
 P(u,v):=CK^3(u-\tfrac12)(v-\tfrac12),\qquad u,v\geq1.
\]
We prove $N(u,v)\leq P(u,v)$ by strong induction on $u+v$.
Every recursive child has smaller total edge count: an advance removes
at least one piece from one input, while in a branch-matching call
$u_i<u$ (because $r\geq2$) and $v_j\leq v$.

For a Type~1 call, if $u'=0$ or $v'=0$, the child returns a height in
constant time, so the whole call costs $O(1)$; this is bounded by
$P(u,v)\geq CK^3/4$ for large enough $C$.
Otherwise $u',v'\geq1$, and decreasing at least one integer count gives
\[
 P(u,v)-P(u',v')\geq CK^3/2.
\]
This gap pays for the constant local work in addition to the child cost.

For a Type~2 call, the induction hypothesis and the branch-count identities
bound the total child cost in \eqref{eq:complexity-branch-recurrence} by
\[
 \sum_{i=1}^r\sum_{j=1}^s P(u_i,v_j)
 =CK^3\Bigl(\sum_i u_i-\tfrac r2\Bigr)
       \Bigl(\sum_j v_j-\tfrac s2\Bigr)
 =CK^3(u-\tfrac r2)(v-\tfrac s2).
\]
The difference from the parent's bound, divided by $CK^3$, is
\begin{align*}
 &(u-\tfrac12)(v-\tfrac12)-(u-\tfrac r2)(v-\tfrac s2)\\
 &\qquad=\frac{r-1}{2}(v-\tfrac s2)
          +\frac{s-1}{2}(u-\tfrac12)
 \geq\tfrac14.
\end{align*}
Indeed, $r\geq2$, $v\geq s\geq1$, so the first term is at least $1/4$
and the second is nonnegative. The gap $CK^3/4$ therefore covers the
$O(K^3)$ local work when $C$ is sufficiently large.
The estimates hold for every such pair of normalized records. Taking
the supremum proves the induction claim and hence $N(u,v)=O(K^3uv)$.

\paragraph{Specified roots.}
In the shared storage, a specified root is given by a vertex pointer
or by an arc pointer and an offset.
Creating and normalizing the two initial records takes $O(1)$ time.
An interior root adds at most one edge piece. For $m,n\geq1$ the
initial counts are therefore at most $m+1\leq2m$ and $n+1\leq2n$,
giving $O(K^3mn)$ for the rooted call. If either tree is a singleton,
Type~0 costs $O(1)$. Adding preprocessing proves
\eqref{eq:rooted-complexity}.

\paragraph{Unrooted distance.}
Scanning the vertex arrays enumerates $\operatorname{Br}(X)$ and
$\operatorname{Br}(Y)$ in $O(m+n+1)$ time. For each pair of candidate
roots $(v,w)$, creating the root records costs $O(1)$. The subsequent
$\operatorname{RootedDistance}$ call on $(X,v)$ and $(Y,w)$ costs
$O(K^3mn)$ using the preprocessed trees.
For $m,n\geq1$, the number of pairs is
$|\operatorname{Br}(X)|\,|\operatorname{Br}(Y)|\leq(m+1)(n+1)=O(mn)$,
so the loop costs $O(K^3m^2n^2)$. The two calls to
$\operatorname{DiameterAndSegmentRadius}$ together take $O(m+n+1)$
before the loop. For a singleton input the loop is empty and the
segment term gives half the other tree's diameter. Summing the
one-time and loop costs gives \eqref{eq:unrooted-complexity}.
\end{proof}

\begingroup
\noindent\textbf{Software and experiments.}
A Python implementation of the exact rooted and unrooted algorithms for
finite trees with rational edge lengths is available at
\url{https://github.com/ndag/dGH-T}.
The repository includes two reproducible pendant-perturbation experiments
and their exact pairwise distance matrices. The
\href{https://ndag.github.io/dGH-T/}{interactive demo} displays the tree
families and clustering results.
\par
\endgroup

\end{document}